\documentclass[11pt,letterpaper,twoside,leqno]{article}
\usepackage[T1]{fontenc}
\usepackage{lmodern,microtype,etoolbox,amsmath,amssymb,amsthm,mathtools,booktabs,tabularx,float}
\usepackage[margin=1.05in]{geometry}
\usepackage[hidelinks,hypertexnames=false,linktoc=all,bookmarksdepth=2]{hyperref}
\usepackage{fancyhdr}
\hypersetup{pdftitle={High-dimensional Gaussian approximation over rectangles under a pairwise correlation gap}}
\allowdisplaybreaks[2]
\newtheoremstyle{bookplain}{6pt plus 2pt minus 1pt}{6pt plus 2pt minus 1pt}
  {\itshape}{}{\bfseries}{.}{.5em}
  {\thmname{#1}\thmnumber{ #2}\thmnote{ (#3)}}
\theoremstyle{bookplain}
\newtheorem{theorem}{Theorem}
\newtheorem{lemma}[theorem]{Lemma}
\newtheorem{proposition}[theorem]{Proposition}
\newtheorem{corollary}[theorem]{Corollary}
\newtheorem{assumption}{Assumption}
\newtheorem{localresult}{Theorem}

\newtheorem{sharpresult}[localresult]{Corollary}
\newcommand{\R}{\mathbb R}\newcommand{\E}{\mathbb E}\newcommand{\Prb}{\mathbb P}
\newcommand{\Cov}{\operatorname{Cov}}\newcommand{\Var}{\operatorname{Var}}
\newcommand{\tr}{\operatorname{tr}}\newcommand{\op}{\mathrm{op}}\newcommand{\HS}{\mathrm{HS}}
\newcommand{\nr}[1]{\lVert #1\rVert}
\newcommand{\ind}{\mathbf 1}\newcommand{\dd}{\,\mathrm d}\newcommand{\eps}{\varepsilon}\newcommand{\ph}{\varphi_r}
\newcommand{\cD}{\mathcal D}\newcommand{\Pp}{\mathbb P}\newcommand{\PP}{\mathbb P}\newcommand{\one}{\mathbf1}
\newcommand{\norm}[1]{\left\lVert#1\right\rVert}\newcommand{\rh}{\rho_{\mathcal R}}
\numberwithin{equation}{section}
\makeatletter
\renewenvironment{proof}[1][\proofname]{\par
  \pushQED{\qed}\normalfont\topsep6pt plus6pt\relax
  \trivlist\item[\hskip\labelsep\bfseries #1\@addpunct{.}]\ignorespaces
}{\popQED\endtrivlist\@endpefalse}
\makeatother
\makeatletter
\renewcommand{\@maketitle}{%
  \begin{center}
    {\Large\@title\par}\vskip.65em
    {\normalsize\@author\par}\vskip.4em
    {\normalsize\@date\par}
  \end{center}}
\makeatother

\title{High-dimensional Gaussian approximation over rectangles\\[.15em]under a pairwise correlation gap}
\author{\normalsize Victor Chernozhukov, Denis Chetverikov, Kengo Kato, Yuta
Koike\thanks{This paper
was developed in genuine collaboration with the AI system GPT-Astra. 
Most of the formal results in this paper have been verified in Lean~4.
The human authors take full
responsibility for the content of this research.}}

\begin{document}
\maketitle
\begin{abstract}
High-dimensional Gaussian approximations over rectangles are central to simultaneous
inference when $p\gg n$. For normalized sums of independent centered vectors
in $\R^p$ with unit marginal variances and possibly singular covariance,
existing sharp bounds either require global nondegeneracy or incur the
unrestricted rate $L^{3/2}/\sqrt n$, where $L=\log(ep)$. We ask how much can
be gained by ruling out only nearly perfectly correlated coordinate pairs.
For bounded observations, neither a fixed two-sided correlation gap nor
central symmetry alone improves $L^{3/2}/\sqrt n$. Combining a two-sided gap
with cancellation of aggregate signed third moments across observations
lowers the sharp worst-case error to $\sqrt{L/n}+L^2/n$ and widens uniform
convergence from $L=o(n^{1/3})$ to $L=o(\sqrt n)$. Under partial cancellation
of level $M$, the sharp rate is $\sqrt{L/n}+M L^{3/2}/\sqrt n+L^2/n$ (capped
at one): preserving $L=o(\sqrt n)$ needs only $M=O(n^{-1/4})$, whereas
matching the cancellation rate uniformly in $p$ needs $M=O(n^{-1/3})$.
We also treat moment-sensitive bounds, one-sided and shrinking gaps,
covariance proxies, and sharp dimension ranges for polynomial and
sub-exponential tails.
\end{abstract}



\begingroup
\fontsize{9.5pt}{10.5pt}\selectfont
\setcounter{tocdepth}{2}
\makeatletter
\patchcmd{\l@section}{1.0em \@plus\p@}{0.14em \@plus\p@}{}{}
\makeatother
\vspace{-0.4em}
\tableofcontents
\endgroup
\clearpage

\section{Introduction}

This paper studies high-dimensional Gaussian approximation for sums of independent random vectors over axis-aligned rectangles when the dimension $p$ may greatly exceed the sample size $n$, focusing on covariance matrices that satisfy a pairwise correlation gap but may remain singular. A first contribution is negative: in the worst case, ruling out nearly perfectly correlated coordinate pairs does not tighten the unrestricted approximation rate $(\log(ep))^{3/2}/\sqrt{n}$ for bounded observations, because skewness alone attains that rate even for independent coordinates. Conversely, central symmetry alone does not improve the rate either, because nearly identical coordinates attain it even when all third moments vanish. Gains do appear once both effects are ruled out: combining a pairwise correlation gap with cancellation (or near-cancellation) of aggregate signed third moments lowers the sharp error rate to $\sqrt{\log(ep)/n} + (\log(ep))^2/n$ and widens uniform convergence from $\log(ep) = o(n^{1/3})$ to $\log(ep) = o(\sqrt{n})$.

Let $X_1,\ldots,X_n$ be independent centered random vectors in $\R^p$, where $p = p_n$ may be much larger than $n$, and consider the normalized sum and its covariance matrix
\[
 W := (W_1,\ldots,W_p)^\top := \frac{1}{\sqrt n}\sum_{i=1}^n X_i, \qquad
 \Sigma := \Cov(W) = \frac{1}{n}\sum_{i=1}^n \E[X_iX_i^\top].
\]
After marginal standardization, we assume $\Sigma_{jj} = 1$ for every $j = 1,\ldots,p$, while allowing $\Sigma$ to be singular. Let $G_\Sigma = (G_{\Sigma,1},\ldots,G_{\Sigma,p})^\top \sim N(0,\Sigma)$ be the matching centered Gaussian vector. We study the Kolmogorov distance over axis-aligned rectangles,
\begin{equation}\label{eq:intro-rectangle-error}
 \rh(W,G_\Sigma) := \sup_{A\in\mathcal R} \bigl|\Prb(W\in A) - \Prb(G_\Sigma\in A)\bigr|,
\end{equation}
where $\mathcal R$ is the class of all sets $A = \{w\in\R^p : a_j \le w_j \le b_j,\ j=1,\ldots,p\}$ with $-\infty \le a_j \le b_j \le \infty$. Write $L := \log(ep)$ and $g_\Sigma := \E\|G_\Sigma\|_\infty$, and for our opening comparison assume $\|X_i\|_\infty \le B$ almost surely for a fixed constant $B \ge 2$, setting $\xi_i := X_i/\sqrt{n}$ and $\delta := B/\sqrt{n}$. For $0 < c_0 \le 1$, we say that $\Sigma$ has a \emph{fixed two-sided correlation gap $c_0$} if $|\Sigma_{jk}| \le 1 - c_0$ for all $j \ne k$, with $c_0$ independent of $n$ and $p$ (and a \emph{fixed one-sided correlation gap $c_0$} if $\Sigma_{jk} \le 1 - c_0$ for all $j \ne k$).

Recent work without covariance restrictions \cite[Theorem~1]{CCKK26unr} establishes the benchmark
\begin{equation}\label{eq:intro-unrestricted}
 \rh(W,G_\Sigma) \le C\min\{1,\,\delta g_\Sigma L\}
\end{equation}
for an absolute constant $C > 0$, which reduces to $O(L^{3/2}/\sqrt{n})$ since $g_\Sigma \le C\sqrt{L}$. We say that the aggregate third moments cancel if the sum of the signed third moments over observations vanishes for every coordinate triple, including repeated indices. We denote this condition by $\gamma_3=0$. Table~\ref{tab:bounded-comparison} summarizes how this benchmark responds to pairwise separation and third-moment cancellation.

\begin{table}[H]
\centering
\caption{Worst-case rectangle error for fixed $B\ge2$. The rates are capped at one. The first three rows have matching examples in the small-error regimes of the cited results.}\label{tab:bounded-comparison}
\small
\begin{tabularx}{\textwidth}{@{}>{\raggedright\arraybackslash}Xll@{}}
\toprule
Assumptions & Rate & Matching example \\
\midrule
No further restrictions & $L^{3/2}/\sqrt n$ & \cite[Theorem~3]{CCKK26unr} \\
Fixed two-sided gap & $L^{3/2}/\sqrt n$ & Same example with $\Sigma=I_p$ \\
Central symmetry & $L^{3/2}/\sqrt n$ & \cite[Theorem~4]{CCKK26unr} with $r_n=m_n$ \\
Fixed two-sided gap and $\gamma_3=0$ & $\sqrt{L/n}+L^2/n$ & Corollary~\ref{cor:sharp-local} \\
\bottomrule
\end{tabularx}
\end{table}

The two negative examples behind Table~\ref{tab:bounded-comparison} operate by distinct mechanisms. In the first ($\Sigma = I_p$), each coordinate has Gaussian exceedance probability of order $1/p$ near the typical maximum of order $\sqrt{L}$. At that threshold, the relative cubic tail correction from skewness has size $L^{3/2}/\sqrt{n}$, matching the earlier independent-coordinate lower bounds of Fang and Koike~\cite{FK21} and Chernozhukov, Chetverikov, and Koike~\cite{CCK} as well as \cite[Theorem~3]{CCKK26unr}. In the second (\cite[Theorem~4]{CCKK26unr} with $r_n = m_n$), each observation is centrally symmetric, but a rare perturbation shifts the maximum of nearly identical coordinates: the shift discrepancy has order $L/\sqrt{n}$ and the density of the leading maximum has order $\sqrt{L}$, again producing an error of order $L^{3/2}/\sqrt{n}$. A pairwise correlation gap excludes this near-duplicate construction.

The last row of Table~\ref{tab:bounded-comparison} has two distinct regimes. Near its typical value, the maximum
of $p$ independent standard normals has density of order $\sqrt L$.
A lattice spacing of order $1/\sqrt n$ can therefore produce a probability
discrepancy of order $\sqrt{L/n}$. The first nonzero correction to the tail
exponent for fair signs is quartic, and at a threshold of order $\sqrt L$ it
contributes $L^2/n$. By choosing a threshold on the lattice we make the
two effects reinforce each other. They balance at $L\asymp n^{1/3}$, while
for $n^{1/3}=o(L)$ and $L=o(\sqrt n)$ the quartic term dominates and
the error still tends to zero. A fixed one-sided gap already gives the
same dimension range under cancellation, even allowing correlations
of $-1$, whereas our sharp error bound uses a two-sided gap.

Between the second and last rows of Table~\ref{tab:bounded-comparison}, the worst-case rate under a fixed two-sided gap drops from $L^{3/2}/\sqrt n$ to $\sqrt{L/n}+L^2/n$, and the sharp dimension range widens from $L=o(n^{1/3})$ to $L=o(\sqrt n)$. This raises a natural quantitative question: how much skewness can we allow before it changes the error rate, and how much before it restricts the dimension? To track small departures from exact cancellation, define the aggregate coordinate moments
\[
 \gamma_3 := \max_{1\le j,k,\ell\le p}\left|\sum_{i=1}^n \E[\xi_{ij}\xi_{ik}\xi_{i\ell}]\right|, \qquad
 \gamma_4 := \max_{1\le j\le p}\sum_{i=1}^n \E[\xi_{ij}^4].
\]
Under a fixed two-sided gap $c_0>0$, Theorem~\ref{th:local} gives
\begin{equation}\label{eq:intro-coordinate-moments}
 \rh(W,G_\Sigma) \le C_{c_0}
 \bigl(\gamma_3 g_\Sigma^3+\gamma_4 g_\Sigma^4+\delta g_\Sigma\bigr).
\end{equation}
Here $g_\Sigma\asymp_{c_0}\sqrt L$ and $\gamma_4\le\delta^2$. To measure
third-moment cancellation on the scale of the original observations $X_i$, write
\[
 \Delta_3:=\sqrt n\,\gamma_3
 =\max_{1\le j,k,\ell\le p}\left|
 \frac1n\sum_{i=1}^n \E[X_{ij}X_{ik}X_{i\ell}]\right|.
\]
For each coordinate triple $(j,k,\ell)$, including both mixed and repeated indices, we first average the signed third moments across observations and then take the absolute value. For example, taking independent observations with opposite laws (for instance, half drawn independently from the law of $X$ and the other half drawn independently from the law of $-X$) gives $\Delta_3=0$ even when the law of $X$ is skewed. By contrast, vanishing marginal third moments alone leave mixed triples uncontrolled.

Distinguishing the array's actual third-moment quantity $\Delta_3$ from a class restriction $\Delta_3\le M$ ($0\le M\le B$) makes the transition between the two endpoints sharp. For fixed $B\ge2$, Corollary~\ref{cor:partial} shows that imposing $\Delta_3\le M$ yields a worst-case rate of order $\sqrt{L/n}+M L^{3/2}/\sqrt n+L^2/n$, capped at one. At a given dimension $p$, the exact-cancellation rate in the last row of Table~\ref{tab:bounded-comparison} therefore persists when $M\lesssim 1/L+\sqrt{L/n}$, while $M\lesssim B/\sqrt L$ suffices for the bound $O(L/\sqrt n)$. As shown in the discussion following Corollary~\ref{cor:partial}, preserving the full dimension range $L=o(\sqrt n)$ requires only $M=O(n^{-1/4})$, whereas matching the exact-cancellation error rate uniformly over all $p\ge1$ requires the stricter bound $M=O(n^{-1/3})$.

Measuring moments coordinate by coordinate rather than along standardized linear contrasts (Theorem~\ref{th:gap}) matters even at a fixed gap. In the rare common-shock array of Subsection~\ref{sec:common-shock}, we have $c \ge 1/2$, $\gamma_3 = 1/(2\sqrt{nL})$, and $B_3 \asymp n^{-1/2}$ for the relative third-moment contrast bound $B_3$. When $n^{1/3} = o(L)$ and $L = o(\sqrt{n})$, the coordinate-moment bound \eqref{eq:intro-coordinate-moments} tends to zero while the relative-moment bound is trivial. Appending an independent block with a linear dependence preserves this separation for singular $\Sigma$. Theorem~\ref{th:gap} remains essential as $c \downarrow 0$, because its logarithmic gap factor stays capped whereas the coordinate-moment bound carries explicit inverse powers of $c$.

Section~\ref{sec:unbounded} treats polynomial envelopes under the averaged moment condition $n^{-1}\sum_{i=1}^n \E\|X_i\|_\infty^q \le B^q$ ($q > 2$), distinct from the per-observation condition $\max_i \E\|X_i\|_\infty^q \le B^q$ in \cite[Theorem~2]{CCKK26unr}. Under a fixed two-sided gap, Theorem~\ref{th:polynomial} and Corollary~\ref{cor:poly-ranges} establish the sharp dimension ranges $L = o(n^{\min\{1-2/q,\,1/3\}})$ in general and $L = o(n^{\min\{1-2/q,\,1/2\}})$ under central symmetry (and under $\gamma_3 = 0$ for $q > 3$). The envelope exponent $1 - 2/q$ first reaches $1/3$ at $q = 3$ and $1/2$ at $q = 4$. At $q = 4$ and fixed dimension $p$, the one-sided (and unrestricted) rate is $O(n^{-1/4})$, whereas a fixed two-sided gap improves the rate to $O(n^{-1/3})$.

Section~\ref{sec:small} pairs Propositions~\ref{prop:small} and~\ref{p:hard} to study shrinking two-sided gaps $c := 1 - \max_{j\ne k}|\Sigma_{jk}|$ and the fourth-moment ratio $\rho_4 := \gamma_4/\delta^2$. Under $\gamma_3 = 0$, Proposition~\ref{prop:small} yields a strict gain whenever $cL \to \infty$ and $\rho_4 = o(c^2)$. Conversely, Proposition~\ref{p:hard} constructs centrally symmetric arrays at intermediate gaps showing that in any uniform bound of the form $C\{\sqrt{\gamma_4}\,L f(c) + \delta\sqrt{L}\min(1/c, L)\}$, one cannot take $f(c) = o(c^{-3/4})$. Whether $c^{-3/4}$ is sufficient remains open.

Sections~\ref{sec:subexp} and~\ref{sec:proxy} collect the sub-exponential and covariance-proxy extensions. For sub-exponential coordinates with fixed tail constants and $p \asymp n^a$ ($a > 0$), the coordinate-moment bound~\eqref{eq:matched-subexp} improves the unrestricted bound $O((\log n)^{5/2}/\sqrt{n})$ of \cite[Corollary~2]{CCKK26unr} to $O((\log n)^{3/2}/\sqrt{n})$ (retaining $L_n\sqrt{L} = \log(enp)\sqrt{L}$ in the general formula). In addition, Corollaries~\ref{th:proxy}--\ref{th:tails} transfer the bounds of Theorems~\ref{th:gap}--\ref{th:polynomial} and the sub-exponential bound to a covariance proxy $T$ with positive two-sided gap $c_T$, keeping the actual Gaussian width $g_\Sigma$ at an additional linear cost $C\|\Sigma - T\|_{\max}L/c_T$.

Section~\ref{sec:main} states the bounded-observation results, presents the common-shock separation, and compares the pairwise gap with full nondegeneracy. Section~\ref{sec:unbounded} treats polynomial envelopes, sharp dimension ranges, and sub-exponential tails. Section~\ref{sec:small} analyzes shrinking gaps. Section~\ref{sec:proxy} transfers the bounds to a covariance proxy. Section~\ref{sec:envelope} and Appendices~\ref{app:h3}--\ref{ap:poly-envelope} give the proofs.

\subsection{Related Literature}\label{sec:lit}

The literature on high-dimensional Gaussian approximation over rectangles began with Chernozhukov, Chetverikov, and Kato~\cite{CCK13,CCK17}, who obtained $L^{7/6}/n^{1/6}$ for uniformly bounded observations without covariance restrictions, followed by dimension and rate improvements in Koike~\cite{Koike21}, Deng and Zhang~\cite{DZ20}, and Chernozhukov, Chetverikov, Kato, and Koike~\cite{CCKK22}. Under global nondegeneracy ($\lambda := \lambda_{\min}(\Sigma) > 0$ bounded away from zero), near-$n^{-1/2}$ rates were established by Fang and Koike~\cite{FK21}, Kuchibhotla and Rinaldo~\cite{KR20}, Lopes~\cite{Lopes22}, Chernozhukov, Chetverikov, and Koike~\cite{CCK} ($B L^{3/2}\log(n)/(\lambda\sqrt{n})$), and Aronow and Lopatto~\cite{AL} (removing $\log n$); see also Lopes, Lin, and M\"uller~\cite{LLM20} under variance decay and Fang, Koike, Liu, and Zhao~\cite{FKLZ} under three-coordinate nondegeneracy. Without covariance restrictions, Lopes and Masini~\cite{LM26} obtained $\log^{5/2}(pn)\log(n)/\sqrt{n}$ for i.i.d.\ observations, and Chernozhukov, Chetverikov, Kato, and Koike~\cite{CCKK26unr} established the sharp unrestricted benchmark~\eqref{eq:intro-unrestricted} (Theorem~1) together with matching lower bounds under skewness (Theorem~3) and central symmetry (Theorem~4). The global minimum eigenvalue $\lambda$ in \cite{AL} can be replaced by the pairwise gap $c \ge \lambda$ even for singular $\Sigma$. The improvement over the unrestricted rate comes from combining separation with third-moment cancellation.

For sharpness of dimension ranges with independent coordinates, Fang and Koike~\cite{FK21}, Koike~\cite{Koike21}, and Chernozhukov, Chetverikov, and Koike~\cite{CCK} established the $L^{3/2}/\sqrt{n}$ barrier in general, while Das and Lahiri~\cite{DL20,DL25} characterized uniform convergence ($L = o(\sqrt{n})$ under symmetry and necessary-and-sufficient moment conditions). Corollary~\ref{cor:poly-ranges} extends these sharp dimension ranges to dependent coordinates and singular covariance matrices under a fixed two-sided gap. For unbounded observations, Su and Zhao~\cite{SZ} constructed a two-dimensional nearly antipodal example showing that the sample-size power $n^{-(q-2)/(2q)}$ in Theorem~\ref{th:polynomial}\textup{(i)} cannot be improved in general even at $p = 2$, and \cite[Theorems~5 and~7]{CCKK26unr} show that the unrestricted rate $g_\Sigma n^{-(1/2-1/q)}L^{1-1/q}$ is sharp without a correlation gap even under central symmetry. Theorem~\ref{th:polynomial}\textup{(ii)} shows that a fixed two-sided gap improves the power to $n^{-(q-2)/(2(q-1))}$.

For Gaussian comparison and bootstrap transfer, Chernozhukov, Chetverikov, and Kato~\cite{CCK15} obtained $\rh(G_\Sigma, G_T) \le C\Delta^{1/3}L^{2/3}$ without covariance restrictions, while Lopes~\cite{Lopes22}, Chernozhukov, Chetverikov, and Koike~\cite{CCK}, and Lopes and Masini~\cite{LM26} obtained nearly linear bounds under global nondegeneracy or alternative discrepancy metrics; see \cite{CCKK23} for a survey. Retaining $\Delta = \|\Sigma - T\|_{\max}$, Lemma~\ref{lem:gaussian-comparison} and Corollaries~\ref{th:proxy}--\ref{th:tails} achieve linear dependence $\Delta L/c_T$ for singular covariances under a two-sided proxy gap. Finally, building on our bounded-summand bound under a one-sided correlation gap, Chernozhukov and Chetverikov~\cite{CC26mod} establish high-dimensional moderate-deviation and multiplier bootstrap bounds over rectangles, including for coordinatewise self-normalized sums under finite envelope moments.

\subsection{Notation}\label{sec:notation}

For a vector \(x\in\R^p\), write
\(\|x\|_2:=(\sum_{j=1}^p x_j^2)^{1/2}\) and
\(\|x\|_\infty:=\max_{1\le j\le p}|x_j|\). We also write \(\|x\|\) for the Euclidean norm \(\|x\|_2\). Inequalities between vectors are understood coordinatewise. For a matrix \(A\),
write \(\|A\|_{\max}:=\max_{j,k}|A_{jk}|\) and
\(\|A\|_{\op}:=\sup_{\|x\|_2=1}\|Ax\|_2\). For symmetric matrices
\(A,B\), write \(A\preceq B\) if \(B-A\) is positive semidefinite.
For any positive semidefinite matrix \(T\), \(G_T\) denotes a
centered Gaussian vector with covariance \(T\). Throughout the paper,
\(L=\log(ep)\) and \(g_\Sigma=\E\|G_\Sigma\|_\infty\). We write
\(\log_+ x:=\max\{0,\log x\}\) for \(x>0\) and \(\ind_E\) for the
indicator of an event \(E\). For positive \(a,b\), we write
\(a\lesssim b\) if \(a\le Cb\) for an absolute constant \(C>0\), and
\(a\asymp b\) if both \(a\lesssim b\) and \(b\lesssim a\) hold. A
subscript on a constant or a comparison sign indicates the parameters
on which the constant may depend.

\section{Rectangle bounds and the role of moments}\label{sec:main}

We begin by stating the baseline setting for this section.

\begin{assumption}[Bounded summands]\label{ass:bounded}
The random vectors $\xi_1,\ldots,\xi_n \in \R^p$ are independent and centered, and their sum $W := \sum_{i=1}^n \xi_i$ has covariance matrix $\Sigma := \Cov(W)$ with unit diagonal, $\Sigma_{jj} = 1$ for all $j = 1,\ldots,p$. Moreover, $\|\xi_i\|_\infty \le \delta$ almost surely for each $i = 1,\ldots,n$ and some $\delta > 0$.
\end{assumption}

Positive marginal variances can always be standardized to one without loss of generality because positive diagonal scaling maps axis-aligned rectangles to axis-aligned rectangles.

Recall from Section~1 the rectangle distance $\rh(W,G_\Sigma)$, the logarithmic dimension factor $L = \log(ep)$, the Gaussian width $g_\Sigma = \E\|G_\Sigma\|_\infty$, and the coordinate moments
\[
 \gamma_3 = \max_{1 \le j,k,\ell \le p}\Bigl|\sum_{i=1}^n \E[\xi_{ij}\xi_{ik}\xi_{i\ell}]\Bigr|,\qquad
 \gamma_4 = \max_{1 \le j \le p} \sum_{i=1}^n \E[\xi_{ij}^{\,4}].
\]
We define the \emph{two-sided correlation gap}
\[
 c := 1 - \max_{j \ne k} |\Sigma_{jk}|,
\]
with the convention $c = 1$ when $p = 1$. Notice that in the definition of $\gamma_3$, the sum over $i = 1,\ldots,n$ sits inside the absolute value. This ordering allows third moments to cancel across summands, including cancellation of mixed moments involving three distinct coordinates.

\subsection{Bounded summands under one- and two-sided correlation gaps}

For the general bounded-summand rate, we do not need to rule out correlations near $-1$. An upper bound on the correlations already suffices. To capture this one-sided separation, we define the \emph{one-sided correlation gap}
\[
 c_+ := 1 - \max\bigl(\{0\} \cup \{\Sigma_{jk} : j < k\}\bigr).
\]
Including $0$ in the maximum caps $c_+$ at $1$ when all off-diagonal correlations are negative and sets $c_+ = 1$ when $p = 1$. Thus $c_+ > 0$ means that all pairwise correlations stay strictly below $1$.

Before stating our first theorem, it is helpful to see why a one-sided gap suffices in general and where a two-sided gap helps. When we approximate a rectangle indicator by a smooth logistic function, the upper-threshold and lower-threshold constraints separate into two halves. On each half, all off-diagonal Hessian entries of the log-sum-exp potential share the same sign, so keeping $\Sigma_{jk} \le 1 - c_+$ already controls the boundary curvature and yields the general rate $\delta g_\Sigma L$ at a fixed positive one-sided gap. When the aggregate third moments vanish ($\gamma_3 = 0$), the approximation error is governed by the fourth-order remainder along the interpolation path. Imposing a two-sided gap $c > 0$ keeps every pair of non-antipodal face normals separated in angle, which caps the integrated fourth-order remainder at a logarithmic factor depending only on $c$.

At a fixed gap $c_0 \in (0,1]$, Theorem~\ref{th:one-sided} below gives $\rh(W,G_\Sigma) \le C_{c_0}\delta g_\Sigma L$ for general summands under either gap (matching the unrestricted benchmark~\eqref{eq:intro-unrestricted}), and improves this under vanishing aggregate third moments ($\gamma_3 = 0$) to $C_{c_0}\delta g_\Sigma\sqrt{L H}$ under a one-sided gap $c_+ \ge c_0$ and to $C_{c_0}\delta g_\Sigma\sqrt{L}$ under a two-sided gap $c \ge c_0$, where $H := \min\{L,\,1+\log_+(1/(\delta L))\}$. Thus a fixed one-sided gap already yields the sharp dimension range $L = o(\sqrt{n})$ under cancellation, while part~\textup{(ii)} removes the factor $\sqrt H$. Theorem~\ref{th:local} below gives a further improvement under the two-sided gap.

\begin{theorem}[Bounded summands under one- and two-sided correlation gaps]\label{th:one-sided}
Suppose Assumption~\ref{ass:bounded} holds. There exists an absolute constant $C > 0$ such that the following two bounds hold:
\begin{enumerate}
\item[\textup{(i)}] \textup{(One-sided gap)} Suppose that the one-sided correlation gap is positive, that is, $c_+ > 0$. Define the gap-capped factor $K_+$ and the logarithmic factor $J_+$ by
\[
 K_+ := \min\{1/c_+, L\},\qquad
 J_+ := \min\left\{L,\, 1 + \log_+\frac{\sqrt{K_+}}{\delta L}\right\}.
\]
Then we have that
\begin{equation}\label{eq:one-sided-width}
 \rh(W,G_\Sigma) \le C \min\left\{1,\,
 \delta g_\Sigma\left[L\ind_{\{\gamma_3>0\}} + \sqrt{K_+ L J_+}\right]\right\}.
\end{equation}
\item[\textup{(ii)}] \textup{(Two-sided gap)} Suppose in addition that the two-sided correlation gap is positive, that is, $c > 0$. Define $d_c := c(2-c)$ and $J_c := 1 + \log(1/d_c)$. Then the logarithmic factor $J_+$ in \eqref{eq:one-sided-width} can be capped by $J_c$; namely, we have that
\begin{equation}\label{eq:two-sided-width-cancellation}
 \rh(W,G_\Sigma) \le C \min\left\{1,\,
 \delta g_\Sigma\left[L\ind_{\{\gamma_3>0\}} +
               \sqrt{K_+ L \min\{J_+, J_c\}}\right]\right\}.
\end{equation}
\end{enumerate}
\end{theorem}

For a concrete illustration, suppose that $\delta = B/\sqrt{n}$ and $p \asymp n^\alpha$ for fixed $B \ge 1$ and $\alpha > 0$, in which case $H \asymp \log n$. At any fixed gap $c_0$, the width estimate in Section~\ref{sec:one-sided-proof} shows that $g_\Sigma \asymp_{c_0} \sqrt{L}$. Therefore, when $\gamma_3 = 0$, the one-sided bound \eqref{eq:one-sided-width} has order $(\log n)^{3/2}/\sqrt{n}$, whereas the two-sided bound \eqref{eq:two-sided-width-cancellation} improves this to $(\log n)/\sqrt{n}$. The sharp order from Corollary~\ref{cor:sharp-local} in this example is $\sqrt{(\log n)/n}$. Under this cancellation, both fixed-gap bounds guarantee convergence to zero whenever $\delta L \to 0$, since $x\sqrt{1 + \log_+(1/x)} \to 0$ as $x \downarrow 0$. Retaining $g_\Sigma$ rather than replacing it by $\sqrt{L}$ also preserves the distinction between covariances of different widths when the gap decreases.

\subsection{Relative moments and gap-sensitive bounds}

Envelope bounds treat every coordinate as if it routinely achieves its worst-case magnitude $\delta$. When the third and fourth moments of the summands are much smaller than $\delta$ and $\delta^2$, the envelope bounds of Theorem~\ref{th:one-sided} are overly conservative. Along the calibrated interpolation path, two Gaussian integrations by parts differentiate twice in a repeated random direction, which produces third- and fourth-moment matrices evaluated along linear contrasts. To describe these moments, fix a coordinate index $j \in \{1,\ldots,p\}$ and define the three $p \times p$ matrices
\begin{align*}
 T_j &:= \sum_{i=1}^n \E[\xi_{ij}\,\xi_i\xi_i^\top],&
 Q_j &:= \sum_{i=1}^n \E[\xi_{ij}^2\,\xi_i\xi_i^\top],&
 \widetilde Q_j &:= \sum_{i=1}^n \E[\xi_{ij}^2]\,\E[\xi_i\xi_i^\top].
\end{align*}
For any contrast vector $u \in \R^p$ normalized to have unit variance, meaning $u^\top \Sigma u = 1$, the quadratic form $u^\top T_j u = \sum_{i=1}^n \E[\xi_{ij}(u^\top \xi_i)^2]$ is a signed third moment mixing coordinate $j$ with the squared contrast. The two fourth-moment matrices $Q_j$ and $\widetilde Q_j$ correspond to whether the squared coordinate $\xi_{ij}^2$ and the squared contrast $(u^\top \xi_i)^2$ come from the same observation or from independent copies of that observation.

We call nonnegative numbers $s_3, s_4 \ge 0$ \emph{relative moment bounds} if, for every coordinate $j = 1,\ldots,p$, the matrices $T_j$, $Q_j$, and $\widetilde Q_j$ are dominated by $\Sigma$ in the Loewner order, in the sense that
\begin{equation}\label{eq:relative-moments}
 -s_3\Sigma \preceq T_j \preceq s_3\Sigma,\qquad
 Q_j \preceq s_4\Sigma,\qquad
 \widetilde Q_j \preceq s_4\Sigma .
\end{equation}
Write $B_3$ for the least admissible value of $s_3$ and $B_4$ for the least admissible value of $s_4$. Letting $D := (\Sigma^\dagger)^{1/2}$ denote the inverse square root of $\Sigma$ on its range and zero on its kernel, we can express $B_3$ and $B_4$ explicitly as operator norms:
\[
 B_3 = \max_{1 \le j \le p} \|D T_j D\|_{\op},\qquad
 B_4 = \max_{1 \le j \le p} \max\bigl\{\|D Q_j D\|_{\op},\, \|D \widetilde Q_j D\|_{\op}\bigr\}.
\]
This representation is exact because any null direction of $\Sigma$ has zero variance in every centered summand $\xi_i$, so all three matrices $T_j$, $Q_j$, and $\widetilde Q_j$ vanish on the kernel of $\Sigma$. By homogeneity, among all contrasts $u$ with variance at most $v$, the largest absolute third-moment form $|u^\top T_j u|$ is $v B_3$, and the largest of the two fourth-moment forms is $v B_4$, maximizing also over $j$. The signed sum in $T_j$ retains cancellation across summands. In particular, $B_3 = 0$ if and only if $\gamma_3 = 0$, because the entries of $T_j$ are precisely the aggregate third moments with first index $j$.

Two quantities track how the relative-moment bound depends on the two-sided gap $c$. First, in the nontrivial regime $\delta L \le g_\Sigma$, smoothing the rectangle boundary at width $h \ge A\delta$, for an absolute constant $A$, costs at most $C h g_\Sigma \kappa$, where
\[
 \kappa := \min\{1/c, L\}.
\]
Second, integrating the fourth-order remainder up to the earlier of the finite-time cutoff and the gap cutoff produces the logarithmic factor
\[
 H_c(a) := \min\!\left\{1 + \log_+\frac{\sqrt{\kappa}}{a L},\; J_c\right\}, \qquad a > 0,
\]
where $J_c = 1 + \log(1/d_c)$ is the two-sided gap factor from Theorem~\ref{th:one-sided}. At $c = 0$, we set $1/c = J_c = +\infty$, and at $a = 0$, we interpret $a\sqrt{H_c(a)}$ as $0$ by continuity. Because the moments in \eqref{eq:relative-moments} are already normalized by $\Sigma$, the third-moment term in the next theorem carries no inverse power or logarithm of the gap.

\begin{theorem}[Gap-sensitive bound with relative moments]\label{th:gap}
Suppose Assumption~\ref{ass:bounded} holds, let $s_3, s_4 \ge 0$ satisfy the relative-moment condition \eqref{eq:relative-moments}, and write $a := \sqrt{s_4}$. Then there exists an absolute constant $C > 0$ such that, uniformly over covariance matrices with two-sided gap $c\in[0,1]$, the rectangle distance $\rh(W,G_\Sigma)$ satisfies
\begin{equation}\label{eq:operator-gap}
 \rh(W,G_\Sigma) \le C \min\{1, \mathcal{B}(c)\},\qquad
 \mathcal{B}(c) := g_\Sigma\left(s_3 L + a\sqrt{L \kappa H_c(a)} + \delta \kappa\right).
\end{equation}
In particular, whenever the two-sided gap is positive ($c > 0$), we obtain the simplified bound
\[
 \rh(W,G_\Sigma) \le C g_\Sigma\left\{s_3 L
 + \sqrt{s_4 L \kappa \{1 + \log(1/c)\}} + \delta \kappa\right\}.
\]
\end{theorem}

In the bound \eqref{eq:operator-gap}, the coefficient $g_\Sigma L$ multiplying $s_3$ depends on $\Sigma$ only through its Gaussian width. The coordinate envelope $\delta$ still sets the smallest admissible smoothing bandwidth, which accounts for the final term $\delta g_\Sigma \kappa$. Under the envelope condition $|\xi_{ij}|\le\delta$, we may take $s_3=\delta\ind_{\{\gamma_3>0\}}$ and $s_4=\delta^2$ in \eqref{eq:relative-moments}. Since $\kappa\le L$ and $H_c(\delta)\ge1$, the boundary cost $\delta g_\Sigma\kappa$ is absorbed into $\delta g_\Sigma\sqrt{L\kappa H_c(\delta)}$, giving
\[
 \rh(W,G_\Sigma)\le C\delta g_\Sigma
 \left[L\ind_{\{\gamma_3>0\}}
 +\sqrt{L\kappa H_c(\delta)}\right].
\]
At any fixed positive gap $c\ge c_0>0$, this recovers the rates in Theorem~\ref{th:one-sided}\textup{(ii)}, namely $C_{c_0}\delta L^{3/2}$ in general and $C_{c_0}\delta L$ under exact aggregate cancellation. When $c$ decreases, however, the bound above can be weaker than \eqref{eq:two-sided-width-cancellation}, since $K_+\le\kappa$ and $\min\{J_+,J_c\}\le H_c(\delta)$.

\subsection{Coordinate moments at a positive gap}

In Theorem~\ref{th:gap}, the coefficient $g_\Sigma L$ of the signed third-moment bound carries no inverse-gap factor. Even so, a single standardized contrast can make the relative third moment large even when all aggregate coordinate third moments are small. Testing $T_j$ on pairs of coordinate basis vectors shows that $\gamma_3 \le B_3$, and testing $Q_j$ on the $j$th coordinate vector shows that $\gamma_4 \le B_4$. When a rare common shock inflates the moments of a single standardized contrast while leaving all individual coordinate moments small, $B_3$ can be much larger than $\gamma_3$. To work directly with the coordinate moments $\gamma_3$ and $\gamma_4$, however, our proof must estimate derivatives entry by entry on translated Gaussian faces of codimension up to three. As the two-sided gap $c$ shrinks toward zero, the geometric separation of these faces degrades, which introduces explicit inverse powers of $c$. The next theorem quantifies that trade-off.

\begin{theorem}[Coordinate moments at a positive gap]\label{th:main}
Suppose Assumption~\ref{ass:bounded} holds and that the two-sided correlation gap is positive, that is, $c > 0$. Define
\begin{equation}\label{eq:main}
 \mathcal{M}(c) :=
 g_\Sigma\left[
 L \min\!\left\{B_3, \frac{\gamma_3}{c^{7/2}}\right\}
 + \frac{\sqrt{\gamma_4 L} + \delta}{c^{17/6}}\right].
\end{equation}
Then there exists an absolute constant $C > 0$ such that
\[
 \rh(W,G_\Sigma) \le C \min\{1, \mathcal{M}(c)\}.
\]
In particular, replacing $B_3$ by $\delta$ in \eqref{eq:main} yields a bound that depends only on the coordinate moments $\gamma_3, \gamma_4$, the envelope $\delta$, the width $g_\Sigma$, and the gap $c$. The estimate holds in arbitrary dimension $p$, including when $\Sigma$ is singular.
\end{theorem}

At any fixed positive gap $c \ge c_0 > 0$, Theorem~\ref{th:main} simplifies to
\[
 \rh(W,G_\Sigma) \le C_{c_0} g_\Sigma\bigl(\gamma_3 L + \sqrt{\gamma_4 L} + \delta\bigr),
\]
where $g_\Sigma \asymp_{c_0} \sqrt{L}$ by the width estimate in Section~\ref{sec:one-sided-proof}. Even when the gap $c$ decreases with $n$ or $p$, both Theorem~\ref{th:gap} and Theorem~\ref{th:main} retain the potentially smaller Gaussian width $g_\Sigma$. Also, nonzero skewness is absorbed into the fourth-moment and envelope term of \eqref{eq:main} whenever the approximate cancellation condition
\[
 \gamma_3 \sqrt{L} \le c^{2/3}\bigl(\sqrt{\gamma_4} + \delta/\sqrt{L}\bigr)
\]
holds. The exponents $7/2$ and $17/6$ in \eqref{eq:main} are upper bounds obtained in Appendix~\ref{sec:constants} by counting translated Gaussian faces and integrating the sharper of two fourth-order estimates at each interpolation time. Because Theorem~\ref{th:gap} maintains a capped logarithmic factor as $c \downarrow 0$, combining Theorems~\ref{th:gap} and~\ref{th:main} yields, for any admissible pair $(s_3,s_4)$ satisfying \eqref{eq:relative-moments} (and in particular for $(B_3,B_4)$), the joint bound
\begin{equation}\label{eq:combined}
 \rh(W,G_\Sigma) \le C \min\{1, \mathcal{B}(c), \mathcal{M}(c)\},\qquad c > 0.
\end{equation}

The fourth moment enters Theorem~\ref{th:main} through its square root.
To obtain a bound linear in the fourth moment, we exploit two additional
observations. First, as the Gaussian perturbation along the interpolation
path becomes smaller, the dominant contribution to the Gaussian surface
integrals becomes increasingly localized near the point being perturbed
(see the proof of Lemma~\ref{lem:local-tubes}).
Second, in estimating the term involving the aggregate third moments,
we exploit further cancellation between boundary contributions
associated with the same face of codimension three
(see the proof of Lemma~\ref{lem:local-cubic}).
The resulting improvement is significant even for independent coordinates.

\begin{localresult}[A bound linear in the fourth moment]\label{th:local}
Suppose Assumption~\ref{ass:bounded} holds and $c>0$. Then, for an absolute
constant $C$,
\begin{equation}\label{eq:width-linear}
 \rh(W,G_\Sigma) \le Cg_\Sigma\left[
 \min\!\left\{B_3 L, \frac{\gamma_3 g_\Sigma^2}{c^4}\right\}
 + \frac{\gamma_4 g_\Sigma^3}{c^7} + \frac{\delta}{c^{17/6}}\right].
\end{equation}
\end{localresult}

Choosing the second entry of the minimum gives a bound involving dimension
only through $g_\Sigma$ for a prescribed gap. At a fixed gap,
$g_\Sigma\asymp_{c_0}\sqrt L$, so the width still grows with dimension.
The gain comes from replacing $\sqrt{\gamma_4}L$ by $\gamma_4 L^2$
when $\gamma_4 L^2$ is small. In particular,
\begin{equation}\label{eq:fixed-local}
 \rh(W,G_\Sigma)\le C_{c_0}
 \bigl(\gamma_3 L^{3/2}+\gamma_4 L^2+\delta\sqrt L\bigr),
 \qquad c\ge c_0>0 .
\end{equation}
Theorem~\ref{th:main} remains useful when the gap decreases. The exponents
of $1/c$ in the two bounds are sufficient for the respective arguments.
Their optimality remains open. Subsection~\ref{sec:linear-fourth} proves
Theorem~\ref{th:local}.

We next ask whether either of the last two terms of \eqref{eq:fixed-local}
can be omitted under exact cancellation. A single example with independent
coordinates shows why we need both. For $B\ge1$, let
$\mathcal C_0(n,p,B,c_0)$ consist of the independent centered arrays
$X_1,\ldots,X_n$ such that $\|X_i\|_\infty\le B$ almost surely, the
normalized sum has unit marginal variances and gap $c\ge c_0$, and
$\gamma_3=0$. Write $\mathcal C_{\rm sym}$ for the subclass in which
each $X_i$ is centrally symmetric.

\begin{sharpresult}[Sharp rate under cancellation]\label{cor:sharp-local}
For all $n,p\ge1$, $B\ge1$, and $0<c_0\le1$, define
\[
 r_{n,p}(B):=\min\left\{1,\ B\sqrt{L/n}+B^2L^2/n\right\}.
\]
There are constants $a>0$ absolute and $C_{c_0}>0$ depending only on $c_0$
such that
\begin{equation}\label{eq:sharp-local}
 a r_{n,p}(B)
 \le \sup_{\mathcal C_{\rm sym}}\rh(W,G_\Sigma)
 \le \sup_{\mathcal C_0}\rh(W,G_\Sigma)
 \le C_{c_0} r_{n,p}(B).
\end{equation}
The lower bound holds already for $\Sigma=I_p$.
\end{sharpresult}

For fixed $B$ the two contributions are comparable at $L\asymp n^{1/3}$.
Below this scale the spacing of the lattice governs the worst-case error.
Above it the fourth-order correction to a scalar tail governs the error,
until the probability cap at one becomes effective at $L\asymp\sqrt n$.
The proof in Subsection~\ref{sec:sharp-signs} uses the same threshold for both
contributions. For fixed $B$, i.i.d.\ observations with independent fair
signs attain the rate up to constants depending on $B$.

Corollary~\ref{cor:sharp-local} settles the exact-cancellation endpoint $\gamma_3=0$, while the fixed-gap bound \eqref{eq:fixed-local} of Theorem~\ref{th:local} already supplies an upper bound whenever third moments are small but nonzero. A natural question is whether the cubic term $\gamma_3 L^{3/2}$ in \eqref{eq:fixed-local} is actually attained at every allowed level of skewness, or whether it can be sharpened when the aggregate third moments decay with $n$. Recall that $\Delta_3=\sqrt n\,\gamma_3$. Because each coordinate has average second moment one, the envelope bound $\|X_i\|_\infty\le B$ and Cauchy--Schwarz imply $\Delta_3\le B$. For $0\le M\le B$, let $\mathcal C_{\le M}(n,p,B,c_0)$ be the class obtained from $\mathcal C_0(n,p,B,c_0)$ by replacing exact cancellation ($\gamma_3=0$) with the class restriction $\Delta_3\le M$. Thus $M=0$ recovers $\mathcal C_0$ and $M=B$ imposes no third-moment restriction beyond the envelope bound.

\begin{sharpresult}[Sharp rate under partial cancellation]\label{cor:partial}
For all $n,p\ge1$, $B\ge2$, $0<c_0\le1$, and $0\le M\le B$,
\[
 \sup_{\mathcal C_{\le M}}\rh(W,G_\Sigma)
 \asymp_{c_0}
 \min\left\{1,\ B\sqrt{\frac{L}{n}}
       +\frac{M L^{3/2}}{\sqrt n}+\frac{B^2L^2}{n}\right\}.
\]
The lower bound holds with an absolute constant even for $\Sigma=I_p$.
\end{sharpresult}

Corollary~\ref{cor:partial} shows that the upper bound from \eqref{eq:fixed-local} is sharp across the entire range $0\le M\le B$: the worst-case error over $\mathcal C_{\le M}$ is governed by three distinct contributions, capped at one. The first term $B\sqrt{L/n}$ reflects the lattice spacing, the second term $M L^{3/2}/\sqrt n$ reflects the cubic tail shift from remaining skewness, and the third term $B^2 L^2/n$ reflects the fourth-order tail correction. Because the bound is a supremum over $\mathcal C_{\le M}$, different families of examples supply the lower bound in different regimes: independent fair signs attain the lattice and fourth-order terms whenever they dominate, whereas tuned skewed two-point variables with independent coordinates attain the cubic term whenever it dominates.

For fixed $B\ge2$, the worst-case error over $\mathcal C_{\le M}$ tends to zero if and only if $M L^{3/2}/\sqrt n+L^2/n\to0$. In particular, when $M\asymp n^{-\beta}$ with $\beta\ge0$, the sharp dimension range for uniform convergence is
\[
 L=o\bigl(n^{\min\{(1+2\beta)/3,\,1/2\}}\bigr).
\]
The dimension range therefore already reaches the full exact-cancellation range $L=o(\sqrt n)$ at $\beta=1/4$, that is, whenever $M=O(n^{-1/4})$.

Preserving the dimension range, however, requires less cancellation than preserving the error rate uniformly in dimension. Consider the boundary case $M=n^{-1/4}$ and $L\asymp n^{1/3}$ for fixed $B$. Here $L$ lies well inside $o(\sqrt n)$, yet the cubic term $M L^{3/2}/\sqrt n$ has order $n^{-1/4}$, whereas under exact cancellation ($M=0$) the lattice and fourth-order terms balance at the strictly smaller order $n^{-1/3}$. More generally, before capping at one, the ratio of the cubic term to the sum of the two cancellation terms is
\[
 \frac{M L^{3/2}/\sqrt n}{B\sqrt{L/n}+B^2 L^2/n}
 = \frac{M}{B}\,\frac{L}{1+(B/\sqrt n)L^{3/2}}.
\]
For fixed $B$, this ratio attains its largest order $M n^{1/3}$ at $L\asymp n^{1/3}$, where the exact-cancellation rate $n^{-1/3}$ is still vanishing so the cap at one is inactive. Thus the worst-case error over $\mathcal C_{\le M}$ matches the exact-cancellation rate uniformly over all $p\ge1$ if and only if $M=O(n^{-1/3})$. Subsection~\ref{sec:partial-lower} proves the lower bound in Corollary~\ref{cor:partial} by combining Corollary~\ref{cor:sharp-local} with independent two-point variables of tuned skewness.

\subsection{A fixed gap at which the coordinate moments give a sharper rate}\label{sec:common-shock}

A rare common shock can barely disturb any triple of coordinates and yet account for most of the variance of a single linear contrast. We now construct a simple bounded array with a correlation gap bounded away from zero for which this phenomenon separates the upper bounds of Theorems~\ref{th:gap} and~\ref{th:main} by a factor of $\sqrt{L}$ (recall that $L = \log(ep)$).

Take $m\ge2$, set $p=m+1$, and define $\eta:=L^{-1/2}$. Let $W = n^{-1/2}\sum_{i=1}^n X_i$, where the observations $X_1,\ldots,X_n$ are independent copies of a random vector $X = (S, Y_1, \ldots, Y_m) \in \{-1,1\}^{m+1}$ generated as follows. Draw $S$ as a fair sign. Conditional on $S = -1$, draw $Y_1,\ldots,Y_m$ as independent fair signs. Conditional on $S = 1$, draw $Y_1,\ldots,Y_m$ as independent fair signs with probability $1 - \eta$, and set all $Y_j$ equal to a single common fair sign with probability $\eta$.

The common-shock branch has probability $\eta/2$. On this branch $S=1$ and $Y_jY_k=1$ for all $j\ne k$. On each of the other branches, distinct $Y_j,Y_k$ are independent and centered, so $\E[Y_jY_k]=\E[S Y_jY_k]=\eta/2$ after averaging over the branches. Conditional sign symmetry makes every third moment involving three $Y$'s vanish, and any repeated coordinate in a triple leaves a centered sign. We also have $\E[S Y_j]=0$ for every $j$. For $\xi_i=X_i/\sqrt n$, every squared coordinate equals $1/n$, so $Q_j=\widetilde Q_j=\Sigma/n$ for every $j$. Together these identities give
\[
 c = 1 - \frac{\eta}{2},\qquad
 \gamma_3 = \frac{\eta}{2\sqrt{n}},\qquad
 B_4 = \gamma_4 = \frac{1}{n},\qquad
 \delta = \frac{1}{\sqrt{n}}.
\]
To test the signed third-moment matrix for coordinate $S$, take $R:=\sum_{j=1}^m Y_j$ and standardize it to $Z:=R/\sqrt{\Var(R)}$. The $m(m-1)$ off-diagonal terms in $R^2$ contribute $m(m-1)\eta/2$ to both $\E[R^2]$ and $\E[SR^2]$. The $m$ diagonal terms contribute $m$ to the first expectation and zero to the second. Thus
\[
 \E[S Z^2] = \frac{(m-1)\eta/2}{1 + (m-1)\eta/2} \longrightarrow 1
 \qquad\text{as } m \to \infty.
\]
The quadratic form for this contrast is $n\,\E[(S/\sqrt n)(Z/\sqrt n)^2]=\E[S Z^2]/\sqrt n$. Hence $B_3\ge\E[S Z^2]/\sqrt n$, and the envelope bound $B_3\le\delta=1/\sqrt n$ gives $B_3\asymp n^{-1/2}$.

Since $c\ge1/2$, the Gaussian width satisfies $g_\Sigma\asymp\sqrt L$. Before capping at $1$, the relative-moment bound $\mathcal{B}(c)$ in Theorem~\ref{th:gap} therefore has order $L^{3/2}/\sqrt{n}$, whereas the coordinate-moment bound $\mathcal{M}(c)$ in Theorem~\ref{th:main} has order $L/\sqrt{n}$. When $n^{1/3}=o(L)$ and $L=o(n^{1/2})$, Theorem~\ref{th:main} establishes convergence to zero while the bound in Theorem~\ref{th:gap} is trivial. The same separation of upper bounds holds with singular covariance. To see this, append an independent block $(U_1,U_2,(U_1+U_2)/\sqrt2)$ formed from independent fair signs. Its third coordinate is a linear combination of the first two, and its largest pairwise correlation is $1/\sqrt2$. The block adds no third moments, and its bounded coordinates preserve the orders of the envelope and the fourth moments.

When the centered coordinates within each observation are independent, $\Sigma=I_p$ and the two moment notions coincide. Only the $(j,j)$ entry of $T_j$ can be nonzero. Both $Q_j$ and $\widetilde Q_j$ are diagonal, Cauchy--Schwarz bounds their diagonal entries by $\gamma_4$, and $\max_j(Q_j)_{jj}=\gamma_4$. Hence $B_3=\gamma_3$ and $B_4=\gamma_4$.

Two examples with independent coordinates and i.i.d.\ summands $\xi_i=X_i/\sqrt n$ illustrate the resulting gains. First, take standardized centered Bernoulli coordinates with success probability $\theta:=1/2+1/(8\sqrt L)$. The standardized third moment $(1-2\theta)/\sqrt{\theta(1-\theta)}$ is nonzero and of order $L^{-1/2}$ in absolute value. The coordinates are uniformly bounded, so Theorems~\ref{th:gap} and~\ref{th:main} both give the order $O(L/\sqrt n)$. Second, take symmetric coordinates whose magnitudes before variance normalization equal $b:=\sqrt L$ with probability $b^{-4}$ and $1$ otherwise. Their fourth moment before normalization is $2-b^{-4}$, and their variance is between $1$ and $2$. After normalization, the fourth moments stay bounded and the envelope for $\xi_i$ has order $\sqrt{L/n}$. Theorems~\ref{th:gap} and~\ref{th:main} both give $O(L/\sqrt n)$. Theorem~\ref{th:local} gives $O(L/\sqrt n+L^2/n)$, of the same order in the consistency range. Using the envelope alone in Theorem~\ref{th:one-sided}\textup{(ii)} gives $O(L^{3/2}/\sqrt n)$.

Regarding sharpness for bounded summands $\|X_i\|_\infty \le B$, the independent-coordinate lower bounds of Chernozhukov, Chetverikov, and Koike \cite[Proposition~2.1]{CCK} and Fang and Koike \cite{FK21} (see also \cite{CCKK26unr}) match the rate $B L^{3/2}/\sqrt{n}$ in the small-error regime. For fixed $B$, the consistency thresholds $L = o(n^{1/3})$ in the general class ($B \ge 2$) and $L = o(\sqrt{n})$ under aggregate third-moment cancellation ($B \ge 1$) are sharp. Corollaries~\ref{cor:sharp-local} and~\ref{cor:partial} give the matching error rates under exact and partial cancellation at a fixed two-sided gap. The optimal dependence on a shrinking gap remains open.

\subsection{Comparison with bounds under full nondegeneracy}\label{sec:full-comparison}

To compare our results on the same scale as earlier bounded-summand bounds under full nondegeneracy, write $\xi_i = X_i/\sqrt{n}$ with $\|X_i\|_\infty \le B$, so that $\delta = B/\sqrt{n}$. Let $\lambda := \lambda_{\min}(\Sigma) > 0$ denote the minimum eigenvalue of $\Sigma$, that is, the smallest variance among all unit-norm linear contrasts. For $n, p \ge 3$, Chernozhukov, Chetverikov, and Koike \cite[Corollary~2.1]{CCK} establish the bound
\[
 \rh(W,G_\Sigma) \le C\,\frac{B L^{3/2}}{\lambda \sqrt{n}} \log n .
\]
Their independent-coordinate lower bound in \cite[Proposition~2.1]{CCK} shows that the dependence on $B$ and $L$ is sharp in growing-dimensional regimes. Under the same full-nondegeneracy assumption, Aronow and Lopatto \cite[Theorem~1.1]{AL} remove the factor $\log n$ while retaining the factor $1/\lambda$.

From a spectral perspective, the pairwise correlation gap replaces a global minimum-eigenvalue requirement with a local $2 \times 2$ minimum-eigenvalue requirement. Since the marginal variances equal one, the smaller eigenvalue of the $2 \times 2$ covariance matrix of any two coordinates $j$ and $k$ is $1 - |\Sigma_{jk}|$. The minimum of these pairwise eigenvalues is precisely the two-sided correlation gap $c$, and we always have $\lambda \le c$ because a contrast supported on two coordinates is also a contrast in $\R^p$. For example, if $X$ and $Y$ have unit variance and correlation $-1/2$, then the three-coordinate vector $(X, Y, -(X+Y))$ has unit marginal variances, $\lambda = 0$, and $c = 1/2$.

Theorem~\ref{th:gap} provides a direct comparison for every $c > 0$. Setting $s_3 = \delta$ and $s_4 = \delta^2$ in the bound \eqref{eq:operator-gap}, and using $\kappa \le 1/c$ together with $H_c(\delta) \le 1 + \log(1/c) \le 1/c$, we obtain that
\[
 \rh(W,G_\Sigma) \le C \min\!\left\{1,\, \frac{B L^{3/2}}{c \sqrt{n}}\right\}.
\]
Thus the pairwise correlation gap $c$ can directly replace the full minimum eigenvalue $\lambda$ in the bound of Aronow and Lopatto \cite{AL}, extending it to singular covariance matrices. In addition, the sharper expression \eqref{eq:operator-gap} automatically captures third-moment cancellation: at any fixed positive gap $c \ge c_0 > 0$, vanishing aggregate third moments allow us to set $s_3 = 0$, giving $C_{c_0} B L / \sqrt{n}$. Theorem~\ref{th:main} shows that sufficiently small nonzero coordinate third moments yield the same order.

\section{Unbounded observations}\label{sec:unbounded}

In this section, we extend our bounded-summand results to two common unbounded tail settings: polynomial envelopes on the summand maximum and sub-exponential tails on the individual coordinates. Under polynomial envelopes, we show that a two-sided correlation gap yields a strictly faster convergence rate than a one-sided gap, and we determine the exact dimension ranges in which uniform Gaussian approximation holds under a fixed two-sided gap.

\subsection{Polynomial envelopes}\label{sec:polynomial-envelopes}

Let $W=\sum_{i=1}^n\xi_i$ be a sum of independent centered vectors, and suppose that $\Sigma=\Cov(W)$ has unit diagonal. For $q>2$, measure the tails of the summands by
\[
 M_q:=\left(\sum_{i=1}^n\E\|\xi_i\|_\infty^q\right)^{1/q}.
\]
The one-sided gap permits nearly antipodal pairs. Under a two-sided gap, once the retained summands have been compared with a fixed Gaussian, adding an independent centered summand changes each rectangle probability by at most $C_{c_0}L$ times its expected squared maximum norm. This second-moment estimate is what improves the power of $M_q$ in the theorem.

\begin{theorem}[Polynomial envelopes under one- and two-sided gaps]\label{th:polynomial}
Suppose $M_q<\infty$ for some $q>2$, and fix $0<c_0\le1$. Let $L=\log(ep)$, $g_\Sigma=\E\|G_\Sigma\|_\infty$, and use the aggregate coordinate moments $\gamma_3,\gamma_4$ from Section~\ref{sec:main} whenever they exist.
\par\smallskip
\noindent\textup{(i) One-sided gap.} If $c_+\ge c_0$, then
\[
 \rh(W,G_\Sigma)\le \min\{1,C_{c_0}g_\Sigma M_q L^{1-1/q}\}.
\]
\noindent\textup{(ii) Two-sided gap.} If $c\ge c_0$, define $u_q:=(g_\Sigma^{q-2}L M_q^q)^{1/(q-1)}$. Then
\begin{equation}\label{eq:polynomial-two-sided}
 \rh(W,G_\Sigma)\le \min\{1,C_{c_0}(u_q+E_q)\},\qquad
 E_q=\begin{cases}
 0,&2<q\le3,\\
 g_\Sigma L\gamma_3,&3<q\le4,\\
 g_\Sigma\bigl(L\gamma_3+\sqrt{L\gamma_4}\bigr),&q>4 .
 \end{cases}
\end{equation}
The constant $C_{c_0}$ depends only on the gap lower bound $c_0$.
\end{theorem}

The cutoffs at three and four come from the moments of the retained summands. For $2<q\le3$, truncation bounds their cubic and quartic terms using the envelope alone, even if the original third moment is infinite. For $3<q\le4$, the cubic term retains $\gamma_3=\max_{j,k,\ell}|\sum_i\E[\xi_{ij}\xi_{ik}\xi_{i\ell}]|$. Taking the absolute value after summation allows cancellation across summands. The envelope still absorbs the truncated fourth moment (and at $q=4$, the coordinate fourth-moment term $g_\Sigma\sqrt{L\gamma_4}$ is already absorbed into $u_4$ whenever $u_4\le 1$). Above four, the separate coordinate fourth moment controls the quartic term. Appendix~\ref{ap:poly-envelope} gives the proof.

To compare the powers of $n$, take $\xi_i=X_i/\sqrt n$ under the averaged envelope condition $n^{-1}\sum_i\E\|X_i\|_\infty^q\le B^q$ (in contrast to the per-observation condition $\max_i\E\|X_i\|_\infty^q\le B^q$ in \cite[Theorem~2]{CCKK26unr}), so that $M_q\le B n^{-1/2+1/q}$. Theorem~\ref{th:polynomial}\textup{(i)} then gives
\begin{equation}\label{eq:one-sided-q}
 \rh(W,G_\Sigma) \le \min\bigl\{1,\, C_{c_0} B g_\Sigma L^{1-1/q} n^{-(q-2)/(2q)}\bigr\},
\end{equation}
which matches the unrestricted rate of \cite[Theorem~2]{CCKK26unr} with a constant $C_{c_0}$ uniform over $q > 2$. For $p,B,c_0$ fixed, Theorem~\ref{th:polynomial} gives a one-sided bound of order $n^{-(q-2)/(2q)}$ and a two-sided bound of order $n^{-(q-2)/(2(q-1))}$. At $q=4$, these powers are $n^{-1/4}$ and $n^{-1/3}$. The improvement arises because under a two-sided gap, restoring an independent centered discarded summand to the target Gaussian changes rectangle probabilities by at most $C_{c_0} L$ times its expected squared maximum norm, rather than its first moment. Without a two-sided gap, the rate in~\eqref{eq:one-sided-q} cannot be improved in general: the nearly antipodal example of Su and Zhao \cite[Lemma~3.2]{SZ} (whose negative-orthant event is preserved by coordinatewise self-normalization) shows sharpness at $p = 2$, and \cite[Theorems~5 and~7]{CCKK26unr} show that $g_\Sigma n^{-(1/2-1/q)}L^{1-1/q}$ is sharp without a correlation gap even under central symmetry. For the two-sided bound, we next determine the precise range of dimensions in which the rectangle error vanishes uniformly.

\subsection{Sharp dimension ranges}\label{sec:poly-ranges}

As $p$ grows, the envelope term in Theorem~\ref{th:polynomial}(ii) is bounded by
\begin{equation}\label{eq:polynomial-dimension}
 u_q\le C B^{q/(q-1)}\left(\frac{L^q}{n^{q-2}}\right)^{1/[2(q-1)]}.
\end{equation}
It tends to zero for fixed $B$ when $L=o(n^{1-2/q})$. For $q>3$, skewness can impose a further restriction. When the aggregate third moments vanish, only the fourth-moment term can further limit this range. Table~\ref{tab:poly-ranges} gives the resulting dimension thresholds.

\begin{table}[H]
\centering
\caption{Sharp ranges for uniform Gaussian approximation under a fixed two-sided gap and a bounded averaged $q$th moment of the summand maximum.}\label{tab:poly-ranges}
\begin{tabular}{@{}lcc@{}}
\toprule
Envelope order & Arbitrary centered summands & Centrally symmetric summands\\
\midrule
$2<q\le3$ & $L=o(n^{1-2/q})$ & $L=o(n^{1-2/q})$\\
$3<q<4$ & $L=o(n^{1/3})$ & $L=o(n^{1-2/q})$\\
$q\ge4$ & $L=o(n^{1/3})$ & $L=o(\sqrt n)$\\
\bottomrule
\end{tabular}
\end{table}

\begin{corollary}[Sharp dimension ranges]\label{cor:poly-ranges}
Fix $q>0$, $B>1$ and $0<c_0\le1$. Consider independent centered observations $X_i$ with finite second moments satisfying $n^{-1}\sum_i\E\|X_i\|_\infty^q\le B^q$, with unit coordinate variances and two-sided gap $c\ge c_0$ for their normalized sum $W=n^{-1/2}\sum_iX_i$. For $q>2$, the supremum of $\rh(W,G_\Sigma)$ over either class in Table~\ref{tab:poly-ranges} tends to zero as $n\to\infty$ if and only if its displayed dimension condition holds. Central symmetry means that each observation has the same law as its negative. For $q>3$, the range in the centrally symmetric column is also sharp under the weaker condition $\gamma_3=0$. For $0<q\le2$, uniform convergence can already fail for symmetric scalar observations.
\end{corollary}

For the sufficiency part of Corollary~\ref{cor:poly-ranges}, the envelope bound \eqref{eq:polynomial-dimension} alone covers $2<q\le3$. For $q>3$, H\"older's inequality gives $\gamma_3\le B^3/\sqrt n$. Since $g_\Sigma\le C\sqrt L$, the cubic term $g_\Sigma L\gamma_3$ is at most $CB^3L^{3/2}/\sqrt n$, which tends to zero when $L=o(n^{1/3})$. For $q\ge4$, H\"older's inequality also gives $\gamma_4\le B^4/n$. The additional fourth-moment term in \eqref{eq:polynomial-two-sided} for $q>4$ is therefore at most $CB^2 L/\sqrt n$. Central symmetry gives $\gamma_3=0$ whenever $q>3$. More generally, if $g_\Sigma L\gamma_3=o(1)$, the envelope range $L=o(n^{1-2/q})$ suffices for $3<q\le4$, and the fourth-moment bound gives $L=o(\sqrt n)$ as a sufficient range for $q>4$.

For $q>3$, the two columns of Table~\ref{tab:poly-ranges} also admit
a continuous transition under partial cancellation. Fix $B\ge2$ and
impose the third-moment bound $\Delta_3\le M$ ($0\le M\le B$) alongside
the averaged $q$th-moment envelope bound
$n^{-1}\sum_{i=1}^n\E\|X_i\|_\infty^q\le B^q$. Uniform Gaussian
approximation over this class holds if and only if
\[
 L=o\bigl(n^{\min\{1-2/q,\,1/2\}}\bigr)
 \quad\text{and}\quad M L^{3/2}/\sqrt n\to0 .
\]
The two conditions reflect separate terms in Theorem~\ref{th:polynomial}\textup{(ii)}.
The first condition comes from the envelope truncation term $u_q$ (which
requires $L=o(n^{1-2/q})$) together with the coordinate fourth-moment
term (which requires $L=o(\sqrt n)$ for $q>4$, matching $1-2/q$ at
$q=4$). The second condition comes from the remaining skewness via the
cubic term $g_\Sigma L\gamma_3\le C M L^{3/2}/\sqrt n$ in
\eqref{eq:polynomial-two-sided}. For necessity, two separate families of
examples show that neither condition can be relaxed: the centrally
symmetric examples of Corollary~\ref{cor:poly-ranges} satisfy
$\Delta_3=0\le M$ and force $L=o(n^{\min\{1-2/q,\,1/2\}})$, while the
uniformly bounded arrays of Corollary~\ref{cor:partial} automatically
satisfy the averaged $q$th-moment envelope bound and force
$M L^{3/2}/\sqrt n\to0$. This equivalence characterizes the sharp
dimension range for uniform convergence. It does not assert a matching
finite-sample error rate over the full polynomial-envelope class.

At $q=4$, the condition $\gamma_3\sqrt L\le\sqrt{\gamma_4}$ gives the quantitative bound
\begin{equation}\label{eq:polynomial-fourth}
 \rh(W,G_\Sigma)\le\min\{1,C_{c_0} B^{4/3}(L^2/n)^{1/3}\}.
\end{equation}
To verify this, define $r:=B^{4/3}(L^2/n)^{1/3}$. The envelope term is $O(r)$, and the assumed inequality bounds the cubic term by $g_\Sigma\sqrt{L\gamma_4}\le CB^2L/\sqrt n=Cr^{3/2}$. When $r\le1$, we have $r^{3/2}\le r$, and when $r>1$, the probability bound $1$ suffices. Thus four is the first envelope order at which cancellation yields the full range $L=o(\sqrt n)$. For fixed $B$ and $q>4$, higher moments can improve the rate within that range. The envelope bound in \eqref{eq:polynomial-dimension} and the fourth-moment bound $O(L/\sqrt n)$ have the same order at $L\asymp n^{1/(q-2)}$.

The examples proving necessity in Appendix~\ref{ap:poly-envelope} all have identity covariance and i.i.d.\ observations within each sample size. For $2<q<4$, a rare large observation changes the distribution of the maximum at the critical dimension. For $q\ge4$, even independent fair signs prevent uniform convergence at $\log p\asymp\sqrt n$. For coordinatewise self-normalized sums, Chernozhukov and Chetverikov \cite{CC26mod} give relative tail bounds under finite envelope moments.

\subsection{Sub-exponential observations}\label{sec:subexp}

A sub-exponential bound on each coordinate permits truncation at a logarithmic threshold and preserves the signed third moments. Let $Y_1,\ldots,Y_n \in \R^p$ be independent centered random vectors whose normalized sum $W_n := n^{-1/2}\sum_{i=1}^n Y_i$ has covariance matrix $\Sigma$ with unit diagonal, $\Sigma_{jj} = 1$ for all $j = 1,\ldots,p$. Define the joint logarithmic factor $L_n$ and the maximum absolute aggregate third moment $m_3$ by
\[
 L_n := \log(enp),\qquad
 m_3 := \max_{j,k,l}\left|\frac{1}{n}\sum_{i=1}^n \E[Y_{ij} Y_{ik} Y_{il}]\right|.
\]
Assume that there exist constants $K_4, K \ge 1$ controlling the fourth moments and the sub-exponential ($\psi_1$) Orlicz norms of the coordinates:
\[
 \max_{1 \le j \le p} \frac{1}{n}\sum_{i=1}^n \E[Y_{ij}^4] \le K_4^2, \qquad
 \max_{1 \le i \le n,\, 1 \le j \le p} \|Y_{ij}\|_{\psi_1} \le K,
\]
where $\|X\|_{\psi_1} := \inf\{t > 0 : \E\exp(|X|/t) \le 2\}$.

We show that if the two-sided gap of $\Sigma$ satisfies $c\ge c_0>0$, then
\begin{equation}\label{eq:matched-subexp}
 \rh(W_n,G_\Sigma)\le\min\left\{1,\frac{C_{c_0}}{\sqrt n}
 \bigl(m_3 L^{3/2}+K_4 L+K L_n\sqrt L\bigr)\right\}.
\end{equation}
For fixed tail constants and $p \asymp n^a$ ($a > 0$), \eqref{eq:matched-subexp} gives $O((\log n)^{3/2}/\sqrt{n})$, improving by a full factor of $\log n$ on the unrestricted bound $O((\log n)^{5/2}/\sqrt{n})$ of \cite[Corollary~2]{CCKK26unr}, because the coordinate-moment bound keeps the truncation factor $L_n = \log(enp)$ out of the cubic term $m_3 L^{3/2}/\sqrt{n}$. Under aggregate third-moment cancellation ($m_3 = 0$), the cubic term drops out completely, leaving $K_4 L + K L_n\sqrt{L}$. More generally, Cauchy--Schwarz and unit marginal variances give $m_3 \le K_4$. The proof restores the covariance removed by truncation with an independent Gaussian component. Section~\ref{sec:proxy-tails} gives the argument for both the matching Gaussian and a covariance proxy.

\section{What changes when the gap decreases}\label{sec:small}

In this section, we return to the bounded summands of Section~\ref{sec:main} and examine whether $\sqrt{\gamma_4}$ can uniformly replace the coordinate envelope $\delta$ in the zero-skew bound of Theorem~\ref{th:gap} when the two-sided correlation gap $c$ shrinks with $n$ or $p$. We establish two complementary results on the role of $\gamma_4$ in this regime. The first shows that an improvement over the envelope bound is possible when $\gamma_4$ is sufficiently small relative to $\delta^2$ and $c^2$. The second constructs a family of bounded symmetric arrays showing why a uniform replacement of $\delta$ by $\sqrt{\gamma_4}$ fails for some arrays with intermediate gaps.

\begin{proposition}[Small coordinate fourth moments]\label{prop:small}
Suppose that the aggregate third moments vanish ($\gamma_3 = 0$), that the two-sided correlation gap satisfies $c \ge 1/L$, and that the fourth-moment ratio $\rho_4 := \gamma_4/\delta^2$ satisfies $\rho_4 \le c^2$. Then there exists an absolute constant $C > 0$ such that
\[
 \rh(W,G_\Sigma) \le C \min\left\{1,\,
   \frac{\delta\sqrt{L}}{c}
   + \frac{\delta L}{\sqrt{c}}\left(\frac{\rho_4}{c^2}\right)^{1/6}\right\}.
\]
\end{proposition}

\begin{proof}
Fix $h\ge A\delta$ for a sufficiently large absolute constant $A$, and define $\eps:=Lh^2$. Lemma~\ref{lem:expected-curvature} in Section~\ref{sec:local-lemmas} bounds the total error from smoothing the two endpoints by $Ch\sqrt L/c$. Suppose first that $\eps<1/4$. Since $\gamma_3=0$, the common cubic tensor vanishes on both the ordinary initialization path and the calibrated path. The conditions $h\ge A\delta$ and $\eps=Lh^2<1/4$ imply $\delta\sqrt L\le h\sqrt L<1/2$. The direct estimates in Subsection~\ref{sec:direct-estimates} with $\sqrt L$ in place of $g_\Sigma$ therefore bound the fourth-order remainder on both paths by $D_0:=C\gamma_4\sqrt L/h^3$. The initialization interval has length at most $\eps$, so its contribution is at most $C\gamma_4L^{3/2}/h$.

On the calibrated path the Gaussian scale satisfies $\sigma_t^2=(t+\eps)/2$, so $\delta\sqrt L\le\sigma_t\le1$ for $0<t<1$. Theorem~\ref{h3:thm:fourth} in Appendix~\ref{app:h3} therefore gives the additional bound $A_1(t+\eps)^{-3/2}$, where $A_1:=C\delta^2L^2/d_c$ and $d_c=c(2-c)$. To bound the integral of the smaller estimate, we replace $t+\eps$ by $t$ and extend the integration interval to $(0,\infty)$. Splitting at $t=(A_1/D_0)^{2/3}$ gives
\[
 \int_0^\infty \min\bigl\{D_0,\, A_1 t^{-3/2}\bigr\}\dd t
 = 3 D_0^{1/3} A_1^{2/3}
 \le \frac{C \delta^2 L^{3/2}}{h}\left(\frac{\rho_4}{d_c^2}\right)^{1/3}.
\]
This bound also covers initialization, since $\gamma_4=\delta^2\rho_4$ and $\rho_4\le c^2\le d_c^2\le1$ imply $\rho_4\le(\rho_4/d_c^2)^{1/3}$. If $\eps\ge1/4$, then $h\sqrt L\ge1/2$ and the probability bound $1$ is already at most $2h\sqrt L/c$.

Balancing the fourth-order bound against $h\sqrt L/c$, subject to $h\ge A\delta$, gives
\[
 h := \max\!\left\{A\delta,\; \delta\sqrt{Lc}\left(\frac{\rho_4}{d_c^2}\right)^{1/6}\right\}.
\]
At this width the fourth-order bound is at most $Ch\sqrt L/c$. Substituting for $h$ and using $d_c\ge c$ gives the claimed rate.
\end{proof}

In particular, whenever $cL \to \infty$ and $\rho_4 = o(c^2)$, the uncapped bound in Proposition~\ref{prop:small} is $o(\delta L / \sqrt{c})$, which improves on the dimension-based zero-skew envelope bound obtained from Theorem~\ref{th:gap} by using $g_\Sigma \le C\sqrt{L}$. The condition $\rho_4 \le c^2$ is sufficient for the proposition. The next example tests the substitution of $\sqrt{\gamma_4}$ for $\delta$ without that condition.

To test whether a uniform substitution can hold for symmetric arrays, recall that $\kappa = \min\{1/c, L\}$ and set $J := 1 + \log(1/c)$. Naively substituting $\sqrt{\gamma_4}$ for $\delta$ in the fourth-order term of the zero-skew envelope bound of Theorem~\ref{th:gap} (with $g_\Sigma$ replaced by $\sqrt{L}$) yields the candidate bound
\begin{equation}\label{e:target}
 C\bigl\{\sqrt{\gamma_4}\,L\sqrt{\kappa J} + \delta\sqrt{L}\,\kappa\bigr\}.
\end{equation}

\begin{proposition}[A lower bound at intermediate gaps]\label{p:hard}
For every $0 < a < 2/3$ and every $\theta > 0$, there exists a sequence of arrays with bounded, centrally symmetric i.i.d.\ observations within each array, dimension $p = m^2$, and two-sided correlation gap $c = (\log m)^{-a} > 1/L$, such that the candidate bound \eqref{e:target} tends to zero as $m \to \infty$ while the rectangle approximation error stays bounded away from zero:
\[
 \liminf_{m \to \infty} \rh(W,G_\Sigma) \ge
       \exp\bigl\{-\exp(-\theta/3)\bigr\} - e^{-1} > 0.
\]
Moreover, before normalization by $\sqrt{n}$, the observations $X_i$ have uniformly bounded $\max_j \E X_{ij}^4$ and $\E\|X_i\|_\infty^4$. The same separation holds for positive definite covariance matrices with asymptotically equivalent gaps.
\end{proposition}

Appendix~\ref{ap:lower} constructs this family by combining a common row effect with an occasionally active column effect. Although every coordinate fourth moment stays bounded, the fourth-order Rademacher tail correction from the columns shifts the limiting law of the full maximum downward by $\theta/3$ on its Gumbel fluctuation scale $1/\sqrt{2\log m}$, on which the Gaussian column contribution has vanishing fluctuations. Along this family, we have $\sqrt{\gamma_4}\,L \asymp c^{3/4}$ and $\delta\sqrt{L}\,\kappa = o(1)$. Therefore, any uniform bound of the form $C\{\sqrt{\gamma_4}\,L f(c) + \delta\sqrt{L}\,\kappa\}$ cannot satisfy $f(c) = o(c^{-3/4})$ at these intermediate gaps. Whether the power $c^{-3/4}$ is sufficient, or what sharp uniform bound separates both coordinate moments as $c$ decreases, remains an open question.

\section{Transfer to a covariance proxy}\label{sec:proxy}

In applications, the true covariance matrix $\Sigma$ of $W$ is rarely known, and one typically approximates $W$ by a Gaussian vector with an estimated or regularized covariance proxy $T$. In this section, we show that our bounded-summand, polynomial-envelope, and sub-exponential bounds transfer directly to a covariance proxy $T$ with positive two-sided gap $c_T > 0$.

Consider a sum with an optional independent centered Gaussian component,
\[
 W = \sum_{i=1}^n \xi_i + G_Q, \qquad G_Q \sim N(0, Q), \quad Q \succeq 0,
\]
where $\xi_1,\ldots,\xi_n \in \R^p$ are independent centered vectors with $\|\xi_i\|_\infty \le \delta$ almost surely, and $G_Q$ is independent of $(\xi_1,\ldots,\xi_n)$. Write $\Sigma := \Cov(W)$ for the covariance matrix of $W$, and let $T \succeq 0$ be a proposed covariance proxy with unit diagonal, $\Sigma_{jj} = T_{jj} = 1$ for all $j = 1,\ldots,p$. Writing $\|A\|_{\max} := \max_{j,k} |A_{jk}|$ for the entrywise maximum norm of a matrix $A$, define the two-sided correlation gap of the proxy and the entrywise approximation error by
\[
 c_T := 1 - \max_{j \ne k} |T_{jk}|, \qquad \Delta := \|\Sigma - T\|_{\max},
\]
with the convention $c_T = 1$ when $p = 1$. Form the relative-moment matrices $T_j, Q_j, \widetilde Q_j$, the coordinate moments $\gamma_3, \gamma_4$, and the envelope $\delta$ from the bounded summands $\xi_i$ alone, comparing the relative-moment matrices in \eqref{eq:relative-moments} against the actual covariance $\Sigma$. In the expressions $\mathcal{B}(c_T)$ and $\mathcal{M}(c_T)$ below, the Gaussian width is $g_\Sigma := \E\|G_\Sigma\|_\infty$, while the correlation gap argument is evaluated at the proxy gap $c_T$.

Lemma~\ref{lem:gaussian-comparison} in Section~\ref{sec:local-lemmas} controls the rectangle distance between $G_\Sigma$ and $G_T$ in terms of $\Delta$ and $c_T$:
\begin{equation}\label{eq:gg}
 \rh(G_\Sigma, G_T) \le C \min\left\{1,\, \frac{\Delta L}{c_T}\right\}, \qquad c_T > 0,
\end{equation}
where $L = \log(ep)$. This comparison applies to singular covariance matrices and places no sign restriction on the eigenvalues of $\Sigma - T$.

\begin{corollary}[Covariance proxy]\label{th:proxy}
Let $W = \sum_{i=1}^n \xi_i + G_Q$ have covariance $\Sigma$ and let $T \succeq 0$ be a covariance proxy with $\Sigma_{jj} = T_{jj} = 1$ for all $j = 1,\ldots,p$ and entrywise error $\Delta = \|\Sigma - T\|_{\max}$. Suppose that the proxy has a positive two-sided correlation gap, that is, $c_T > 0$, and evaluate $\mathcal{B}(c_T)$ and $\mathcal{M}(c_T)$ using the actual Gaussian width $g_\Sigma$ and the proxy gap $c_T$. Then there exists an absolute constant $C > 0$ such that
\[
 \max_{M \in \{\Sigma, T\}} \rh(W, G_M)
 \le C \min\left\{1,\,
     \min\{\mathcal{B}(c_T),\, \mathcal{M}(c_T)\} + \frac{\Delta L}{c_T}\right\}.
\]
\end{corollary}

\begin{proof}
We first absorb the independent Gaussian component $G_Q$ into the matched-covariance bounds of Theorems~\ref{th:gap} and~\ref{th:main}, and then we transfer the correlation gap from $\Sigma$ to the proxy $T$.

\emph{Step 1: Absorbing the Gaussian component $G_Q$.}
Write $Q = \sum_{k=1}^r v_k v_k^\top$ with $1\le r \le p$ and vectors $v_k \in \R^p$, and approximate $G_Q$ by the Rademacher sum $G_m:=m^{-1/2}\sum_{k=1}^r \sum_{a=1}^m \epsilon_{ka} v_k$, where the signs $\epsilon_{ka}$ are i.i.d.\ Rademacher random variables independent of $(\xi_1,\ldots,\xi_n)$. These auxiliary summands reproduce the covariance $Q$ exactly, contribute zero to the aggregate third-moment tensor, and have coordinate envelope $O(m^{-1/2})$ and coordinate fourth-moment sum $O(m^{-1})$ at fixed $p$ and $Q$. Because $Q\preceq\Sigma$, their contribution to each of $Q_j$ and $\widetilde Q_j$ satisfies
\[
 m^{-1}\sum_{k=1}^r v_{kj}^2 v_k v_k^\top
 \preceq m^{-1}\bigl(\max_k v_{kj}^2\bigr)Q
 \preceq m^{-1}\bigl(\max_k v_{kj}^2\bigr)\Sigma.
\]
Hence we may keep $s_3$ unchanged and increase $s_4$ by $O(m^{-1})$ before letting $m \to \infty$.

For each $k$, the normalized sum of the $m$ signs converges to a standard Gaussian, independently across $k$. Thus $G_m$ converges in distribution to $G_Q$, and independence from the bounded summands gives $\sum_i\xi_i+G_m\Rightarrow W$. Each approximating sum has covariance $\Sigma$. Apply Theorem~\ref{th:gap}, and also Theorem~\ref{th:main} when the actual gap $c_\Sigma$ is positive, to these sums. Their moment and envelope bounds converge to those for the bounded summands alone. Weak convergence therefore gives the corresponding probability bounds for rectangles whose finite endpoints are continuity points of the respective marginals of $W$. For an arbitrary rectangle, choose inner and outer rectangles with such endpoints approaching its finite faces, taking the inner rectangle to be empty if a side has zero length. Their Gaussian probabilities converge to the probability of the original rectangle because every marginal of $G_\Sigma$ is a standard normal. The inner and outer bounds thus give the claimed estimate even when $W$ has mass on a face. If the bounded part is absent so that $W = G_Q$ is purely Gaussian, the claim follows directly from the comparison bound \eqref{eq:gg}.

\emph{Step 2: Transferring the gap to the proxy $T$.}
Suppose first that $\Delta \le c_T/2$. By the triangle inequality, the true correlation gap $c_\Sigma$ of $\Sigma$ satisfies $c_\Sigma \ge c_T - \Delta \ge c_T/2$. Replacing $c_T$ by $c_T/2$ increases $\kappa = \min\{1/c, L\}$ by at most a factor of $2$, the finite-time logarithm in $H_c(a)$ by at most $\tfrac{1}{2}\log 2$, and $J_c$ by at most $\log 2$ since $d_{c_T/2}\ge d_{c_T}/2$. In the coordinate-moment bound \eqref{eq:main}, the explicit inverse powers of $c$ increase by at most $2^{7/2}$. Therefore, the matched-covariance error $\rh(W, G_\Sigma)$ is bounded by $C\min\{\mathcal{B}(c_T), \mathcal{M}(c_T)\}$. Combining this with \eqref{eq:gg} and the triangle inequality yields the bound for both $M = \Sigma$ and $M = T$. Finally, if $\Delta > c_T/2$, then $\Delta L / c_T \ge 1/2$, so the trivial bound $\rh(W, G_M) \le 1$ completes the proof.
\end{proof}

The same argument transfers Theorem~\ref{th:local}. In the bound of
Corollary~\ref{th:proxy} one may take the minimum also over the expression
on the right of \eqref{eq:width-linear} evaluated at $c_T$, because the
auxiliary signs contribute zero to the cubic term and $O(m^{-1})$ to
$\gamma_4$. When $\Delta\le c_T/2$, replacing $c_T$ by $c_T/2$ costs at
most a factor of $2^7$.

As an illustration, a conditionally Gaussian multiplier statistic with an estimated correlation matrix $\widehat\Sigma$ can be compared against a fixed target $G_T$ via \eqref{eq:gg} conditionally on the data. Combining that comparison with a bound on $\rh(W, G_T)$ isolates the remaining probabilistic task of controlling $\|\widehat\Sigma - T\|_{\max}$. An empirical bootstrap similarly requires a conditional central limit theorem for its resampled summands.

\subsection{Polynomial envelopes with a fixed proxy gap}\label{sec:proxy-poly}

The same transfer applies to Theorem~\ref{th:polynomial}(ii).

\begin{corollary}[Polynomial envelopes with a covariance proxy]\label{cor:proxy-poly}
Suppose $W=\sum_{i=1}^n\xi_i+G_Q$ has covariance $\Sigma$ with unit marginal variances, where $\xi_1,\ldots,\xi_n$ are independent centered summands with $M_q<\infty$ for some $q>2$, and $G_Q\sim N(0,Q)$ is independent of $(\xi_1,\ldots,\xi_n)$. Let $T\succeq 0$ be a correlation proxy with $T_{jj}=1$, two-sided correlation gap $c_T\ge c_0>0$, and entrywise error $\Delta:=\|T-\Sigma\|_{\max}$. Evaluate $u_q$ and $E_q$ in \eqref{eq:polynomial-two-sided} using the actual Gaussian width $g_\Sigma$ of $W$ and the quantities $M_q,\gamma_3,\gamma_4$ computed from the non-Gaussian summands alone. Then there exist a constant $C_{c_0}>0$ depending only on $c_0$ and an absolute constant $C>0$ such that
\[
 \max_{M\in\{\Sigma,T\}}\rh(W,G_M)\le
 \min\left\{1,\ C_{c_0}(u_q+E_q)+C\frac{\Delta L}{c_T}\right\}.
\]
\end{corollary}

\begin{proof}
Use the Rademacher approximation to $G_Q$ from the proof of Corollary~\ref{th:proxy}. Its contribution to $M_q^q$ is $m^{1-q/2}\sum_k\|v_k\|_\infty^q\to0$, its third moments vanish, and its aggregate fourth moments tend to zero. This gives the matched-covariance bound by the same limiting argument. When $\Delta\le c_T/2$, the true gap is at least $c_T/2$, so Theorem~\ref{th:polynomial}(ii) and \eqref{eq:gg} give the displayed estimate. When $\Delta>c_T/2$, the comparison term absorbs the probability bound $1$.
\end{proof}

\subsection{Sub-exponential observations with a proxy}\label{sec:proxy-tails}

We now prove the proxy version of \eqref{eq:matched-subexp}. Truncation produces bounded summands, and an independent Gaussian component restores their original covariance. Corollary~\ref{th:proxy} applies directly to the resulting sum.

\begin{corollary}[Sub-exponential observations with a covariance proxy]\label{th:tails}
Under the moment and tail conditions of Section~\ref{sec:subexp}, let $T \succeq 0$ be a correlation proxy with $T_{jj} = 1$, two-sided correlation gap $c_T \ge c_0 > 0$, and entrywise error $\Delta := \|T - \Sigma\|_{\max}$. Then there exist a constant $C_{c_0} > 0$ depending only on $c_0$ and an absolute constant $C > 0$ such that
\[
 \max_{M \in \{\Sigma, T\}} \rh(W_n, G_M)
 \le \min\left\{1,\,
 \frac{C_{c_0}}{\sqrt{n}}\bigl(m_3 L^{3/2} + K_4 L + K L_n \sqrt{L}\bigr)
           + C\frac{\Delta L}{c_T}\right\}.
\]
Taking $T=\Sigma$ gives \eqref{eq:matched-subexp}.
\end{corollary}

\begin{proof}
We may assume that $K L_n \le \sqrt{n}$ and $K_4 \le \sqrt{n}$, since otherwise the expression before capping exceeds $1$ after adjusting the constant $C_{c_0}$. We divide the argument into three steps.

\emph{Step 1: Truncation and covariance restoration.}
Set $N := enp$ (so that $L_n = \log N$), $u := 40 K L_n$, and $A_i := \{\|Y_i\|_\infty \le u\}$. By the definition of the $\psi_1$-norm and a union bound over the $p$ coordinates, the truncation failure probability satisfies
\[
 q := \max_{1 \le i \le n} \Prb(A_i^c) \le 2p N^{-40} \le N^{-38}.
\]
Define the truncated mean $\mu_i := \E[Y_i \ind_{A_i}]$ and the centered truncated vector $U_i := Y_i \ind_{A_i} - \mu_i$. Because $\E[Y_i] = 0$, we have $\mu_i = -\E[Y_i \ind_{A_i^c}]$, and the covariance deficit
\[
 Q := \Sigma - \Cov\left(n^{-1/2}\sum_{i=1}^n U_i\right)
 = \frac{1}{n}\sum_{i=1}^n \bigl\{\E[Y_i Y_i^\top \ind_{A_i^c}] + \mu_i \mu_i^\top\bigr\}
\]
is positive semidefinite. For each coordinate $j$, Cauchy--Schwarz gives $\mu_{ij}^2\le q\E[Y_{ij}^2\ind_{A_i^c}]$ and
\[
 \frac1n\sum_i\E[Y_{ij}^2\ind_{A_i^c}]
 \le \sqrt{q}\left(\frac1n\sum_i\E Y_{ij}^4\right)^{1/2}
 \le K_4\sqrt q.
\]
Thus $\max_j Q_{jj}\le 2K_4\sqrt q$. Take $G_Q\sim N(0,Q)$ independent of the observations and define $W' := n^{-1/2}\sum_{i=1}^n U_i + G_Q$. Its covariance is $\Sigma$.

\emph{Step 2: Applying Corollary~\ref{th:proxy} to $W'$.}
The bounded summands $U_i/\sqrt{n}$ have envelope $\delta = 2u/\sqrt{n}$ and coordinate fourth-moment sum $\gamma_4 \le 16 K_4^2 / n$. Each discarded third-order product has expectation bounded in absolute value by $q^{1/4}$ times the product of three coordinate $L^4$ norms, each at most $CK$. Centering introduces terms of at most the same order because $|\mu_{ij}|\le CK\sqrt q$ and coordinate second moments are at most $CK^2$. Summing these errors while retaining the signs in the original third-moment tensor gives $\gamma_3\le(m_3+CK^3q^{1/4})/\sqrt n$. Since $c_T\ge c_0$ and $g_\Sigma\le C\sqrt L$, the coordinate-moment bound $\mathcal M(c_T)$ in Corollary~\ref{th:proxy} gives
\[
 \max_{M\in\{\Sigma,T\}}\rh(W',G_M)
 \le \frac{C_{c_0}}{\sqrt n}
 \bigl[(m_3+K^3q^{1/4})L^{3/2}+K_4L+K L_n\sqrt L\bigr]
 +C\frac{\Delta L}{c_T}.
\]

\emph{Step 3: Coupling $W_n$ to $W'$.}
On the intersection event $\bigcap_{i=1}^n A_i$, the difference $W_n - W'$ equals $n^{-1/2}\sum_{i=1}^n \mu_i - G_Q$. For each coordinate $j$, the absolute deterministic shift satisfies
\[
 \frac1{\sqrt n}\left|\sum_i\mu_{ij}\right|
 \le \frac{\sqrt q}{\sqrt n}\sum_i (\E Y_{ij}^2)^{1/2}
 \le \sqrt{nq},
\]
where the last inequality uses $n^{-1}\sum_i\E Y_{ij}^2=1$. The diagonal bound for $Q$ and a Gaussian union bound over the $p$ coordinates give $\|G_Q\|_\infty\le C(K_4\sqrt q\,L_n)^{1/2}$ outside an event of probability at most $N^{-2}$. Thus $\|W_n-W'\|_\infty\le w:=\sqrt{nq}+C(K_4\sqrt q\,L_n)^{1/2}$ except on an event of probability at most $nq+N^{-2}$.

Whenever $\|W_n-W'\|_\infty\le w$, membership of $W_n$ in a rectangle implies membership of $W'$ in its expansion by $w$, and membership of $W'$ in its contraction by $w$ implies membership of $W_n$ in the original rectangle. For either target $G_M$, every marginal has variance $1$, so Nazarov's rectangle anti-concentration inequality bounds the Gaussian probability between the expanded and contracted rectangles by $Cw\sqrt L$ \cite{Nazarov03,CCK17,CCK17nazarov}. It follows that
\[
 \rh(W_n,G_M)\le \rh(W',G_M)+Cw\sqrt L+nq+N^{-2}.
\]
Since $q\le N^{-38}$, $n,L,L_n\le N$, and $K,K_4\le\sqrt n$, both the coupling error and the weighted cubic error $K^3q^{1/4}L^{3/2}/\sqrt n$ are $O(N^{-2})$. As $K,L,L_n\ge1$, this is bounded by $C K L_n\sqrt{L/n}$. Combining the two estimates and capping the distance at $1$ proves the corollary.
\end{proof}

\section{Proofs of Theorems 1 and 2}\label{sec:envelope}

In this section, we prove Theorems~\ref{th:one-sided} and~\ref{th:gap}. Both proofs combine a logistic smoothing of the rectangle indicator with the calibrated interpolation path of Chernozhukov, Chetverikov, Kato, and Koike \cite{CCKK26unr}. Subsection~\ref{sec:one-sided-proof} establishes the one- and two-sided bounded-summand bounds of Theorem~\ref{th:one-sided}, showing how a one-sided gap already controls the smoothing error while a two-sided gap sharpens the late-time fourth-order integral. Subsection~\ref{sec:relative-proof} extends this interpolation to the relative-moment bound of Theorem~\ref{th:gap}, identifying the positive-gap estimate whose proof is deferred to Appendix~\ref{app:h3}. Subsection~\ref{sec:local-lemmas} gives self-contained proofs of the expected-curvature smoothing lemma and the singular-covariance Gaussian comparison lemma used in Sections~\ref{sec:small}, \ref{sec:proxy}, and~\ref{sec:one-sided-proof}.

\subsection{One- and two-sided gaps in the Gaussian-width bound}\label{sec:one-sided-proof}

\begin{proof}[Proof of Theorem~\ref{th:one-sided}]
We use the one-sided gap to control the error from smoothing the upper and lower constraints separately. A two-sided gap improves the fourth-order estimate along the interpolation between the smoothed endpoints.

\emph{Step 1: Lower bound on the Gaussian width.}
For every pair $j \ne k$, the one-sided correlation gap gives $\E[(G_{\Sigma,j} - G_{\Sigma,k})^2] \ge 2 c_+$. By the Sudakov--Fernique comparison against $p$ independent $N(0, c_+)$ random variables, we have $g_\Sigma \ge C^{-1}\sqrt{c_+ L}$ for all $p \ge 2$, because the expected maximum of $p$ independent standard normals has order $\sqrt{\log p}$. A single coordinate gives $g_\Sigma \ge \sqrt{2/\pi}$ for every $p \ge 1$, while the standard Gaussian tail bound gives $g_\Sigma \le C\sqrt{L}$. Combining these estimates yields
\begin{equation}\label{eq:one-sided-width-floor}
 g_\Sigma \sqrt{K_+} \ge C^{-1}\sqrt{L}.
\end{equation}
This follows from the Sudakov--Fernique lower bound when $K_+ = 1/c_+$ and from the single-coordinate lower bound when $K_+ = L$. Since $J_+\ge1$, the term $\delta g_\Sigma\sqrt{K_+LJ_+}$ is at least $C^{-1}\delta L$. We may therefore assume that $\delta L \le 1$, since otherwise the trivial probability bound $1$ suffices. Under $\delta L \le 1$, Lemma~C.2 of Chernozhukov, Chetverikov, Kato, and Koike \cite{CCKK26unr} yields $\E\|W\|_\infty \le C(g_\Sigma + \delta L) \le C' g_\Sigma$.

\emph{Step 2: Controlling the smoothing error under a one-sided gap.}
Consider any finite closed rectangle $R = \prod_{j=1}^p [a_j, b_j]$. For a smoothing bandwidth $h > 0$, define the upper and lower exponential sums and the logistic smoother by
\[
 S_+(x) := \sum_{j=1}^p e^{(x_j - b_j)/h},\qquad
 S_-(x) := \sum_{j=1}^p e^{(a_j - x_j)/h},\qquad
 F_R(x) := \bigl(1 + S_+(x) + S_-(x)\bigr)^{-1}.
\]
Let $A_+ := \{x : x_j \le b_j \text{ for all } j\}$ and $A_- := \{x : x_j \ge a_j \text{ for all } j\}$ be the upper and lower constraint orthants, with corresponding smoothers $F_\pm := (1 + S_\pm)^{-1}$. The pointwise smoothing error decomposes as
\begin{equation}\label{eq:one-sided-endpoint-split}
 |F_R - \ind_R| \le |F_+ - \ind_{A_+}| + |F_- - \ind_{A_-}|.
\end{equation}
Inside $R$, inequality \eqref{eq:one-sided-endpoint-split} follows from the subadditivity of $s \mapsto s/(1+s)$ on $s \ge 0$. Outside $R$, $F_R$ is at most the smoother for whichever constraint set is violated. Bounds uniform over finite closed rectangles extend to other endpoint conventions and to unbounded rectangles by monotone limits.

For either constraint set, define the log-sum-exp potential $\Psi_\pm := h \log(1 + S_\pm)$. The upper constraints have normals $e_j$ and the lower constraints have normals $-e_j$. Writing $\pi_j$ for the $j$th exponential weight divided by $1 + S_\pm$, the off-diagonal Hessian entries satisfy $\partial_{jk}\Psi_\pm = -\pi_j\pi_k / h \le 0$ for all $j \ne k$. By Lemma~\ref{lem:expected-curvature} in Subsection~\ref{sec:local-lemmas}, the Hessian of $\Psi_\pm$ satisfies
\[
 \sum_{j \ne k} |\partial_{jk}\Psi_\pm| \le \tr D^2\Psi_\pm
 \qquad\text{and}\qquad
 |F_\pm - \ind_{A_\pm}| \le 2h \tr D^2\Psi_\pm.
\]
The unit diagonal of $\Sigma$ contributes the trace, and the off-diagonal entries of the Hessian are nonpositive. Thus $\Sigma_{jk}\le1-c_+$ gives
\[
 \tr(\Sigma D^2\Psi_\pm)
 \ge \tr D^2\Psi_\pm-(1-c_+)\sum_{j\ne k}|\partial_{jk}\Psi_\pm|
 \ge c_+\tr D^2\Psi_\pm.
\]
For $Y=W$ and $h\ge\delta$, Lemma~\ref{lem:expected-curvature}\textup{(ii)} gives $\E\tr(\Sigma D^2\Psi_\pm(Y))\le e^8\E\|Y\|_\infty$. For $Y = G_\Sigma$, the same bound holds with constant $1$ by Gaussian integration by parts, since $\|\nabla\Psi_\pm\|_1 \le 1$. By the split \eqref{eq:one-sided-endpoint-split}, the smoothing error therefore costs at most $C h g_\Sigma / c_+$. Alternatively, the unrestricted smoothing lemma \cite[Lemma~2]{CCKK26unr} bounds the total smoothing error by $C h g_\Sigma L$, because its boundary coefficient $\min\{\sqrt{L},\, 1 + \max(\E\|W\|_\infty, g_\Sigma)\}$ is at most $C g_\Sigma$. Taking the smaller of these two bounds gives
\[
 \rh(W, G_\Sigma) \le \sup_{R} \bigl|\E F_R(W) - \E F_R(G_\Sigma)\bigr| + C h g_\Sigma K_+.
\]

\emph{Step 3: Calibrated interpolation and proof of part~\textup{(i)}.}
Fix $h\ge A\delta$ for a sufficiently large absolute constant $A\ge1$, and suppose $\eps:=Lh^2<1/4$. The comparison in \cite[Proposition~1]{CCKK26unr} first adds Gaussian noise along a Slepian path of length $\eps/(1+\eps)$, then interpolates to $G_\Sigma$ over $0\le t\le1$. The envelope gives the relative moment bounds $s_3=\delta\ind_{\{\gamma_3>0\}}$ and $s_4=\delta^2$ in \eqref{eq:relative-moments}, since $T_j=0$ for every $j$ when $\gamma_3=0$. The cubic and fourth-order terms in the derivative along the first path are bounded in absolute value by $C g_\Sigma s_3/h^2$ and $C g_\Sigma s_4/h^3$, respectively. Its length is at most $Lh^2$. On the second path the cubic term is at most $C g_\Sigma L s_3 t/(t+\eps)$ in absolute value. Thus the initialization and the integrated cubic term together cost at most $C g_\Sigma L(s_3+s_4/h)$.

For the remaining fourth-order term $R_{4,R}(t)$ on the second path, Proposition~G.1 in \cite{CCKK26supp} gives
\[
 \sup_R\int_0^1 |R_{4,R}(t)|\,\dd t
 \le C g_\Sigma\,\frac{\delta^2 L}{h}
     \min\bigl\{1+\log(1/\eps),\,L\bigr\}.
\]
The minimum is at least $1$, so this bound also absorbs the fourth-order initialization cost.

To balance the smoothing and fourth-order costs, choose $h := A \delta \sqrt{L J_+ / K_+}$. This gives $h\ge A\delta$ because $K_+ \le L$ and $J_+ \ge 1$. If $\eps < 1/4$, then $1/\eps = K_+ / (A^2 \delta^2 L^2 J_+)$, so the minimum in the display above is at most $2 J_+$. Both the smoothing cost and the fourth-order cost are then bounded by $C \delta g_\Sigma \sqrt{K_+ L J_+}$. If instead $\eps \ge 1/4$, then $h\sqrt{L} \ge 1/2$, and the width floor \eqref{eq:one-sided-width-floor} implies that $g_\Sigma h K_+$ is bounded below by an absolute positive constant, so the trivial probability bound $1$ yields the same conclusion. This proves part~\textup{(i)}.

\emph{Step 4: Two-sided gap refinement and proof of part~\textup{(ii)}.}
Suppose now that $c>0$. For the same $h\ge A\delta$ and $\eps=Lh^2<1/4$, define $v:=t+\eps$. For each rectangle $R$ and each $0<t<1$, the unrestricted estimate in \cite[Proposition~1]{CCKK26unr} bounds $|R_{4,R}(t)|$ by $C g_\Sigma\delta^2 L/(h v)$, and Appendix~H of \cite{CCKK26supp} gives the additional bound $C g_\Sigma\delta^2 L^{3/2}/(d_c v^{3/2})$. With $y:=v/\eps$, the smaller bound integrates to at most
\[
 \frac{C g_\Sigma\delta^2 L}{h}
 \left(\int_1^{d_c^{-2}}\frac{\dd y}{y}
       +\int_{d_c^{-2}}^\infty\frac{\dd y}{d_c y^{3/2}}\right)
 =\frac{C g_\Sigma\delta^2 L}{h}\bigl(2\log(1/d_c)+2\bigr).
\]
Here we extended the integral of the nonnegative upper bound to infinity, so the estimate holds even if the crossover $v=\eps/d_c^2$ occurs after the path ends. If $J_c<J_+$, we use this bound and choose $h:=A\delta\sqrt{LJ_c/K_+}$ to balance it against smoothing. Otherwise part~\textup{(i)} already gives \eqref{eq:two-sided-width-cancellation}. Since both logarithmic factors are at least $1$, the width bound \eqref{eq:one-sided-width-floor} covers $\delta L>1$ and $\eps\ge1/4$ as in part~\textup{(i)}.

Finally, for the fixed-gap bounds summarized before Theorem~\ref{th:one-sided}, the assumption $c_+ \ge c_0$ implies $K_+ \le 1/c_0$ and $J_+ \le (1 + \tfrac{1}{2}\log(1/c_0)) H$. If in addition $c \ge c_0$, then $J_c \le 1 + \log(1/c_0)$. Substituting these inequalities into \eqref{eq:one-sided-width} and \eqref{eq:two-sided-width-cancellation} yields the stated fixed-gap rates.
\end{proof}

\subsection{The relative-moment bound}\label{sec:relative-proof}

To prove Theorems~\ref{th:gap} and~\ref{th:main}, we first identify the regime where the bound $1$ suffices. Recall that $\kappa=\min\{1/c,L\}$. When $\kappa=L$, one Gaussian coordinate gives $g_\Sigma\ge\sqrt{2/\pi}$. When $\kappa=1/c$ and $p\ge2$, the Sudakov--Fernique comparison in Subsection~\ref{sec:one-sided-proof} gives $g_\Sigma^2\ge C^{-1}cL$, since $c_+\ge c$. The single-coordinate bound covers $p=1$ as well. Thus
\begin{equation}\label{eq:width-gap-product}
 \kappa g_\Sigma^2 \ge C^{-1} L.
\end{equation}
If $\delta L>g_\Sigma$, then $\delta\kappa g_\Sigma>\kappa g_\Sigma^2/L\ge C^{-1}$. This term appears in $\mathcal B(c)$ and is bounded by the envelope term in $\mathcal M(c)$ because $\kappa\le c^{-17/6}$ for $c>0$. The probability bound $1$ therefore suffices for both theorems in this regime.

Henceforth assume $\delta L\le g_\Sigma$. Lemma~C.2 of \cite{CCKK26unr} gives $\E\|W\|_\infty\le C(g_\Sigma+\delta L)\le C'g_\Sigma$. This controls the boundary coefficient in Proposition~1 of \cite{CCKK26unr} and Appendix~H of \cite{CCKK26supp}. We verify the corresponding layer bound along the path below.

\begin{proof}[Proof of Theorem~\ref{th:gap}]
We compare the smoothed endpoints in the support of $\Sigma$, where Gaussian integration by parts can be carried out even when $\Sigma$ is singular.

\emph{Step 1: Support-space reduction and smoothing error.}
Factor $\Sigma=UU^\top$ with $U\in\R^{p\times r}$ of full column rank. Each null direction of $\Sigma$ has zero variance in every centered summand, so $\xi_i$ lies almost surely in the range of $U$. Its support coordinate $\zeta_i^0:=U^\dagger\xi_i$ therefore satisfies $U\zeta_i^0=\xi_i$ and $\sum_i\Cov(\zeta_i^0)=I_r$. The target Gaussian is $UG$ for $G\sim N(0,I_r)$ independent of the summands. Let $u_1,\ldots,u_{2p}$ be the rows of $U$ and their negatives, viewed as vectors in $\R^r$. They have unit norm because $\Sigma_{jj}=1$. The upper and lower constraints on $Ux$ then give the polyhedron $P(q):=\{x:u_j^\top x\le q_j,\ j\le 2p\}$ with signed thresholds $q\in\R^{2p}$. Write $P^s(q):=P(q+s\mathbf1)$ for a common threshold displacement $s$. In particular, $\|x\|_U:=\max_j|u_j^\top x|=\|Ux\|_\infty$, so $\|\zeta_i^0\|_U\le\delta$.

For $h>0$, replace the rectangle indicator by the logistic smoother
\[
 F_{q,h}(x) := \left(1 + \sum_{j=1}^{2p} e^{(u_j^\top x - q_j)/h}\right)^{-1}.
\]
For $h \ge A\delta$, Lemma~2 of \cite{CCKK26unr} bounds the smoothing error by $C h g_\Sigma L$. When $c > 0$, the upper- and lower-face calculation from Subsection~\ref{sec:one-sided-proof} gives the additional bound $C h g_\Sigma / c$ because $c_+ \ge c$. Combining the two bounds, the smoothing error is at most $C h g_\Sigma \kappa$, including at $c = 0$.

\emph{Step 2: Calibrated path and cubic term.}
Define $\eps:=Lh^2$. When $\eps<1/4$, the ordinary Slepian path $\sqrt{1-v}\sum_i\zeta_i^0+\sqrt v\,G$ first runs to $v=\eps/(1+\eps)$. From that endpoint we follow the calibrated path
\[
 U_t := \frac{(1+t)\sum_{i=1}^n B_{i,t}\zeta_i^0 + \sqrt{t+\eps}\,G}{\sqrt{1+\eps}},
 \qquad \Prb(B_{i,t} = 1) = \frac{1-t}{(1+t)^2}, \quad 0 \le t \le 1,
\]
where the Bernoulli masks are mutually independent at each $t$ and independent of the summands and $G$. The retained sum $D_t:=(1+t)\sum_iB_{i,t}\zeta_i^0$ has covariance $(1-t)I_r$ since $(1+t)^2\Prb(B_{i,t}=1)=1-t$. Thus $\Cov(U_t)=I_r$ and $U_1=G$.

We split the Gaussian in the numerator into two independent parts of variance $\sigma_t^2:=(t+\eps)/2$ in each unit direction. One part supplies integration by parts, and the other forms the base $V:=D_t+\sigma_tG_0$, where $G_0$ is standard Gaussian and independent of the summands and masks. For any fixed retained set $I$, independence and centering give $\sum_{i\in I}\xi_i=\E[W\mid(\xi_i)_{i\in I}]$. Conditional Jensen's inequality, followed by averaging over the masks, gives $\E\|D_t\|_U\le 2\E\|W\|_\infty$. Also $\E\|\sigma_tG_0\|_U=\sigma_tg_\Sigma\le g_\Sigma$. For $t\le2/3$, the retained sum has face variance $1-t\ge1/3$ and each summand has face norm at most $2\delta$. For $t>2/3$, the Gaussian component has face variance $\sigma_t^2\ge1/3$. In each case apply Lemma~1 (rectangle anti-concentration) of \cite{CCKK26unr} to that component. Conditioning on the other component $R$ translates the thresholds to $q_j-u_j^\top R$ and preserves the law of the component to which the lemma applies. Averaging the uniform bound gives
\[
 \Prb\{V\in P^s(q)\setminus P^{-s}(q)\}\le C(s+\delta)g_\Sigma,\qquad s>0.
\]

For the cubic term, the paired-derivative argument of Chernozhukov, Chetverikov, Kato, and Koike \cite{CCKK26unr} integrates by parts twice in the repeated summand direction. All summands share the same evaluation point, so their signed third moments are added before taking the operator norm. For each coordinate $j$, the resulting matrix is $U^\dagger T_j(U^\dagger)^\top$, whose norm is at most $s_3$ by \eqref{eq:relative-moments} and $U^\dagger\Sigma(U^\dagger)^\top=I_r$. The third-moment multiplier before normalization is $(1+t)^3\Prb(B_{i,t}=1)=1-t^2$, whose derivative is proportional to $t$. Proposition~1 of \cite{CCKK26unr} therefore bounds the cubic contribution to the derivative by $C s_3 g_\Sigma L t/(t+\eps)$ in absolute value. Its integral is at most $C s_3 g_\Sigma L$, and the contribution vanishes identically under exact aggregate cancellation.

\emph{Step 3: Pointwise fourth-order bounds.}
For $v:=t+\eps$, let $R_4(t)$ be the fourth-order remainder in the derivative of $\E F_{q,h}(U_t)$. The covariance-unrestricted estimate of \cite[Proposition~1]{CCKK26unr} and the positive-gap estimate in Appendix~\ref{app:h3} give
\begin{equation}\label{eq:gap-pointwise}
 |R_4(t)| \le C\frac{s_4 g_\Sigma L}{h v}
 \qquad\text{and}\qquad
 |R_4(t)| \le C\frac{s_4 g_\Sigma L^{3/2}}{d_c v^{3/2}} \quad (c > 0).
\end{equation}
To see how $s_4$ enters both bounds, fix a contrast $u$ with $u^\top\Sigma u=1$ and write $Y_i:=u^\top\xi_i$. The repeated derivative direction contributes $Y_i^2$. Bounding the product of the two remaining face coordinates by half the sum of their squares produces the two forms
\[
 \sum_i \E[Y_i^2 \xi_{ij}^2] = u^\top Q_j u
 \qquad\text{and}\qquad
 \sum_i \E[Y_i^2]\E[\xi_{ij}^2] = u^\top \widetilde Q_j u.
\]
The first occurs when the square uses the repeated copy in \eqref{eq:patterns}, the second when it uses an independent copy. Each is at most $s_4$ by \eqref{eq:relative-moments}. Appendix~\ref{app:h3} shows how the translated weights preserve this bound term by term, with a factor of at most $2$ for the normal projection in \eqref{h3:eq:hessian}. Retaining the exterior angle on each ridge and integrating once more by parts on each facet gives the extra inverse Gaussian scale in the second estimate.

\emph{Step 4: Integration and bandwidth choice.}
The initialization interval has length at most $\eps=Lh^2$, so the direct coordinate bounds in Subsection~\ref{sec:direct-estimates} cost at most $C g_\Sigma L(\gamma_3+\gamma_4/h)\le C g_\Sigma L(s_3+s_4/h)$. Along the calibrated path the first estimate in \eqref{eq:gap-pointwise} integrates to $(C s_4g_\Sigma L/h)\log(1+1/\eps)$. At $c>0$ the two bounds agree at $v_*=\eps/d_c^2$. Integrating $1/v$ from $\eps$ to $v_*$ gives $2\log(1/d_c)$, and the integral of the second bound from $v_*$ to infinity is at most $2C s_4g_\Sigma L/h$. Extending the integral of the smaller bound to infinity thus gives a second estimate regardless of where the actual path ends. Define $\ell_c(h):=\min\{\log_+(1/(Lh^2)),\log(1/d_c)\}$, interpreting the second entry as $+\infty$ at $c=0$. Taking the better bound gives total fourth-order cost at most $C s_4 g_\Sigma L(1+\ell_c(h))/h$, including initialization. For $\eps\ge1/4$, we use the ordinary Slepian path over $0\le v\le1$. The direct estimates $C\gamma_3g_\Sigma/h^2$ and $C\gamma_4g_\Sigma/h^3$ apply throughout, since the bounded and Gaussian components have face variances $1-v$ and $v$, one of which is at least $1/2$. As $h^{-2}\le4L$, integration gives the same bounds.

To balance this fourth-order cost against the smoothing cost $C h g_\Sigma\kappa$, choose
\[
 h:= A\max\{\delta,\, a\sqrt{L H_c(a)/\kappa}\},\qquad a=\sqrt{s_4},
\]
with a sufficiently large absolute $A\ge1$. Here $s_4\ge\gamma_4>0$ because each coordinate of $W$ has unit variance. Since $H_c(a)\ge1$, we have $1/(Lh^2)\le (\sqrt\kappa/(aL))^2$. Combining this finite-time cutoff with $1+\log(1/d_c)=J_c$ gives $1+\ell_c(h)\le2H_c(a)$. Thus the fourth-order term is at most $C a g_\Sigma\sqrt{L\kappa H_c(a)}$, while smoothing costs at most $C g_\Sigma(\delta\kappa+a\sqrt{L\kappa H_c(a)})$. Adding the cubic term and using $\rh(W,G_\Sigma)\le1$ proves \eqref{eq:operator-gap}. For $c>0$, the simplified bound follows from $H_c(a)\le J_c\le1+\log(1/c)$.
\end{proof}

The proof of the coordinate-moment bound (Theorem~\ref{th:main}) uses the same calibrated interpolation path, but estimates the signed cubic term using coordinate entries and bounds the translated fourth-order terms without replacing every coordinate product by $\delta^4$. Appendix~\ref{ap:moment} carries out those estimates on facets and ridges, treating nearly coplanar third normals separately.

\subsection{Expected-curvature smoothing and Gaussian comparison}\label{sec:local-lemmas}

This subsection gives self-contained proofs of the two pairwise-gap lemmas used in Sections~\ref{sec:small}, \ref{sec:proxy}, and~\ref{sec:one-sided-proof}.

\begin{lemma}[Expected-curvature smoothing]\label{lem:expected-curvature}
Let $A = \{x \in \R^p : \nu_\alpha^\top x \le a_\alpha,\ \alpha \in \mathcal{F}\}$ be a finite closed polyhedron whose face normals $\nu_\alpha$ are distinct elements of $\{\pm e_1,\ldots,\pm e_p\}$. For $h > 0$, define
\begin{align*}
 w_\alpha(x) &:= e^{(\nu_\alpha^\top x - a_\alpha)/h}, &
 T(x) &:= \sum_{\alpha \in \mathcal{F}} w_\alpha(x), \\
 F_{A,h}(x) &:= \frac{1}{1 + T(x)}, &
 \Psi_{A,h}(x) &:= h\log\bigl(1 + T(x)\bigr).
\end{align*}
Then the following statements hold:
\begin{enumerate}
\item[\textup{(i)}] For every $x \in \R^p$,
\[
 |F_{A,h}(x) - \ind_A(x)| \le 2h \tr D^2\Psi_{A,h}(x)
 \qquad\text{and}\qquad
 \sum_{j \ne k} |\partial_{jk}\Psi_{A,h}(x)| \le \tr D^2\Psi_{A,h}(x) \le \frac{1}{h}.
\]
\item[\textup{(ii)}] Let $W = \sum_{i=1}^n \xi_i$ be a sum of independent centered random vectors with $\|\xi_i\|_\infty \le \delta$ almost surely and covariance $\Sigma = \Cov(W)$. Then for every $h \ge \delta$,
\[
 \E\tr\bigl(\Sigma D^2\Psi_{A,h}(W)\bigr) \le e^8 \E\|W\|_\infty.
\]
For $G_\Sigma \sim N(0,\Sigma)$, we have $\E\tr(\Sigma D^2\Psi_{A,h}(G_\Sigma)) \le \E\|G_\Sigma\|_\infty$ for every $h > 0$.
\item[\textup{(iii)}] If $\Sigma$ has unit diagonal and two-sided correlation gap $c > 0$, then for every $h \ge \delta$,
\[
 \E|F_{A,h}(W) - \ind_A(W)| + \E|F_{A,h}(G_\Sigma) - \ind_A(G_\Sigma)|
 \le \frac{C h\sqrt{L}}{c},
\]
where $C > 0$ is an absolute constant.
\end{enumerate}
\end{lemma}

\begin{proof}
Suppress the subscripts $A,h$ and set $\pi_0 := F$, $\pi_\alpha := w_\alpha/(1+T)$, $\theta := 1 - F = \sum_{\alpha \in \mathcal{F}} \pi_\alpha$, $v := \sum_{\alpha \in \mathcal{F}} \pi_\alpha \nu_\alpha$, and $\kappa_0 := h\tr D^2\Psi$. Direct differentiation gives $\partial_k \pi_\alpha = \pi_\alpha(\nu_{\alpha k} - v_k)/h$, so
\[
 \nabla\Psi = v,\qquad
 D^2\Psi = \frac{1}{h}\biggl(\sum_{\alpha \in \mathcal{F}} \pi_\alpha \nu_\alpha \nu_\alpha^\top - v v^\top\biggr),\qquad
 \|v\|_1 \le \theta \le 1.
\]
Since $\|\nu_\alpha\|_2 = 1$, taking the trace yields $\kappa_0 = \theta - \|v\|_2^2 \le 1$. Writing $\pi_* := \max_{\alpha \in \mathcal{F}} \pi_\alpha$, we have $\|v\|_2 \le \|v\|_1 \le \theta$, so $\kappa_0 \ge \theta(1-\theta)$. Because distinct signed coordinate normals have nonpositive inner products, $\|v\|_2^2 \le \sum_{\alpha \in \mathcal{F}} \pi_\alpha^2 \le \theta \pi_*$, which gives $\kappa_0 \ge \theta(1-\pi_*)$. If $x \in A$, then $w_\alpha(x) \le 1$ for all $\alpha$, so $\pi_* \le 1/2$ and $|F - \ind_A| = \theta \le 2\kappa_0$. If $x \notin A$, then $T(x) > 1$, so $\theta > 1/2$ and $|F - \ind_A| = 1-\theta \le 2\kappa_0$. For the off-diagonal Hessian sum, note that $\sum_\alpha \pi_\alpha \nu_\alpha \nu_\alpha^\top$ is diagonal, so $\partial_{jk}\Psi = -v_j v_k / h$ for $j \ne k$. Therefore,
\[
 \sum_{j \ne k} |\partial_{jk}\Psi|
 = \frac{\|v\|_1^2 - \|v\|_2^2}{h}
 \le \frac{\theta - \|v\|_2^2}{h}
 = \tr D^2\Psi
 \le \frac{1}{h},
\]
which proves part~\textup{(i)}.

For part~\textup{(ii)}, include the zero face $\nu_0 := 0$ with weight $w_0 := 1$ to write the Hessian in the positive semidefinite form
\[
 D^2\Psi(x) = \frac{1}{2h}\sum_{\alpha,\beta \in \{0\}\cup\mathcal{F}} \pi_\alpha(x)\pi_\beta(x)\,(\nu_\alpha - \nu_\beta)(\nu_\alpha - \nu_\beta)^\top.
\]
For any shift $z$ with $\|z\|_\infty \le r$, each ratio $w_\alpha(x+z)/w_\alpha(x)$ lies in $[e^{-r/h}, e^{r/h}]$, so each normalized weight $\pi_\alpha(x+z)$ changes by at most a factor $e^{2r/h}$. Therefore,
\begin{equation}\label{eq:hessian-stability}
 e^{-4r/h} D^2\Psi(x) \preceq D^2\Psi(x+z) \preceq e^{4r/h} D^2\Psi(x),
 \qquad \|z\|_\infty \le r.
\end{equation}
Let $W_{-i} := W - \xi_i$ and $\Sigma_i := \E[\xi_i \xi_i^\top]$. By independence and centering of $\xi_i$, the fundamental theorem of calculus and two applications of \eqref{eq:hessian-stability} with $r = \delta$ give
\begin{align*}
 \E\bigl[W^\top \nabla\Psi(W)\bigr]
 &= \sum_{i=1}^n \E\bigl[\xi_i^\top \{\nabla\Psi(W_{-i}+\xi_i) - \nabla\Psi(W_{-i})\}\bigr] \\
 &= \sum_{i=1}^n \E\int_0^1 \xi_i^\top D^2\Psi(W_{-i} + t\xi_i)\xi_i\,\dd t \\
 &\ge e^{-4\delta/h} \sum_{i=1}^n \E\tr\bigl(\Sigma_i D^2\Psi(W_{-i})\bigr)
  \ge e^{-8\delta/h} \E\tr\bigl(\Sigma D^2\Psi(W)\bigr).
\end{align*}
Since $\|\nabla\Psi\|_1 = \|v\|_1 \le 1$, the left-hand side is at most $\E\|W\|_\infty$, yielding $\E\tr(\Sigma D^2\Psi(W)) \le e^8 \E\|W\|_\infty$ whenever $h \ge \delta$. For $G_\Sigma$, Gaussian integration by parts gives $\E\tr(\Sigma D^2\Psi(G_\Sigma)) = \E[G_\Sigma^\top \nabla\Psi(G_\Sigma)] \le \E\|G_\Sigma\|_\infty$ for all $h > 0$, even when $\Sigma$ is singular.

For part~\textup{(iii)}, part~\textup{(i)} and unit diagonal of $\Sigma$ give
\[
 \tr(\Sigma D^2\Psi)
 = \tr D^2\Psi + \sum_{j \ne k} \Sigma_{jk} \partial_{jk}\Psi
 \ge \bigl(1 - \max_{j \ne k}|\Sigma_{jk}|\bigr)\tr D^2\Psi
 = c \tr D^2\Psi.
\]
By Bernstein's inequality and a union bound over the $p$ coordinates, $\E\|W\|_\infty \le C(\sqrt{L} + \delta L)$, while $\E\|G_\Sigma\|_\infty \le C\sqrt{L}$. Combining parts~\textup{(i)} and~\textup{(ii)} with the trivial bound $\tr D^2\Psi \le 1/h$ yields
\[
 \E\tr D^2\Psi(W)
 \le \frac{C}{c}\min\{\sqrt{L} + \delta L,\, h^{-1}\}
 \le \frac{C\sqrt{L}}{c}
\]
for every $h \ge \delta$ (using the first term if $\delta\sqrt{L} \le 1$ and the second term otherwise). The same bound holds for $G_\Sigma$, and multiplying by $2h$ proves part~\textup{(iii)}.
\end{proof}

\begin{lemma}[Gaussian comparison under a pairwise gap]\label{lem:gaussian-comparison}
Let $\Sigma$ and $T$ be $p \times p$ positive semidefinite matrices with unit diagonal, and define $c_T := 1 - \max_{j \ne k}|T_{jk}|$ and $\Delta := \|\Sigma - T\|_{\max}$. If $c_T > 0$, then there exists an absolute constant $C > 0$ such that
\[
 \rh(G_\Sigma, G_T) \le C \min\left\{1,\, \frac{\Delta L}{c_T}\right\}.
\]
\end{lemma}

\begin{proof}
If $\Delta > c_T/2$, then $\Delta L / c_T > 1/2$ and the trivial bound $\rh(G_\Sigma, G_T) \le 1$ suffices. Assume therefore that $\Delta \le c_T/2$. By monotone limits, it suffices to bound $|\Prb(G_\Sigma \in A) - \Prb(G_T \in A)|$ uniformly over finite closed rectangles $A = \{w \in \R^p : \nu_a^\top w \le b_a,\ a \in \mathcal{F}\}$ with distinct face normals $\nu_a \in \{\pm e_1,\ldots,\pm e_p\}$. Since both Gaussian vectors have continuous marginals, we may further assume that $A$ has nonempty interior, as otherwise both probabilities vanish.

Suppose first that both $\Sigma$ and $T$ are positive definite. For $\lambda \in [0,1]$, set $C_\lambda := (1-\lambda)\Sigma + \lambda T$. Each $C_\lambda$ is positive definite with unit diagonal and two-sided gap $c(C_\lambda) \ge c_T - \Delta \ge c_T/2$. Fix a positive definite unit-diagonal covariance $C$ with gap $c(C) > 0$, write $C = B B^\top$ with $B$ invertible, and set $g(x,C) := \Prb(x + G_C \in A) = \Prb(G \in P(x))$ where $G \sim N(0,I_p)$ and $P(x) := \{z \in \R^p : u_a^\top z \le t_a(x),\ a \in \mathcal{F}\}$ with $u_a := B^\top \nu_a$ and $t_a(x) := b_a - \nu_a^\top x$. Since $C$ has unit diagonal, each $u_a$ is a unit vector. Put $\rho_{ab}:=u_a^\top u_b$. For any two distinct non-antipodal normals, we have $|\rho_{ab}|\le 1-c(C)$.

Let $\varphi_p$ denote the standard Gaussian density on $\R^p$, and write $\rho_{F_a} := \int_{F_a} \varphi_p\,\dd\mathcal{H}^{p-1}$ and $\rho_{E_{ab}} := \int_{E_{ab}} \varphi_p\,\dd\mathcal{H}^{p-2}$ for the Gaussian surface measures of the facet $F_a = P(x) \cap \{u_a^\top z = t_a(x)\}$ and ridge $E_{ab} = F_a \cap F_b$. Set $q_a := \rho_{F_a}$ and $q_{ab} := (1 - \rho_{ab}^2)^{-1/2} \rho_{E_{ab}}$ for non-antipodal $a \ne b$ (and $q_{ab} := 0$ for antipodal pairs, whose parallel facets do not intersect). Differentiating $\Prb(G \in P)$ with respect to the thresholds gives $\partial_{t_a} \Prb(G \in P) = q_a$, and a second differentiation gives
\[
 \partial_{t_a t_b}\Prb(G \in P) = q_{ab} \quad (a \ne b),
 \qquad
 \partial_{t_a t_a}\Prb(G \in P) = -t_a q_a - \sum_{b \ne a} \rho_{ab} q_{ab}.
\]
By the chain rule for $t_a(x) = b_a - \nu_a^\top x$, we obtain
\begin{equation}\label{eq:gauss-comp-hess}
 \sum_{j,k=1}^p |\partial_{jk} g(x,C)|
 \le \sum_{a \in \mathcal{F}} |t_a(x)|\, q_a + 4 \sum_{a < b} q_{ab}.
\end{equation}
To bound the right-hand side, define $R(z) := 1 + \max \|\Pi_S z\|_2$, where $S$ ranges over all subspaces spanned by at most two linearly independent normals from $\{u_a : a \in \mathcal{F}\}$. There are at most $2p + (2p)^2$ such subspaces, each of dimension at most $2$, so a union bound over chi-squared tails gives $\E[R(G)^2] \le C L$, and $R$ is $1$-Lipschitz. For any $z$ in the relative interior of a facet $F_a$ or ridge $E_{ab}$ and any $y$ in its outward normal cone with $0 < \|y\|_2 < 1/(4R(z))$, the unique nearest point of $P(x)$ to $z + y$ is $z$, so these outward tubes are disjoint across distinct faces. On each tube, $3R(z)/4 \le R(z+y) \le 5R(z)/4$ and $|z^\top y| \le R(z)\|y\|_2 \le 1/4$, so $\varphi_p(z+y)/\varphi_p(z)$ is bounded below by an absolute constant. At radius $r(z) := 1/(4R(z))$, the normal cross-section has length $r(z)$ on a facet $F_a$ and area $\vartheta_{ab}\,r(z)^2/2$ on a ridge $E_{ab}$, where $\vartheta_{ab} \in (0,\pi)$ is the exterior angle between $u_a$ and $u_b$. Integrating $R(w)^2 \varphi_p(w)$ over these disjoint tubes therefore gives
\[
 \sum_{a \in \mathcal{F}} |t_a(x)|\, q_a + \sum_{a < b} \vartheta_{ab}\,\rho_{E_{ab}}
 \le C\,\E[R(G)^2] \le C L,
\]
where the second sum runs over non-antipodal pairs.
For each such pair $(a,b)$, we have $\sin\vartheta_{ab} = \sqrt{1 - \rho_{ab}^2}$ and $1 - \rho_{ab}^2 \ge c(C)$. Since $\sin\vartheta \le \vartheta$ on $(0,\pi)$, it follows that
\[
 q_{ab}
 = \frac{\sqrt{1 - \rho_{ab}^2}}{1 - \rho_{ab}^2}\,\rho_{E_{ab}}
 \le \frac{\vartheta_{ab}}{c(C)}\,\rho_{E_{ab}}.
\]
Substituting this estimate into \eqref{eq:gauss-comp-hess} yields $\sum_{j,k=1}^p |\partial_{jk} g(x,C)| \le C L / c(C)$ uniformly in $x$.

Let $\varphi_\lambda$ denote the density of $N(0,C_\lambda)$. Direct differentiation gives
\[
 \frac{\partial}{\partial\lambda}\varphi_\lambda(y)
 =\frac12\sum_{j,k=1}^p(T_{jk}-\Sigma_{jk})
 \partial_{jk}\varphi_\lambda(y).
\]
Since $C_\lambda$ is uniformly positive definite for $\lambda\in[0,1]$, we may differentiate $g(x,C_\lambda)=\int_A\varphi_\lambda(y-x)\dd y$ under the integral sign to obtain
\[
 \frac{\mathrm d}{\mathrm d\lambda}g(x,C_\lambda)
 =\frac12\sum_{j,k=1}^p(T_{jk}-\Sigma_{jk})
 \partial_{jk}g(x,C_\lambda).
\]
Setting $x=0$ and integrating over $\lambda\in[0,1]$ gives
\[
 |\Prb(G_T \in A) - \Prb(G_\Sigma \in A)|
 \le \frac{1}{2}\int_0^1 \Delta \sup_{x \in \R^p}\sum_{j,k=1}^p |\partial_{jk} g(x,C_\lambda)|\,\dd\lambda
 \le \frac{C \Delta L}{c_T},
\]
using $c(C_\lambda) \ge c_T/2$. Finally, when $\Sigma$ or $T$ is singular, apply the positive definite bound to $\Sigma_\eta := (\Sigma + \eta I_p)/(1+\eta)$ and $T_\eta := (T + \eta I_p)/(1+\eta)$ for $\eta > 0$. Both matrices are positive definite with unit diagonal, $c(T_\eta) = (c_T + \eta)/(1+\eta) \ge c_T$, and $\|\Sigma_\eta - T_\eta\|_{\max} = \Delta/(1+\eta) \le \Delta$. Letting $\eta \downarrow 0$, weak convergence and the continuity of the standard normal marginals of $G_\Sigma$ and $G_T$ yield the same bound for every rectangle $A$.
\end{proof}

\appendix
\addtocontents{toc}{\protect\setcounter{tocdepth}{1}}

\section{The late fourth-order estimate}\label{app:h3}

The remainder in the interpolation identity of Section~\ref{sec:envelope} is a sum of fourth derivatives of the logistic smoother. Integrating twice in a repeated random direction produces the matrix \(GG^\top - I_r\). When both remaining derivatives act on a single face, one further Gaussian integration by parts yields a cubic Hermite polynomial; when they act on distinct faces, we retain the exterior angle between the two face normals. Both operations gain a factor of the inverse Gaussian scale \(\sigma^{-1}\), which caps the late-time contribution at the gap-dependent logarithm used in Section~\ref{sec:relative-proof}.

We first record dimension-based matrix estimates for a general base $V$. For any polyhedron $P(a) = \{x \in \R^r : u_j^\top x \le a_j \text{ for all } j \le 2p\}$ and $s > 0$, write $P^s(a) := P(a + s\mathbf{1})$ for the polyhedron with all thresholds shifted outward by $s$. We call $V$ \emph{concentrated} if, for every threshold vector $a$ and every $s > 0$,
\begin{equation}\label{eq:general-base-ac}
 \Prb\{V \in P(a + s\mathbf{1}) \setminus P(a - s\mathbf{1})\} \le C_0 (s + \delta)\sqrt{L}.
\end{equation}
For the base along the interpolation path, we also use the width-dependent matrix estimates in \cite[Appendix~H]{CCKK26supp}, as explained at the end of this appendix.

Throughout this appendix, we assume that $V$ is concentrated in the sense of \eqref{eq:general-base-ac}. Let $G\sim N(0,I_r)$ be independent of $V$ and set $U_*:=V+\sigma G$. Unless otherwise stated, we assume that $\delta\sqrt L\le\sigma\le1$ and $h\ge\delta$. The bound \eqref{h3:eq:surface-bounds} in Lemma~\ref{h3:lem:surfaces} holds for every $0<\sigma\le1$. Write $[m]:=\{1,\ldots,m\}$ for the indices of the $m=2p$ signed face normals.

For a threshold vector $a$, define the logistic logits and weights by
\[
 q_j(x) := \frac{u_j^\top x - a_j}{h},\qquad
 F(x) := \frac{1}{1 + \sum_{j=1}^m e^{q_j(x)}},\qquad
 \pi_j(x) := e^{q_j(x)} F(x),\qquad
 \theta(x) := 1 - F(x).
\]
For an ordered tuple $\alpha = (\alpha_1,\ldots,\alpha_k) \in [m]^k$, set $W_\alpha := F \prod_{b=1}^k \pi_{\alpha_b}$, and let $\norm{\cdot}_*$ denote the nuclear norm of a matrix. The two-sided correlation gap $c > 0$ means that $|u_j^\top u_k| \le 1 - c$ for all normals coming from distinct original coordinates (excluding antipodal pairs of the same coordinate). For linearly independent normals, define
\[
 \vartheta_{jk} := \arccos(u_j^\top u_k),\qquad
 \lambda_{jk} := \vartheta_{jk}\sin\vartheta_{jk},\qquad
 d_c := c(2 - c),
\]
and let $\cD$ denote the set of ordered pairs $(j,k)\in[m]^2$ for which $u_j$ and $u_k$ are linearly independent. The angle weights then satisfy
\begin{equation}
 \lambda_{jk} \ge \sin^2\vartheta_{jk} \ge d_c
 \qquad \text{for all } (j,k) \in \cD.
 \label{h3:eq:gap}
\end{equation}

\subsection{Gaussian surface estimates on facets and ridges}

The surface estimates in this subsection rely on two geometric cancellations. On facets, weighting by the Lipschitz function $|b_j|$ preserves the paired-ridge cancellation after applying Gauss--Green on each facet. On ridges (codimension-$2$ faces), weighting each ridge by its exterior angle $\vartheta_E$ produces a spherical divergence identity at every codimension-$3$ face. Both quantities can therefore be localized to short disjoint outward tubes.

For a proper full-dimensional polyhedron $P$ with normals $\{u_j\}$, write $F_j$ for its facets with supporting equations $u_j^\top g = b_j$. Let $E$ run over its codimension-$2$ faces (ridges); each ridge is shared by two facets, and $\vartheta_E$ denotes the angle between their outward normals. Define the weighted facet and ridge integrals
\begin{align}
 J_{\mathrm f}(P) &:= \sum_j |b_j|
   \int_{F_j} (\norm{g}^2 - r)\varphi_r(g)\dd\mathcal{H}^{r-1}(g),
 \label{h3:eq:Jf}\\
 J_{\mathrm e}(P) &:= \sum_E \vartheta_E
   \int_E (\norm{g}^2 - r)\varphi_r(g)\dd\mathcal{H}^{r-2}(g).
 \label{h3:eq:Je}
\end{align}
Both quantities are $0$ when $P$ is empty or equals $\R^r$, and there are no codimension-$2$ faces when $r = 1$.

\begin{lemma}[Two localized surface estimates]\label{h3:lem:surfaces}
For every target polyhedron $P_0$ (empty or full dimensional) with face normals $\{u_j\}$ and every $0 < \sigma \le 1$, we have that
\begin{equation}
 \E\bigl|J_{\mathrm f}((P_0 - V)/\sigma)\bigr|
 + \E\bigl|J_{\mathrm e}((P_0 - V)/\sigma)\bigr|
 \le C\bigl(\sigma L^2 + \delta L^{5/2}\bigr),
 \label{h3:eq:surface-bounds}
\end{equation}
where $C$ depends only on $C_0$ in \eqref{eq:general-base-ac}. No angle separation is needed for this bound.
\end{lemma}

\begin{proof}
We first fix $P$ and bound its surface integrals by Gaussian mass in an outer layer. The width of the layer at $g$ will depend on the components of $g$ normal to the faces that occur in the proof. Define $R(g)$ as $1$ plus the largest length of the projection of $g$ onto a span of at most three linearly independent normals from our fixed list of $m=2p$. This function is $1$-Lipschitz. Each projected Gaussian has norm with tail at most $C e^{-t^2/4}$ at $t\ge0$, by the exponential moment of a chi-squared variable with at most three degrees of freedom. A union bound over at most $m+m^2+m^3$ spans, followed by integration of the tail above $C\sqrt L$, gives
\begin{equation}
 \E R(G)^q \le C_q L^{q/2},\qquad q = 1,2,3,4.
 \label{h3:eq:R-moments}
\end{equation}
We claim that both $|J_{\mathrm f}(P)|$ and $|J_{\mathrm e}(P)|$ are bounded by
\begin{equation}
 C\,\E_G\!\left[R(G)^4 \ind\bigl\{G \in P^{1/R(G)} \setminus P\bigr\}\right].
 \label{h3:eq:localized}
\end{equation}
The claim is immediate for $P$ empty or equal to $\R^r$.

We use the following conventions here and in Appendix~\ref{ap:moment}. For a face $F$, let $T_F:=\operatorname{span}\{x-y:x,y\in F\}$ be the subspace parallel to its affine hull and let $Q_F$ be the orthogonal projection onto $T_F$. We call $T_F^\perp$ the \emph{normal space} of $F$. For a smooth vector field $X:\R^r\to T_F$, define $\operatorname{div}_F X(x):=\tr(Q_F DX(x))$, where $DX(x)$ is the Jacobian matrix of $X$ at $x$. This is the usual divergence in orthonormal coordinates on the affine hull of $F$. Since $Q_FX(x)=X(x)$ and $\nabla\varphi_r(x)=-x\varphi_r(x)$, the product rule gives
\begin{equation}\label{eq:gaussian-divergence}
 \operatorname{div}_F(X\varphi_r)(x)
 =\bigl(\tr(Q_F DX(x))-X(x)^\top x\bigr)\varphi_r(x).
\end{equation}

Suppose that $u_\ell^\top x\le b_\ell$ on $F$, with equality precisely on a relative facet $H$ of $F$. For any $x_0\in H$ and $x\in F$, we have $x-x_0\in T_F$ and hence
$
 (Q_Fu_\ell)^\top(x-x_0)
 =u_\ell^\top(x-x_0)
 =u_\ell^\top x-b_\ell\le0,
$
with strict inequality for $x\in F\setminus H$. Thus the outward unit normal to $H$ in the affine hull of $F$ is
\begin{equation}\label{eq:relative-normal}
 n_{F,H}=\frac{Q_Fu_\ell}{\norm{Q_Fu_\ell}}.
\end{equation}

For each face $D$, write $z_D$ for the orthogonal projection of any $x\in D$ onto its normal space. This projection is constant on $D$. Write $\rho_D:=\int_D\varphi_r$ with respect to Hausdorff measure of the dimension of $D$.

To reduce the facet integral to its boundary, write $x=z_D+y$ with $y=Q_Dx$ on a face $D$ of codimension $k$. Applying \eqref{eq:gaussian-divergence} with $X(x)=Q_Dx$ and using $Q_D^2=Q_D$, we obtain
\[
 \operatorname{div}_D(y\varphi_r(x))
 =\bigl(\tr(Q_D)-y^\top x\bigr)\varphi_r(x)
 =(r-k-\norm{y}^2)\varphi_r(x).
\]
Thus $(\norm{x}^2-r)\varphi_r(x)$ equals $(\norm{z_D}^2-k)\varphi_r(x)$ minus this divergence. We apply the divergence theorem for convex bodies \cite[Theorem~2.A.1]{BFR26} to each positive-dimensional facet in its affine hull. For an unbounded facet, we first intersect it with a closed ball centered at the origin. Gaussian decay makes the flux through the spherical boundary tend to zero as the radius tends to infinity. We thus obtain
\[
 J_{\mathrm f}(P)
 = \sum_j |b_j|(b_j^2 - 1)\rho_{F_j}
 - \sum_{\{j,k\}} \bigl(|b_j| d_{k\mid j} + |b_k| d_{j\mid k}\bigr)\rho_{E_{jk}}.
\]
Here the second sum counts each ridge $E_{jk}$ once. Since $Q_{F_j}=I-u_ju_j^\top$, \eqref{eq:relative-normal} gives $n_{k\mid j}:=n_{F_j,E_{jk}}=(u_k-\cos(\vartheta_{jk})u_j)/\sin(\vartheta_{jk})$. The signed distance from $b_j u_j$ to the supporting plane of the ridge within $F_j$ is $d_{k\mid j}:=n_{k\mid j}^\top z_{E_{jk}}$. The two normals satisfy $\norm{n_{k\mid j}+n_{j\mid k}}=2\sin(\vartheta_{jk}/2)=\norm{u_j-u_k}\le\vartheta_{jk}$. Hence, with $z:=z_{E_{jk}}$, both $|d_{k\mid j}+d_{j\mid k}|$ and $\bigl||b_j|-|b_k|\bigr|\le |(u_j-u_k)^\top z|$ are at most $\vartheta_{jk}\norm{z}$. Writing the paired coefficient as $(|b_j|-|b_k|)d_{k\mid j}+|b_k|(d_{k\mid j}+d_{j\mid k})$ gives
\begin{equation}
 \bigl||b_j| d_{k\mid j} + |b_k| d_{j\mid k}\bigr|
 \le 2\vartheta_{jk}\norm{z}^2,
 \label{h3:eq:weighted-pair}
\end{equation}
since $|d_{k\mid j}|,|b_k|\le\norm{z}$. The facet coefficient has absolute value at most $C R(x)^3$ on $F_j$ because $|b_j|=|u_j^\top x|$ there.

Applying the same divergence formula with $k=2$ on each ridge gives
\begin{equation}
 J_{\mathrm e}(P)
 = \sum_E \vartheta_E (\norm{z_E}^2 - 2)\rho_E
 - \sum_K \left\langle z_K, \sum_{E \supset K} \vartheta_E n_{E,K}\right\rangle \rho_K,
 \label{h3:eq:edge-identity}
\end{equation}
where $K$ runs over codimension-$3$ faces and $n_{E,K}$ is the outward unit normal to $K$ in the affine hull of $E$: at $x\in K$ the boundary flux from $E$ has coefficient $n_{E,K}^\top (x-z_E)=n_{E,K}^\top z_K$. The second sum is empty when $r\le2$. On unbounded faces the divergence calculation follows by inserting radial cutoffs and letting their radii tend to infinity, since the Gaussian density times any fixed polynomial is integrable on each affine span.

The normals $n_{E,K}$ at $K$ combine to give a bound in terms of its solid angle. Let $C_K$ be the outward normal cone at $K$, and let $\Omega_K:=C_K\cap S^2$ in its three-dimensional normal space. The arc of $\partial\Omega_K$ corresponding to $E\supset K$ joins the two facet normals at $E$ and has length $\vartheta_E$. Its outward spherical conormal is $-n_{E,K}$, since the direction $-n_{E,K}$ points from $K$ into $E$ and has nonpositive inner product with every normal in $C_K$. For a constant vector $v$ in this normal space the tangential field $v-(v^\top\omega)\omega$ on $S^2$ has divergence $-2v^\top\omega$. Its flux across each arc is $-\vartheta_E v^\top n_{E,K}$. Equating the total flux to the divergence integral for every $v$ gives
\begin{equation}
 \sum_{E \supset K} \vartheta_E n_{E,K}
 = 2 \int_{\Omega_K} \omega\dd\mathcal{H}^2(\omega).
 \label{h3:eq:spherical-balance}
\end{equation}
The norm of this sum is at most twice the spherical area $|\Omega_K|$, independently of the number of ridges through $K$.

We now integrate over short outward tubes to obtain \eqref{h3:eq:localized}. For $x$ in the relative interior of any of the faces $D$ above, take $g=x+y$ with $y$ in its outward normal cone and $0<\norm{y}<1/(4R(x))$. Since $y^\top(w-x)\le0$ for every $w\in P$, the unique nearest point of $P$ to $g$ is $x$. Hence $g$ lies outside $P$ and the tubes of distinct faces are disjoint. Lipschitz continuity and $R(x)\ge1$ imply $3R(x)/4\le R(g)\le5R(x)/4$. In particular $\norm{y}<1/R(g)$, so every defining inequality for $P$ holds at $g$ with its threshold increased by $1/R(g)$. Also $|x^\top y|=|z_D^\top y|\le R(x)\norm{y}\le1/4$, since the normal space of $D$ is spanned by at most three independent face normals. The density ratio $\varphi_r(g)/\varphi_r(x)=\exp(-x^\top y-\norm{y}^2/2)$ is thus bounded above and below by absolute constants.

Lebesgue measure in the tube factors into surface measure at $x$ and volume in the orthogonal normal space. At radius $a:=1/(4R(x))$, the normal section has volume $a$ for a facet, $\vartheta_E a^2/2$ for a ridge and $|\Omega_K|a^3/3$ for a codimension-$3$ face. Thus integrating $R(g)^4\varphi_r(g)$ along these sections dominates, up to an absolute factor, the respective surface densities $R(x)^3\varphi_r(x)$, $\vartheta_E R(x)^2\varphi_r(x)$ and $|\Omega_K|R(x)\varphi_r(x)$. These bound all the absolute contributions in \eqref{h3:eq:weighted-pair}--\eqref{h3:eq:spherical-balance} and the facet sum. Summing over the disjoint tubes proves \eqref{h3:eq:localized}.

Finally take $P=(P_0-V)/\sigma$ and average the layer bound over $V$. Given $G=g$, the layer event is precisely
\[
 V\in (P_0-\sigma g)^{\sigma/R(g)}\setminus(P_0-\sigma g).
\]
The translated thresholds and the width are now fixed. Independence leaves $V$ with its original law, so \eqref{eq:general-base-ac} bounds the conditional probability by $C(\sigma/R(g)+\delta)\sqrt L$. Multiplying by $R(g)^4$ and averaging over $G$, we obtain from \eqref{h3:eq:R-moments} the bound
\[
 C\sqrt{L}\bigl\{\sigma\,\E R(G)^3 + \delta\,\E R(G)^4\bigr\}
 \le C\bigl(\sigma L^2 + \delta L^{5/2}\bigr).
\]
This proves \eqref{h3:eq:surface-bounds}.
\end{proof}

The same ridge sections give two estimates for nonnegative integrands. The normal volume $\vartheta_E/(32R(x)^2)$ shows that the tube integral with weight $R^2$ controls $\sum_E\vartheta_E\rho_E$, and the weight $R^4$ controls $\sum_E\vartheta_E\norm{z_E}^2\rho_E$. For $P=(P_0-V)/\sigma$, the conditional layer bound above with weight $R^q$ costs at most $C\sqrt L\{\sigma\E R^{q-1}+\delta\E R^q\}$, where $R=R(G)$. For $q=2,4$, the moment bounds \eqref{h3:eq:R-moments} and the assumption $\sigma\ge\delta\sqrt L$ give
\begin{align}
 \E \sum_E \vartheta_E \rho_E &\le C\sigma L, &
 \E \sum_E \vartheta_E \norm{z_E}^2 \rho_E &\le C\sigma L^2.
 \label{h3:eq:positive-edge}
\end{align}

\subsection{Two matrix estimates for the logistic weights}

We next transfer the surface bounds to the logistic weights $W_\alpha$. Fix an integer $q\ge1$. Independently of $(V,G)$, take independent variables $\Gamma_q,\omega_1,\ldots,\omega_m$, where $\Gamma_q$ has the Gamma law with shape $q$ and rate $1$ and each $\omega_j$ is exponential with mean $1$. Conditional on $\Gamma_q$, the inequalities below require $\omega_j\ge\Gamma_q e^{q_j(x)}$ for every $j$. Their conditional probability is $\exp(-\Gamma_q\sum_j e^{q_j(x)})$, so the Gamma Laplace transform gives
\begin{equation}
 F(x)^q = \Pp\bigl\{u_j^\top x \le a_j + h\log(\omega_j/\Gamma_q),\; j \le m\bigr\}.
 \label{h3:eq:mixture}
\end{equation}
Let $P_q$ denote the polyhedron with the random thresholds in \eqref{h3:eq:mixture}. Conditional on $V$ and the mixing variables, $U_*\in P_q$ means $G\in(P_q-V)/\sigma$. Moving $a_j$ by $t$ moves the corresponding supporting plane in Gaussian coordinates by $t/\sigma$. Thus one threshold derivative of the weighted Gaussian integral gives the facet integral divided by $\sigma$. For linearly independent normals $u_j,u_k$, two threshold derivatives give the ridge integral divided by $\sigma^2\sin\vartheta_{jk}$, since the area Jacobian of their two normal coordinates is $\sin\vartheta_{jk}$. More precisely, the difference quotients average the corresponding slice integrals over the displaced thresholds. They converge almost surely because, given $\Gamma_q$ and $V$, the thresholds have a joint density. For each fixed pair of linearly independent normals and fixed rank, the Gaussian slice integrals of the absolute polynomially bounded weights below are bounded uniformly in the thresholds. Dominated convergence therefore permits averaging the derivatives over the mixing variables.

Write $H_2(g) := \norm{g}^2 - r$ and define the \emph{cubic Hermite matrix in direction $u$} by
\begin{equation}
 \mathcal{H}_{3,u}(g) := (u^\top g)(gg^\top - I_r) - ug^\top - gu^\top.
 \label{h3:eq:H3}
\end{equation}
The next two propositions allow an arbitrary number of additional face factors in $W_\alpha$, which is needed when we expand translated weights in Theorem~\ref{h3:thm:fourth}.

\begin{proposition}[Single-face cubic matrix estimate]\label{h3:prop:cubic}
For every integer $k \ge 1$,
\begin{equation}
 \E_V \sum_{\alpha \in [m]^k}
 \left\|\E_G\bigl[\mathcal{H}_{3,u_{\alpha_1}}(G) W_\alpha(U_*)\bigr]\right\|_*
 \le C^{k+1} h L^2.
 \label{h3:eq:cubic-matrix}
\end{equation}
No correlation gap is required for this estimate.
\end{proposition}

\begin{proof}
We condition on $V$ and first reduce the quadratic matrix $GG^\top-I_r$ to a mean and a signed trace. For a nonnegative log-concave weight $w$ with Gaussian mass $p_w:=\E_G w(G)>0$, let $\mu_w$ and $K_w$ denote the mean and covariance under the density $w(g)\varphi_r(g)/p_w$. Pr\'ekopa's theorem makes $z\mapsto\int w(g)\varphi_r(g-z)\dd g$ log-concave. Completing the square writes its logarithm as $-\norm{z}^2/2+\log\E_G[w(G)e^{z^\top G}]$, whose Hessian at zero is $K_w-I_r$. The weights used below grow at most linearly, so Gaussian integrability permits both differentiations. Thus $I_r-K_w$ is positive semidefinite. The matrix $\E_G[(GG^\top-I_r)w(G)]$ is the difference of the positive semidefinite matrices $p_w\mu_w\mu_w^\top$ and $p_w(I_r-K_w)$. Bounding its nuclear norm by the sum of their traces gives
\begin{equation}
 \left\|\E[(GG^\top - I_r)w(G)]\right\|_*
 \le 2 p_w \norm{\mu_w}^2 - \E[H_2(G)w(G)].
 \label{h3:eq:matrix-reduction}
\end{equation}

For a tuple $\alpha$ with first index $j$, write $(u_j^\top g)W_\alpha(V+\sigma g)$ as the difference of the weights
\[
 w_{\alpha,+}(g) := (u_j^\top g)_+ W_\alpha(V + \sigma g),\qquad
 w_{\alpha,-}(g) := (-u_j^\top g)_+ W_\alpha(V + \sigma g).
\]
Each is log-concave, since $\log W_\alpha=\sum_b q_{\alpha_b}+(k+1)\log F$ is concave and a positive part of a linear form is log-concave on its halfspace. Applying \eqref{h3:eq:matrix-reduction} to both weights and adding the bounds leaves the signed trace $-\E_G[H_2(G)|u_j^\top G|W_\alpha(U_*)]$.

To control the mean terms, hold $V$ fixed, define $b_j(g) := e^{q_j(V+\sigma g)}/(1 + e^{q_j(V+\sigma g)})^2$, and use $(\pm u_j^\top g)_+ b_j(g)$ as reference weights dominating $w_{\alpha,\pm}$. For any reference weight $b$ depending only on a Gaussian projection $\Pi G$ with $0 \le w \le b$ and finite Gaussian integral, independence of the orthogonal Gaussian component and Jensen's inequality yield
\begin{equation}
 p_w \norm{\mu_w}^2
 \le \E[w(G)\norm{\Pi G}^2] + 2 p_w \log(p_b / p_w).
 \label{h3:eq:relative-mean}
\end{equation}
To verify \eqref{h3:eq:relative-mean}, take $v$ orthogonal to the range of $\Pi$ so that $p_w e^{v^\top \mu_w} \le \E[w(G) e^{v^\top G}] \le \E[b(G) e^{v^\top G}] = p_b e^{\norm{v}^2/2}$, choose $v$ to be the orthogonal component of $\mu_w$, and bound the component in the range of $\Pi$ by Cauchy--Schwarz.

To estimate the masses in \eqref{h3:eq:relative-mean}, increase all thresholds by $h$ and denote the resulting weight by $F_+$. The logistic formula gives $F_+-F\ge(1-e^{-1})F\theta$. By \eqref{h3:eq:mixture} with $q=1$, the expected difference at $V+z$ is an average of probabilities of layers of width $h$ for $V$. The concentration bound \eqref{eq:general-base-ac} and $h\ge\delta$ therefore give $\sup_z\E_V[F(V+z)\theta(V+z)]\le Ch\sqrt L$. The same bound holds for the one-face logistic weight $b_j$ at fixed $g$, by sending all other thresholds to infinity.

Write $D:=\max_j|u_j^\top G|$. Summing over the signs and tuples, and using $\sum_j\pi_j=\theta$, bounds the total weight by $DF\theta$ and the total weight times $\norm{\Pi G}^2$ by $D^3F\theta$, where $\Pi$ projects onto $u_j$ for each tuple. Conditional on $G$ the preceding boundary estimate applies with $z=\sigma G$. Since $D\le R(G)$, \eqref{h3:eq:R-moments} gives an averaged total mass $M\le ChL$ and a projection term at most $ChL^2$. The averaged reference mass $B$ is at most $Cm^kh\sqrt L$, by the one-face bound and $\E|u_j^\top G|\le1$. The log-sum inequality over the tuples, signs and law of $V$ bounds the summed logarithmic terms by $M\log(B/M)$. For $M\le A:=ChL$, this is at most $A\{1+\log_+(B/A)\}$, using $M\log(A/M)\le A/e$. Since $\log m\le L$, we obtain
\begin{equation}
 \E_V \sum_{\alpha,\pm} p_{\alpha,\pm}\norm{\mu_{\alpha,\pm}}^2 \le C(k+1)h L^2.
 \label{h3:eq:cubic-means}
\end{equation}

For the trace, summing the last $k-1$ indices gives the factor $\theta^{k-1}$. Since $F\pi_j\theta^{k-1}=-(h/k)\partial_{a_j}\theta^k$, expand $\theta^k=(1-F)^k$ and differentiate each power $F^q$ using \eqref{h3:eq:mixture}. On the $j$th facet of $(P_q-V)/\sigma$, the factor $|u_j^\top g|$ is the absolute value of its supporting threshold, precisely the weight in \eqref{h3:eq:Jf}. Summing the facet integrals before taking absolute values therefore gives $J_{\mathrm f}((P_q-V)/\sigma)/\sigma$ for each $q\ge1$. The sum of the absolute binomial coefficients is at most $2^k$. Lemma~\ref{h3:lem:surfaces}, applied conditionally on $P_q$, and $\delta\sqrt L\le\sigma$ now give
\begin{equation}
 \left|\E H_2(G) \sum_j |u_j^\top G| F(U_*)\pi_j(U_*)\theta(U_*)^{k-1}\right|
 \le C 2^k h L^2.
 \label{h3:eq:cubic-trace}
\end{equation}
Finally, the two rank-one terms $-u_jG^\top-Gu_j^\top$ in \eqref{h3:eq:H3} contribute at most $2\norm{\E_G[G W_\alpha(U_*)]}=2p_\alpha\norm{\mu_\alpha}$ per tuple, where $p_\alpha$ and $\mu_\alpha$ correspond to $W_\alpha(V+\sigma g)$. For these weights $\sum_\alpha W_\alpha=F\theta^k\le F\theta$. The preceding mass and projection calculations now use $1$ and $D^2$ in place of $D$ and $D^3$. With reference weight $b_j$, \eqref{h3:eq:relative-mean} and the same log-sum bound give $\E_V\sum_\alpha p_\alpha\le Ch\sqrt L$ and $\E_V\sum_\alpha p_\alpha\norm{\mu_\alpha}^2\le C(k+1)hL^{3/2}$. Cauchy--Schwarz then bounds the total rank-one contribution by $C\sqrt{k+1}\,hL$. Combining this with \eqref{h3:eq:cubic-means} and \eqref{h3:eq:cubic-trace} proves \eqref{h3:eq:cubic-matrix}.
\end{proof}

For the two-face term, we retain the angle weight $\lambda_{\alpha_1\alpha_2}$ until after applying \eqref{h3:eq:matrix-reduction}, so that the trace becomes $J_{\mathrm e}$ and its codimension-$3$ boundary terms are controlled together by \eqref{h3:eq:spherical-balance}.

\begin{proposition}[Angle-weighted two-face matrix estimate]\label{h3:prop:pair}
For every integer $K \ge 2$,
\begin{equation}
 \E_V \sum_{\substack{\alpha \in [m]^K \\ (\alpha_1,\alpha_2) \in \cD}}
 \lambda_{\alpha_1\alpha_2}
 \left\|\E_G[(GG^\top - I_r)W_\alpha(U_*)]\right\|_*
 \le C^{K+1} \frac{h^2 L^2}{\sigma}.
 \label{h3:eq:weighted-pair-matrix}
\end{equation}
In particular, under the correlation gap $c > 0$, removing the weights $\lambda_{\alpha_1\alpha_2}$ multiplies the bound by at most $1/d_c$, giving $C^{K+1} h^2 L^2 / (d_c \sigma)$.
\end{proposition}

\begin{proof}
We sum over tuples $\alpha$ whose first two indices $(j,k):=(\alpha_1,\alpha_2)$ belong to $\cD$. If $\cD$ is empty the bound is immediate. Otherwise, condition on $V$ and apply \eqref{h3:eq:matrix-reduction} to the log-concave weight $W_\alpha(V+\sigma g)$. This leaves a squared mean and a signed trace. To bound the mean by \eqref{h3:eq:relative-mean}, let $\Pi_{jk}$ project orthogonally onto $\operatorname{span}(u_j,u_k)$. With $s:=q_j(V+\sigma g)$ and $t:=q_k(V+\sigma g)$, take the reference weight
\[
 b_{jk}(g):=\frac{e^{s+t}}{(1+e^s+e^t)^3}\ge W_{jk}(V+\sigma g)\ge W_\alpha(V+\sigma g).
\]
For fixed $V$ this weight depends only on $\Pi_{jk}g$. The first inequality drops the other exponentials from the denominator, and the second uses $\pi_i\le1$ for the remaining factors.

To estimate the reference mass, first consider the density of $u_j^\top U_*$. Sending the other thresholds to infinity in \eqref{eq:general-base-ac} bounds the probability that $u_j^\top V$ lies in any interval of length $\sigma$ by $C(\sigma+\delta)\sqrt L$. Partitioning the line into intervals of this length starting at the density evaluation point in either direction, the sum of the suprema of the $N(0,\sigma^2)$ convolution kernel is at most $C/\sigma$ by Gaussian decay. Thus the density is bounded by $C\sqrt L$, since $\delta\le\sigma$. Given $V$ and $u_j^\top G$, the remaining Gaussian component in $u_k^\top U_*$ has standard deviation $\sigma\sin\vartheta_{jk}$. Its conditional density is at most $C/(\sigma\sin\vartheta_{jk})$. This bound persists on conditioning only on $u_j^\top U_*$, so the joint density is bounded by $C\sqrt L/(\sigma\sin\vartheta_{jk})$. The change from the two face coordinates to $s,t$ gives the integral
\[
 h^2\int_{\R^2}\frac{e^{s+t}\dd s\dd t}{(1+e^s+e^t)^3}
 =h^2\int_0^\infty\!\int_0^\infty\frac{\dd x\dd y}{(1+x+y)^3}=h^2/2.
\]
Multiplication by $\lambda_{jk}=\vartheta_{jk}\sin\vartheta_{jk}$ cancels the reciprocal sine, and $\vartheta_{jk}\le\pi$. Summing over at most $m^K$ tuples bounds the total reference mass $B:=\E_V\sum_\alpha\lambda_{jk}p_{b_{jk}}$ by $Cm^Kh^2\sqrt L/\sigma$.

We next bound the mass and projected second moment of the actual weights. For $(j,k)\in\cD$, the identity $W_{jk}=(h^2/2)\partial_{a_j}\partial_{a_k}F$ converts each expectation into a ridge integral for $(P_1-V)/\sigma$ by \eqref{h3:eq:mixture}. On the ridge shared by facets $j,k$, the projection $\Pi_{jk}g$ equals its fixed normal component $z_E$. The coarea factor $1/(\sigma^2\sin\vartheta_{jk})$ leaves $\vartheta_E/\sigma^2$ after angle weighting, and the two orderings of its facets count each ridge twice. Applying \eqref{h3:eq:positive-edge} conditionally on $P_1$ therefore gives
\begin{align}
 \E \sum_{(j,k) \in \cD} \lambda_{jk} W_{jk}(U_*) &\le C h^2 L / \sigma, \label{h3:eq:pair-mass}\\
 \E \sum_{(j,k) \in \cD} \lambda_{jk} W_{jk}(U_*)\norm{\Pi_{jk} G}^2 &\le C h^2 L^2 / \sigma. \label{h3:eq:pair-projection}
\end{align}
Summing the last $K-2$ indices multiplies $W_{jk}$ by $\theta^{K-2}\le1$, so the same bounds hold for the sums over tuples. In particular $M:=\E_V\sum_\alpha\lambda_{jk}p_\alpha\le A:=Ch^2L/\sigma$. The log-sum inequality over tuples and the law of $V$ bounds the logarithmic term $\E_V\sum_\alpha\lambda_{jk}p_\alpha\log(p_{b_{jk}}/p_\alpha)$ by $M\log(B/M)$. Since $B\le m^K A$ for a suitable choice of $C$ and $M\log(A/M)\le A/e$, this is at most $A(K\log m+1)$. Substituting in \eqref{h3:eq:relative-mean} and using \eqref{h3:eq:pair-projection} gives
\begin{equation}
 \E_V \sum_{\alpha:\,(\alpha_1,\alpha_2) \in \cD}
 \lambda_{\alpha_1\alpha_2} p_\alpha \norm{\mu_\alpha}^2
 \le C(K+1) h^2 L^2 / \sigma.
 \label{h3:eq:pair-means}
\end{equation}

For the signed trace, expand $\theta^{K-2}=(1-F)^{K-2}$ after summing the last $K-2$ indices. Since $j\ne k$, threshold differentiation gives
\[
 F^{q+1}\pi_j\pi_k
 =\frac{h^2}{(q+1)(q+2)}\,\partial_{a_j}\partial_{a_k}F^{q+1}.
\]
With $H_2(g)$ in the ridge integral, the same coarea factor and the two orderings give precisely the surface sum in \eqref{h3:eq:Je}. Thus
\[
 \E\sum_\alpha\lambda_{jk}H_2(G)W_\alpha(U_*)
 =\frac{2h^2}{\sigma^2}\sum_{q=0}^{K-2}
 \frac{(-1)^q\binom{K-2}{q}}{(q+1)(q+2)}
 \,\E J_{\mathrm e}\bigl((P_{q+1}-V)/\sigma\bigr).
\]
Conditionally on each $P_{q+1}$, Lemma~\ref{h3:lem:surfaces} bounds the expected absolute ridge sum by $C\sigma L^2$ because $\delta\sqrt L\le\sigma$. The absolute binomial coefficients sum to $2^{K-2}$, giving a trace bound of $C2^Kh^2L^2/\sigma$. Combining this with \eqref{h3:eq:pair-means} in \eqref{h3:eq:matrix-reduction} proves \eqref{h3:eq:weighted-pair-matrix}. Under the correlation gap, \eqref{h3:eq:gap} gives $\lambda_{jk}\ge d_c$ for every pair in the sum, which proves the unweighted bound.
\end{proof}

\subsection{Fourth derivatives along the regularized path}

We first record a Gaussian integration by parts identity used here and in Appendix~\ref{ap:moment}. Let $q\ge2$ be an integer and let $f\in C^q(\R^r)$ have derivatives of at most polynomial growth through order $q$. For fixed $x,y_1,\ldots,y_{q-2}\in\R^r$, $\sigma>0$ and $G\sim N(0,I_r)$, we have
\begin{equation}\label{h3:eq:gaussian-ibp}
\begin{aligned}
 &\E_G D^q f(x+\sigma G)[\cdot,\cdot,y_1,\ldots,y_{q-2}]\\
 &\qquad=\frac{1}{\sigma^2}\E_G\!\left[(GG^\top-I_r)
 D^{q-2}f(x+\sigma G)[y_1,\ldots,y_{q-2}]\right].
\end{aligned}
\end{equation}
The dots denote the two free arguments of a bilinear form, which we identify with its matrix in the standard basis. For $q=2$, we use $D^0f=f$. To see the identity, set $\psi(g):=D^{q-2}f(x+\sigma g)[y_1,\ldots,y_{q-2}]$. Two Gaussian integrations by parts in $G$ give $\E_G D^2\psi(G)=\E_G[(GG^\top-I_r)\psi(G)]$ entrywise. The chain rule gives $D^2\psi(g)=\sigma^2D^q f(x+\sigma g)[\cdot,\cdot,y_1,\ldots,y_{q-2}]$, proving the identity.

For $q=4$ and $f=F$, the right-hand side involves the Hessian of $F$. To bring its two terms into the forms covered by Propositions~\ref{h3:prop:cubic} and~\ref{h3:prop:pair}, write $z_j := u_j^\top z$, $w_j := u_j^\top w$, and $\rho_{jk} := u_j^\top u_k$. Differentiating $DF(x)[w]=-h^{-1}\sum_j w_jW_j(x)$ gives $h^2D^2F(x)[z,w]=-\sum_j z_jw_jW_j(x)+2\sum_{j,k}z_jw_kW_{jk}(x)$. Since $D_{u_j} W_j=h^{-1}W_j(1-2\sum_k\rho_{jk}\pi_k)$, we may rewrite this identity as
\begin{equation}
 D^2 F(x)[z,w]
 = -\frac{1}{h}\sum_j z_j w_j D_{u_j} W_j(x)
 + \frac{2}{h^2}\sum_{j \ne k} W_{jk}(x) z_j (w_k - \rho_{jk} w_j).
 \label{h3:eq:hessian}
\end{equation}
The first term permits a third integration by parts. In the second, $w_k-\rho_{jk}w_j=0$ whenever $u_k=\pm u_j$, so only the pairs in $\cD$ enter the two-face matrix estimate. We now apply this decomposition when each summand has its own shift $v_i$.

\begin{theorem}[Fourth derivatives at translated concentrated bases]\label{h3:thm:fourth}
Assume $c>0$ and $\delta\sqrt L\le\sigma\le 1$. Let $\mathcal{H}$ be a sigma-field, let $V$ be an $\mathcal{H}$-measurable concentrated base satisfying \eqref{eq:general-base-ac}, and let $G \sim N(0, I_r)$ be independent of $\mathcal{H}$. Suppose that arrays $(Z_i, z_i, w_i, v_i)_i$ are independent of $G$ conditional on $\mathcal{H}$ and satisfy
\[
 \sum_i \E[Z_i Z_i^\top \mid \mathcal{H}] \preceq I_r,\qquad
 \norm{z_i}_U, \norm{w_i}_U \le \delta,\qquad
 \norm{v_i}_U \le b\delta.
\]
Then there exist constants $A_b, C_b > 0$, depending only on $b$ and $C_0$ (and not on the rank $r$), such that $h \ge A_b \delta$ implies
\begin{equation}
 \left|\sum_i \E D^4 F(V + \sigma G + v_i)[Z_i, Z_i, z_i, w_i]\right|
 \le \frac{C_b}{d_c}\frac{\delta^2 L^2}{\sigma^3}.
 \label{h3:eq:fourth-bound}
\end{equation}
\end{theorem}

\begin{proof}
Condition on $\mathcal H$ and the entire array. The directions and shifts are then fixed, and $G$ remains standard Gaussian. Write $\E_G$ for this Gaussian expectation. We apply \eqref{h3:eq:gaussian-ibp} with $q=4$, $f=F$, $x=V+v_i$ and $(y_1,y_2)=(z_i,w_i)$. Evaluating both sides at $(Z_i,Z_i)$ gives
\[
 \E_G D^4F(U_*+v_i)[Z_i,Z_i,z_i,w_i]
 =\sigma^{-2}\E_G\!\left[
     \tr\{(GG^\top-I_r)Z_iZ_i^\top\}D^2F(U_*+v_i)[z_i,w_i]\right].
\]
For the first term of \eqref{h3:eq:hessian}, integration by parts in $G$ along the direction $u_j$ gives
\[
 \E_G[(GG^\top-I_r)D_{u_j}W_j(U_*+v_i)]
 =\sigma^{-1}\E_G[\mathcal H_{3,u_j}(G)W_j(U_*+v_i)].
\]
Both Gaussian matrices still multiply a weight evaluated at the summand-dependent shift. To sum over $i$ at the common point $U_*$, define $d_j(v):=e^{u_j^\top v/h}-1$ and $\eta_b:=e^{b\delta/h}-1$. For $K=1,2$ and $\alpha\in[m]^K$, the change in the logistic denominator is a factor $1+\sum_j\pi_j(x)d_j(v)$. Its inverse power gives the expansion
\begin{align*}
 W_\alpha(x+v)
 &=\sum_{\ell\ge0}(-1)^\ell\binom{K+\ell}{\ell}
   \sum_{\beta\in[m]^\ell}W_{\alpha,\beta}(x)\,D_{\alpha,\beta}(v),\\
 D_{\alpha,\beta}(v)&:=
 e^{\sum_{a=1}^K u_{\alpha_a}^\top v/h}\prod_{a=1}^\ell d_{\beta_a}(v).
\end{align*}
Since $\sum_j\pi_j(x)\le1$, the series converges absolutely for $\eta_b<1$ and $\|v\|_U\le b\delta$. In this range $|D_{\alpha,\beta}(v)|\le e^{Kb\delta/h}\eta_b^\ell$.

Set $z_{i,j}:=u_j^\top z_i$ and $w_{i,j}:=u_j^\top w_i$. Write $a_{i,(j)}:=z_{i,j}w_{i,j}$ and $a_{i,(j,k)}:=z_{i,j}(w_{i,k}-\rho_{jk}w_{i,j})$ for the scalar coefficients in the Hessian. The unshifted weights depend only on $V,G$, so conditional independence allows us to average the array given $\mathcal H$ while holding $G$ fixed. The coefficient matrix for the tuple $(\alpha,\beta)$ is then
\[
 M_{\alpha,\beta}:=\sum_i\E[
 Z_iZ_i^\top a_{i,\alpha}D_{\alpha,\beta}(v_i)\mid\mathcal H].
\]
For a unit vector $e$, the absolute value of $e^\top M_{\alpha,\beta}e$ is at most
\[
 e^{Kb\delta/h}\eta_b^\ell\sum_i
    \E[(e^\top Z_i)^2 |a_{i,\alpha}|\mid\mathcal H]
 \le 2\delta^2e^{Kb\delta/h}\eta_b^\ell,
\]
by the face bounds and the conditional covariance assumption. This bounds $\|M_{\alpha,\beta}\|_{\op}$ before we average over $V$.

The trace of each contraction is bounded by this operator norm times the nuclear norm of the corresponding Gaussian matrix average. We can therefore use the unconditional concentration of $V$ in Propositions~\ref{h3:prop:cubic} and~\ref{h3:prop:pair}. At level $\ell$ their constants grow at most as $C^{K+\ell+1}$. Choose $A_b$ so that $C\eta_b\le1/2$. Then $\sum_{\ell\ge0}\binom{K+\ell}{\ell}(C\eta_b)^\ell=(1-C\eta_b)^{-K-1}$ is bounded for $K=1,2$. The single-face term contributes at most $C_b\delta^2(h\sigma^3)^{-1}h L^2$, and the two-face term at most $C_b\delta^2(h^2\sigma^2)^{-1}h^2L^2/(d_c\sigma)$. Since $d_c\le1$, their sum proves \eqref{h3:eq:fourth-bound}. The bounded weight series, Gaussian moments through degree three, and $\sum_i\E\|Z_i\|^2\le r$ justify the interchanges at each finite rank.
\end{proof}

Along the calibrated path of Section~\ref{sec:relative-proof}, we can estimate the face coefficients in $M_{\alpha,\beta}$ using the relative fourth moments. Fix $0<t<1$ and use the Gaussian split of \cite{CCKK26unr} to write the numerator $Y_t:=\sqrt{1+\eps}\,U_t$ as
\[
 Y_t=V+\sigma_tG_1,\qquad
 V:=(1+t)\sum_i B_{i,t}\zeta_i^0+\sigma_tG_0,\qquad
 \sigma_t^2:=(t+\eps)/2,
\]
where $G_0,G_1$ are independent standard Gaussian vectors independent of the summands and masks. The test function on the numerator is $F_{\widetilde a,\widetilde h}$, with $(\widetilde a,\widetilde h):=\sqrt{1+\eps}\,(a,h)$. The base $V$ satisfies the unconditional layer bound \eqref{eq:ac} in Appendix~\ref{ap:moment}, with coefficient $C g_\Sigma$. Since $\eps=Lh^2<1/4$ and $h\ge A\delta$ for sufficiently large $A$, we have $\delta\sqrt L\le\sigma_t\le1$ and $\widetilde h\ge A_4\delta$.

Let $\mathcal H$ be generated by the original summands, masks, and $G_0$. Take mutually independent copies $\zeta_i,\widetilde\zeta_i$ of $\zeta_i^0=U^\dagger\xi_i$, independent also of $\mathcal H,G_1$. At segment parameter $s\in[0,1]$, the shift is $v_i:=(1+t)(s\zeta_i-B_{i,t}\zeta_i^0)$, with $\|v_i\|_U\le4\delta$. In the three terms of \eqref{eq:patterns}, the triple $(Z_i,z_i,w_i)$ of repeated direction and remaining directions takes the respective values
\[
 (\zeta_i,\zeta_i,\zeta_i),\qquad
 (\widetilde\zeta_i,\zeta_i,\zeta_i),\qquad
 (\widetilde\zeta_i,\widetilde\zeta_i,\zeta_i).
\] In each case $\sum_i\E[Z_iZ_i^\top\mid\mathcal H]=I_r$. The shift may share a copy with a derivative direction. We therefore apply the deterministic bound on $|D_{\alpha,\beta}(v_i)|$, with $b=4$ and width $\widetilde h$, before taking the conditional expectation.

For either remaining direction $S_i\in\{z_i,w_i\}$ and any signed face $u_j=\pm U^\top e_q$, conditioning on $\mathcal H$ preserves the copy laws. Since $u_j^\top\zeta_i^0=\pm\xi_{iq}$, the relevant squared face moment is
\[
 \sum_i\E[Z_iZ_i^\top (u_j^\top S_i)^2\mid\mathcal H]
 =
 \begin{cases}
 U^\dagger Q_q (U^\dagger)^\top, & \text{if $S_i$ uses the repeated copy},\\
 U^\dagger\widetilde Q_q (U^\dagger)^\top, & \text{if $S_i$ uses the independent copy}.
 \end{cases}
\]
In the second case independence factors the squared face coordinate from $Z_iZ_i^\top$. Both matrices are bounded above by $s_4 I_r$ by \eqref{eq:relative-moments} and $U^\dagger\Sigma(U^\dagger)^\top=I_r$. Thus $2|xy|\le x^2+y^2$ gives, for any two face indices $j,k$ and unit $e$,
\[
 \sum_i\E[(e^\top Z_i)^2|z_{i,j}w_{i,k}|\mid\mathcal H]\le s_4.
\]
This covers the third copy pattern, where the two squares use different moment matrices. Taking $k=j$ bounds the single-face coefficient. The triangle inequality bounds the two-face coefficient by $(1+|\rho_{jk}|)s_4\le2s_4$. Hence the quadratic-form estimate for $M_{\alpha,\beta}$ above holds along the path with $2s_4$ in place of $2\delta^2$.

For the base satisfying \eqref{eq:ac}, the Gaussian matrix estimates (H.24) and (H.27) in \cite[Appendix~H]{CCKK26supp} give $C^{K+\ell+1}\widetilde h g_\Sigma L^{3/2}$ for the single-face term and $C^{K+\ell+1}\widetilde h^2 g_\Sigma L^{3/2}/(d_c\sigma_t)$ for the two-face term. The latter uses $\lambda_{jk}\ge d_c$ on $\cD$. Multiplication by $(\widetilde h\sigma_t^3)^{-1}$ and $(\widetilde h^2\sigma_t^2)^{-1}$, respectively, and summation of the same binomial series bound each copy pattern by $C s_4g_\Sigma L^{3/2}/(d_c\sigma_t^3)$. The three scalar kernels in \cite[Appendix~H, (H.34)]{CCKK26supp} are common to all $i$ and have uniformly bounded absolute integrals over $s$. Substituting $\sigma_t^2=(t+\eps)/2$ gives the second bound in \eqref{eq:gap-pointwise}. Proposition~1 of \cite{CCKK26unr} gives the first bound with $s_4$.

\section{Coordinate-moment bounds and sharpness}\label{ap:moment}

We establish Theorem~\ref{th:main} in two stages. First, in Subsections~\ref{sec:moment-interpolation}--\ref{sec:direct-estimates}, we derive fixed-gap derivative bounds for $c \ge c_0 > 0$. Then, in Subsection~\ref{sec:constants}, we obtain bounds uniform over $c \in (0,1]$ with explicit dependence on $c$ and optimize the smoothing bandwidth $h$. Subsection~\ref{sec:linear-fourth} proves Theorem~\ref{th:local} using a scale that varies along the path. Subsections~\ref{sec:sharp-signs} and~\ref{sec:partial-lower} give the matching lower bounds under exact and partial cancellation.

By the width-gap floor \eqref{eq:width-gap-product}, we may assume $\delta L \le g_\Sigma$. Write $w_\Sigma := g_\Sigma / \sqrt{L}$ to separate the boundary-concentration gain from the powers of $L$ produced by Gaussian projections. Use the support coordinates of Section~\ref{sec:relative-proof}. For $\Sigma=UU^\top$ with $U\in\R^{p\times r}$ of full column rank, the vectors $\zeta_i^0:=U^\dagger\xi_i$ satisfy $U\zeta_i^0=\xi_i$ and $\sum_i\E[\zeta_i^0(\zeta_i^0)^\top]=I_r$. The $m=2p$ unit face normals are the rows $u_j$ of $U$ and their negatives $u_{p+j}=-u_j$. In particular, $u_j^\top\zeta_i^0=\xi_{ij}$ for $j\le p$, so all signed face coordinates are bounded by $\delta$ in absolute value. With $\mathsf{U}v:=(u_j^\top v)_{j\le m}$ and $z_j:=u_j^\top z$, the upper and lower rectangle constraints on $Ux$ become $x\in P(a):=\{x:\mathsf{U}x\le a\}$. For an ordered list $J=(j_1,\ldots,j_q)$ of indices in $[m]$, let $\mathsf{U}_J$ denote the submatrix of $\mathsf{U}$ formed by the rows indexed by $j_1,\ldots,j_q$ in that order. Recall from Appendix~\ref{app:h3} that $\cD$ denotes the set of ordered pairs $(j,k)\in[m]^2$ for which $u_j$ and $u_k$ are linearly independent. This excludes pairs corresponding to opposite signs of the same coordinate. Define
\begin{equation}\label{eq:scale}
 b := \sqrt{\gamma_4},\qquad d := \delta + b\sqrt{L}.
\end{equation}
In Subsections~\ref{sec:moment-interpolation}--\ref{sec:direct-estimates}, constants in $\lesssim$ are uniform in $n,p,r$ and may depend on $c_0$ unless otherwise specified. In particular, Lemmas~\ref{lem:trace}, \ref{lem:logistic-energy} and~\ref{lem:fourth-surface} give bounds uniform over $0<c\le1$ under the common surface integral bound~\eqref{eq:surface-assumption}.

\subsection{The interpolation to be estimated}\label{sec:moment-interpolation}

For thresholds $a$ and bandwidth $h>0$, the logistic approximation to the indicator of $P(a)$ and its face weights are
\[
 F(x) := \left(1 + \sum_{j=1}^m e^{(u_j^\top x - a_j)/h}\right)^{-1},
 \quad \pi_j(x) := e^{(u_j^\top x - a_j)/h} F(x),
 \quad W_j := F\pi_j,
 \quad W_{jk} := F\pi_j \pi_k.
\]
The interior category has weight $\pi_0 = F$ and normal $u_0 = 0$. Section~\ref{sec:relative-proof} bounds the endpoint smoothing error by $C h g_\Sigma / c$ for $h \ge A\delta$.

Let $\eps:=Lh^2<1/4$ and $\gamma(t):=1+t$. At each $t$, take independent Bernoulli masks $B_{i,t}$ of mean $(1-t)/(1+t)^2$ and an independent $G\sim N(0,I_r)$, all independent of the summands. We work with the numerator of the calibrated path,
\[
 Y_t := \gamma(t)\sum_{i=1}^n B_{i,t}\zeta_i^0 + \sqrt{t + \eps}\,G,\qquad
 \sigma^2 := \sigma_t^2 = \frac{t + \eps}{2},\qquad 0 < t < 1,
\]
and test it against $f(x):=F(x/\sqrt{1+\eps})$, so $f(Y_t)=F(U_t)$ for the normalized path $U_t$. As in Appendix~\ref{app:h3}, we have
\[
 f(x)=F_{\widetilde a,\widetilde h}(x),\qquad
 (\widetilde a,\widetilde h):=\sqrt{1+\eps}\,(a,h).
\]
To simplify notation, in the derivative estimates through Subsection~\ref{sec:shifted-derivative}, we suppress the tildes and write $F$, $a$ and $h$ for $f$, $\widetilde a$ and $\widetilde h$, respectively. In the relation $\eps=Lh^2$, however, $h$ always denotes the original bandwidth.

Realize the Gaussian term as $\sigma(G_0+G_1)$ with independent standard Gaussian vectors, independent also of the summands and masks. Let $\mathcal H$ be generated by the original summands, masks, and $G_0$. Conditional on $\mathcal H$, the base $V:=\gamma(t)\sum_i B_{i,t}\zeta_i^0+\sigma G_0$ is fixed and $Y_t=V+\sigma G_1$ retains an independent Gaussian for integration by parts. For the unconditional law of $V$, the concentration estimate of \cite{CCKK26unr} applied in Section~\ref{sec:relative-proof} gives, uniformly in $a$ and $t$,
\begin{equation}\label{eq:ac}
 \Prb\{V \in P(a + s\mathbf{1}) \setminus P(a - s\mathbf{1})\}
 \le C(s + \delta) g_\Sigma,\qquad s > 0.
\end{equation}
Taking the original width $h\ge A\delta$ with $A\ge\sqrt{2}$ gives $\delta^2L\le\eps/2\le\sigma^2\le1$.

The interpolation identity of \cite{CCKK26unr} collects the signed tensor $K_3:=\sum_i\E[(\zeta_i^0)^{\otimes3}]$ at the common point $Y_t$. Its coefficient is $\tfrac16\frac{\mathrm d}{\mathrm dt}\{(1-t)\gamma(t)\}=-t/3$, giving
\begin{equation}\label{eq:der}
 \frac{\mathrm{d}}{\mathrm{d}t}\E f(Y_t)
 = -\frac{t}{3}\,\E D^3 f(Y_t) : K_3 + R_4(t).
\end{equation}
The colon denotes full contraction, the sum of the products of corresponding tensor entries over all three support-coordinate indices.

For the Taylor remainder, take copies $\zeta_i,\widetilde\zeta_i$ of $\zeta_i^0$, all mutually independent and independent of $\mathcal H,G_1$. At segment parameter $s\in[0,1]$, we remove the masked $i$th summand from $Y_t$ and insert $s\gamma(t)\zeta_i$. The resulting shift $v_i:=\gamma(t)(s\zeta_i-B_{i,t}\zeta_i^0)$ satisfies $\nr{\mathsf U v_i}_\infty\le\gamma(t)(s+1)\delta\le4\delta$. The remainder involves $D^4f(Y_t+v_i)$ evaluated on the three tuples
\begin{equation}\label{eq:patterns}
 (\zeta_i,\zeta_i,\zeta_i,\zeta_i),\qquad
 (\widetilde\zeta_i,\widetilde\zeta_i,\zeta_i,\zeta_i),\qquad
 (\widetilde\zeta_i,\widetilde\zeta_i,\widetilde\zeta_i,\zeta_i).
\end{equation}
For $k=1,2,3$, let $Q_{i,k}$ denote the $k$th tuple in \eqref{eq:patterns} and set $S_k(t,s):=\sum_i\E D^4f(Y_t+v_i)[Q_{i,k}]$. By Lemma~B.1 of Chernozhukov et al.~\cite[(B.8)--(B.9), p.~40]{CCKK26unr}, the remainder in \eqref{eq:der} is
\begin{equation}\label{eq:remainder-integral}
 R_4(t)=\int_0^1\bigl\{a_t(s)S_1(t,s)+b_t(s)S_2(t,s)+c_t(s)S_3(t,s)\bigr\}\dd s,
\end{equation}
with the following scalar kernels for $\gamma(t)=1+t$ (see \cite[pp.~43--44]{CCKK26unr})
\[
 a_t(s)=\frac{1+t}{6}(1-s)^2\bigl\{(3-t)s-2t\bigr\},\qquad
 b_t(s)=\frac{1-t}{2}(1-s),\qquad
 c_t(s)=\frac{t(1-t)}{3(1+t)}.
\]
Each kernel is common to all $i$ and bounded uniformly in $0<t<1$ and $s\in[0,1]$. We can therefore estimate each sum $S_k(t,s)$ at fixed $s$ before integrating.

For $0<t<1$, the interpolation identity \eqref{eq:der} and the remainder representation \eqref{eq:remainder-integral} with the tuples in \eqref{eq:patterns} remain valid at $\eps=0$. To see this, treat the initial Gaussian variance $\eps$ as a free parameter and let $\eps\downarrow0$ with the original bandwidth $h$ fixed. On each compact subinterval of $(0,1)$, the Gaussian scale $\sigma=\sqrt{(t+\eps)/2}$ is bounded away from zero uniformly in $\eps\ge0$. The Bernoulli probabilities are differentiable in $t$, and all derivatives of $F$ of fixed order are bounded. The finitely many mask configurations, bounded support coordinates for the given array and finite Gaussian moments therefore give an integrable majorant for passing to the limit on both sides of \eqref{eq:der} with $R_4(t)$ given by \eqref{eq:remainder-integral}.

With $\eps=Lh^2$, our fixed-gap targets are
\begin{equation}\label{eq:goal}
 \bigl|\E D^3 f(Y_t) : K_3\bigr| \lesssim \frac{w_\Sigma L}{\sigma^2}(b + \gamma_3\sqrt{L}),
 \qquad
 |R_4(t)| \lesssim \frac{w_\Sigma L d^2}{\sigma^3}.
\end{equation}
Evaluating the trilinear form $K_3$ on a triple of face normals gives the signed aggregate coordinate third moment $K_3[u_j,u_k,u_l]$. Thus $\gamma_3=0$ exactly when all these evaluations vanish. Since the face normals span $\R^r$, trilinearity makes this equivalent to $K_3=0$, in which case the cubic contraction vanishes at every $t$.

\subsection{Gaussian surfaces with separately displaced thresholds}

In the Gaussian coordinates $g$, the inequalities $V+\sigma g\in P(a)$ become $g\in P(\beta)$, where $\beta := (a - \mathsf{U} V)/\sigma$. Write $\ph$ for the standard Gaussian density on $\R^r$. Let $J=(j_1,\ldots,j_q)$ be an ordered list of indices such that the normals $u_{j_1},\ldots,u_{j_q}$ are linearly independent. For a threshold perturbation $e$, let $F_J(\beta + e)$ denote the face of $P(\beta + e)$ where all constraints in $J$ hold with equality. Throughout, $\dd S$ denotes Hausdorff measure of the appropriate dimension, which is $r-q$ on this face. Define $\rho(F) := \int_F \ph\dd S$, $\tau_L := L^{-1/2}$, and $R(g) := 1 + \max_I \|\Pi_I g\|$, where $\Pi_I$ projects onto a span of at most three face normals. Define the \emph{Gram--Schmidt lengths} of $u_{j_1},\ldots,u_{j_q}$, taken in this order, by
\[
 \nu_i:=\bigl\|\operatorname{Proj}_{H_{i-1}^{\perp}}u_{j_i}\bigr\|,
 \qquad i=1,\ldots,q,
\]
where $H_0:=\{0\}$ and $H_i:=\operatorname{span}\{u_{j_1},\ldots,u_{j_i}\}$ for $1\le i\le q$. The list $J$ is called \emph{$\eta$-regular} if $\nu_i\ge\eta$ for every $i=1,\ldots,q$. Every pair $(j,k)\in\cD$ is $\eta$-regular with $\eta = \sqrt{c_0(2-c_0)}$. Lemma~\ref{lem:trace} treats nearly coplanar triples separately. The separate suprema below allow us to translate each face by a different vector.

\begin{lemma}[Measurability of displaced surface integrals]\label{lem:surface-measurability}
Suppose the normals $u_{j_1},\ldots,u_{j_q}$ corresponding to $J=(j_1,\ldots,j_q)$ are linearly independent. Let $w:\R^r\to[0,\infty)$ be continuous and polynomially bounded, and let $\mathcal K\subset\R^m$ be nonempty and compact. Then the map
\[
 \beta\longmapsto\sup_{e\in\mathcal K}
 \int_{F_J(\beta+e)}w(x)\ph(x)\dd S(x)
\]
is upper semicontinuous and hence Borel measurable. The supremum is attained for every $\beta\in\R^m$.
\end{lemma}

\begin{proof}
Write $\beta_J=(\beta_{j_1},\ldots,\beta_{j_q})^\top$. Since $\mathsf{U}_J$ has full row rank, the equality plane and its minimum-norm point are given by
\[
 \{x:\mathsf{U}_Jx=\beta_J\}=z_J(\beta)+\ker \mathsf{U}_J,
 \qquad z_J(\beta):=\mathsf{U}_J^\top(\mathsf{U}_J\mathsf{U}_J^\top)^{-1}\beta_J.
\]
Writing $x=z_J(\beta)+v$, we obtain
\begin{align*}
 I_J(\beta)&:=\int_{F_J(\beta)}w(x)\ph(x)\dd S(x)\\
 &=\int_{\ker \mathsf{U}_J}w(z_J(\beta)+v)\ph(z_J(\beta)+v)
 \prod_{\ell\notin J}\ind\{u_\ell^\top(z_J(\beta)+v)\le\beta_\ell\}\dd S(v).
\end{align*}
For fixed $v\in\ker \mathsf{U}_J$, each indicator is upper semicontinuous in $\beta$ since $z_J(\beta)$ is linear and the inequality defines a closed set. The remaining factors are nonnegative and continuous. Since $w$ grows at most polynomially and $z_J(\beta)\perp v$, we have the integrable bound
\[
 w(z_J(\beta)+v)\ph(z_J(\beta)+v)
 \le C_w e^{-\|z_J(\beta)+v\|^2/4}
 \le C_w e^{-\|v\|^2/4}.
\]
The reverse Fatou lemma therefore implies that $I_J$ is upper semicontinuous.

By compactness of $\mathcal K$, the supremum of $I_J(\beta+e)$ over $e\in\mathcal K$ is attained. The maximum is upper semicontinuous in $\beta$ since, along a subsequence realizing the limsup of the maxima, we can extract a convergent subsequence of maximizers in $\mathcal K$ and apply upper semicontinuity of $I_J$.
\end{proof}

\begin{lemma}[Counting normals near a subspace]\label{lem:normal-packing}
Let $0<\theta<1$ and suppose that the unit normals $u_1,\ldots,u_m$ in $\R^r$ satisfy $\|u_j-u_k\|\ge16\theta$ for all distinct $j,k\in[m]$. For every $i$-dimensional linear subspace $E$ of $\R^r$ with $1\le i\le3$,
\[
 \#\{j\in[m]:\operatorname{dist}(u_j,E)\le\theta\}
 \le C\theta^{-(i-1)},
\]
where $C$ is an absolute constant. For $i=1$, there are at most two such indices.
\end{lemma}

\begin{proof}
For each $j$ with $\operatorname{dist}(u_j,E)\le\theta$, put $w_j:=\operatorname{Proj}_E u_j$. Since $\|u_j-w_j\|\le\theta<1$, we may define $\widehat u_j:=w_j/\|w_j\|$. By the reverse triangle inequality,
\[
 \|u_j-\widehat u_j\|
 \le\|u_j-w_j\|+\bigl|1-\|w_j\|\bigr|
 \le2\|u_j-w_j\|\le2\theta.
\]
For any two such indices $j\ne k$, the triangle inequality gives $\|\widehat u_j-\widehat u_k\|\ge16\theta-4\theta=12\theta$. If $i=1$, the unit sphere of $E$ consists of two points. For $i=2,3$, geodesic distance on the unit sphere of $E$ dominates Euclidean distance, so the bound follows from \cite[Lemma~5.3.2(i)]{DX13}.
\end{proof}

\begin{lemma}[Displaced surfaces]\label{lem:tubes}
Assume that $\sigma\ge\delta\sqrt L$. For $1 \le q \le \min\{3, r\}$, fixed $K, k \ge 0$, and $\eta > 0$,
\begin{equation}\label{eq:tubes}
 \E_V \sum_{J\ \eta\text{-regular},\,|J|=q}
 \sup_{\nr{e}_\infty \le K\tau_L}
 \int_{F_J(\beta+e)} R(g)^k \ph(g)\dd S(g)
 \lesssim_{\eta,K,k} w_\Sigma \sigma L^{(q+k)/2}.
\end{equation}
The bound also holds when $a$ is an independent random threshold vector, and the displacement $e$ may be chosen separately for each list $J$ after observing $V$.
\end{lemma}

\begin{proof}
The suprema in \eqref{eq:tubes} are measurable by Lemma~\ref{lem:surface-measurability} with $w=R^k$. Fix $V$ and $a$, and choose one displacement $e$ with $\|e\|_\infty\le K\tau_L$ for each list $J$. Apply Gram--Schmidt in the given order to obtain orthonormal vectors $n_1,\ldots,n_q$, and from each $x \in F_J(\beta + e)$ form the tube
\[
 y = x + \sum_{i=1}^q s_i n_i,\qquad T_i \tau_L \le s_i \le 2 T_i \tau_L,
\]
choosing $T_q,\ldots,T_1$ in reverse order so that $T_i$ is sufficiently large relative to $1 + K + \sum_{\ell > i} T_\ell$. The Jacobian is $1$ and the parameter volume is comparable to $\tau_L^q$. We bound the multiplicity of tubes containing any given point $y$.

Fix $y$ and a prefix of length $i-1$ occurring in a tube through $y$. Let $A$ have the prefix normals as rows, let $Q$ project onto their orthogonal complement, and write $\beta_{\rm pre}$ for their original thresholds. Project $x$ and $y$ onto $Az=\beta_{\rm pre}$ by the same affine map
\[
 p_A(z):=z+A^\top(AA^\top)^{-1}(\beta_{\rm pre}-Az),
 \qquad x':=p_A(x),\quad y':=p_A(y).
\]
For the empty prefix take $p_A$ to be the identity. Since $Q$ is the linear part of $p_A$, we have $y'-x'=\sum_{h=i}^q s_h n_h$. Also, $\|x'-x\|\le C_\eta K\tau_L$ since the prefix has at most two unit rows with Gram--Schmidt lengths at least $\eta$.

For every label $l$ with $\|Q u_l\|\ge\eta$, consider the score $(u_l^\top z-\beta_l)/\|Q u_l\|$. At $x'$ all scores are at most $C_{\eta,K}\tau_L$, and the score of $j_i$ is at least $-C_{\eta,K}\tau_L$ because its displaced constraint is active at $x$. The $i$th move increases the score of $j_i$ by $s_i$ and the score of $l$ by $s_i \langle n_i, Q u_l/\|Q u_l\|\rangle$, while later moves alter either score by at most $2\tau_L\sum_{\ell>i} T_\ell$. Choose a maximizing label $l_*$ at $y'$, breaking ties by label. The projection and scores use the original thresholds, so $l_*$ is common to all tubes through $y$ with this prefix. Comparing its score with that of $j_i$ gives
\[
 1 - \left\langle n_i, \frac{Q u_{l_*}}{\|Q u_{l_*}\|}\right\rangle
 \le \frac{C_{\eta,K} + 4\sum_{\ell>i} T_\ell}{T_i}.
\]
Twice the left-hand side is the squared distance between the two unit vectors. Set $\theta:=\sqrt{2c_0}/16$. Since $Qu_{j_i}=\|Qu_{j_i}\|n_i$, taking $T_i$ sufficiently large places $u_{j_i}$ within $\theta$ of the common $i$-dimensional span of the prefix normals and $u_{l_*}$. Distinct signed normals are separated by at least $\sqrt{2c_0}=16\theta$, so Lemma~\ref{lem:normal-packing} gives at most $C\theta^{-(i-1)}$ choices for $j_i$. Induction over the prefix bounds the total multiplicity.

Every tube point satisfies $u_{j_1}^\top y-\beta_{j_1}=e_{j_1}+s_1>0$, while $\|y-x\|\le C\tau_L$ gives $y\in P(\beta+C\tau_L\mathbf 1)$. The displacement lies in the span of the $q$ normals, so $R(x)\le R(y)+C\tau_L$ and $\ph(x)\le\ph(y)\exp(C\tau_L R(y))$. Integrating over the tubes, dividing by their parameter volume and using the multiplicity bound gives the same upper bound for every collection of displacements. Since there are finitely many lists and each displacement is chosen separately, we can take their individual suprema at fixed $(V,a)$. The resulting sum is at most
\[
 C L^{q/2} \E_G\!\left[(1 + R(G))^k e^{C R(G)/\sqrt{L}}
 \ind_{\{G \in P(\beta + C\tau_L\mathbf{1}) \setminus P(\beta)\}}\right],
\]
where $G$ is standard Gaussian and independent of $(V,a)$. To average over $V$, condition on $(G,a)$ and define $b_G:=a-\sigma\mathsf U G$. The event in the indicator becomes $V\in P(b_G+C\sigma\tau_L\mathbf1)\setminus P(b_G)$. Since $a$ is independent of $V$, \eqref{eq:ac} at these fixed thresholds bounds its conditional probability by $C(\sigma\tau_L+\delta)g_\Sigma\le C'\sigma w_\Sigma$, since $\delta\sqrt L\le\sigma$. A union bound for the $O((2p)^3)$ Gaussian projections of rank at most $3$ gives $\Prb\{R(G)>C\sqrt L+t\}\le C e^{-t^2/4}$ for $t\ge0$. Integrating this tail gives $\E[(1 + R(G))^k e^{C R(G)/\sqrt{L}}] \lesssim_{C,k} L^{k/2}$. Combining the two bounds proves \eqref{eq:tubes}.
\end{proof}

To bound weighted Gaussian surface integrals, we use the translations $g\mapsto g\pm v$, where $v$ may depend on the face. Completing the square shows that if $\|v\| \le C$, then for $k \in \{1,2\}$,
\begin{equation}\label{eq:gaussian-translation}
 |g^\top v|^k \ph(g) \le C_k\bigl\{\ph(g + v) + \ph(g - v)\bigr\}.
\end{equation}
The change of variables $x=g\pm v$ maps $F_J(\beta)$ onto $F_J(\beta\pm\mathsf U v)$ and changes $R$ by a bounded amount. By translation invariance of Hausdorff measure, $\dd S(x)=\dd S(g)$. Thus, if $\nr{\mathsf{U}v}_\infty\le C\tau_L$, Lemma~\ref{lem:tubes} applies even when $v$ varies from face to face.

\begin{lemma}[Gaussian surface mass under tangential translations]\label{lem:slab}
Let $F=F_J(\beta)$ be a face of dimension $r-|J|>0$, and let $H$ be a relative facet of $F$ with outward unit normal $n_H:=n_{F,H}$ in the affine hull of $F$. For $D>0$, set $\widetilde F:=F_J(\beta+e)$, where $e_j:=D\ind_{\{j\notin J\}}$. If $w\in\ker\mathsf{U}_J$ satisfies $\|w\|\le1$ and $\|\mathsf Uw\|_\infty\le D$, then
\[
 |n_H^\top w|\int_H(1+|g^\top w|)\ph(g)\dd S(g)
 \le C\rho(\widetilde F)
\]
for an absolute constant $C$.
\end{lemma}

\begin{proof}
The claim is immediate if $n_H^\top w=0$. Otherwise, consider the slab $\mathcal S_H:=\{g+sw:g\in H,\ |s|\le1\}$. Since $w$ is tangent to $F$ and $\|\mathsf Uw\|_\infty\le D$, we have $\mathcal S_H\subseteq\widetilde F$.

Fix $g_0\in H$. For $x=g+sw$ in the slab, $n_H^\top(x-g_0)=s\,n_H^\top w$ determines $s$ and hence $g=x-sw$. Thus the parametrization $(g,s)\mapsto g+sw$ is injective. Its Jacobian is $|n_H^\top w|$, the length of the component of $w$ orthogonal to $H$ within the affine hull of $F$. Pairing the densities at $g\pm sw$ and using $\|w\|\le1$ and $2\cosh u\ge 1+|u|$, we obtain
\[
 \int_{-1}^1\ph(g+sw)\dd s
 =2\ph(g)\int_0^1 e^{-s^2\|w\|^2/2}\cosh(sg^\top w)\dd s
 \ge C^{-1}(1+|g^\top w|)\ph(g).
\]
Multiplying by $|n_H^\top w|$ and integrating over $H$ gives the claim, since the change of variables $x=g+sw$ turns the left-hand side into $\int_{\mathcal S_H}\ph(x)\dd S(x)\le\rho(\widetilde F)$.
\end{proof}

\subsection{The quadratic Gaussian score on a face}\label{sec:quadratic-score}

We isolate the surface integral bound needed to estimate $R_4(t)$. 
Set $\eta:=\sqrt c/16$. Distinct signed normals are separated by at least $16\eta$. Fix $(j,k)\in\cD$ and put $\rho_{jk}:=u_j^\top u_k$. The second Gram--Schmidt length of $(u_j,u_k)$ is $s_{jk}:=\sqrt{1-\rho_{jk}^2}$, which satisfies $s_{jk}\ge\sqrt{c(2-c)}\ge16\eta$ by the correlation gap. Writing the Gram--Schmidt vectors as $v_a=c_{a1}u_j+c_{a2}u_k$ for $a=1,2$, we obtain
\begin{equation}\label{eq:gs-coefficients}
 v_1=u_j,\qquad v_2=v_{k\mid j}:=\frac{u_k-\rho_{jk}u_j}{s_{jk}},\qquad
 \max_{a=1,2} (|c_{a1}|+|c_{a2}|)
 =\frac{1+|\rho_{jk}|}{s_{jk}}\le\frac{2}{16\eta}.
\end{equation}

For $\Lambda\ge1$ and a fixed $0<a_0\le1$, put
\[
 d_\eta(\Lambda):=\delta+\eta^{-5}b\Lambda,\qquad
 D_\eta(\Lambda):=\frac{a_0\eta^4}{\Lambda}.
\]
We will use $\Lambda=\sqrt L$ in Subsections~\ref{sec:shifted-derivative} and~\ref{sec:constants}, and a scale $\Lambda$ depending on $t$ in Subsection~\ref{sec:linear-fourth}. 
For an $\eta$-regular list $J=(j_1,\ldots,j_q)$, let $m_J(x):=\max_{j\in J}|u_j^\top x|$ and let $\mathcal K_J$ consist of all $e$ with $\|e\|_\infty\le D_\eta(\Lambda)$, subject also to $e_{j_1}=e_{j_2}=0$ if $q=3$.

For a random threshold vector $\beta$ and $\sigma>0$, consider the bound
\begin{equation}\label{eq:surface-assumption}
 \E\sum_J\sup_{e\in\mathcal K_J}
 \int_{F_J(\beta+e)}(1+m_J(x))^\varpi\ph(x)\dd S(x)
 \le C_0\eta^{-q(q-1)}\sigma g_\Sigma\Lambda^{q+\varpi-1},
\end{equation}
where the sum runs over all $\eta$-regular lists of length $q$. We require this bound for $1\le q\le\min\{3,r\}$ and $\varpi=0,1,2,3$ with the same $C_0$. The suprema are measurable by Lemma~\ref{lem:surface-measurability}. The restriction for $q=3$ suffices because the translations of such faces will preserve the two equalities defining their parent ridge.

For a positive semidefinite matrix $M$, write $H_M(g) := g^\top M g - \tr M$. An operator-norm bound on $M$ alone loses a factor of $\sqrt{L}$ in directions nearly orthogonal to the coordinates, so we combine the operator-norm and coordinate-projection budgets
\begin{equation}\label{eq:matrixbudget}
 0 \preceq M \preceq C\delta^2 I,\qquad
 \max_l u_l^\top M u_l \le C b^2.
\end{equation}

For the translations $g\mapsto g\pm v$ used below, the first bound in \eqref{eq:matrixbudget} controls $\|v\|$ and the second controls $\|\mathsf U v\|_\infty$, the largest absolute change in a threshold. The constant in \eqref{eq:matrixbudget} is absolute.

We say that $\beta$ is in \emph{general position} if no $r+1$ of the hyperplanes $\{x\in\R^r:u_j^\top x=\beta_j\}$, $1\le j\le m$, have a common point (cf.~\cite[pp.~57--58]{Grunbaum03}). Since the normals span $\R^r$, this is equivalent to requiring that, for every $x\in\R^r$, the normals $u_j$ satisfying $u_j^\top x=\beta_j$ are linearly independent.

\begin{lemma}[Surface integral of the quadratic score]\label{lem:trace}
Suppose that $\beta$ is almost surely in general position and satisfies \eqref{eq:surface-assumption}. On each facet or ridge $F$ of $P(\beta)$, choose a measurable random matrix $M_F$ satisfying \eqref{eq:matrixbudget}, constant on $F$, and let $z_F$ be the common projection of points of $F$ onto its normal space. For $(q,k)\in\{(1,0),(1,1),(2,0)\}$,
\begin{equation}\label{eq:surfaceM}
 \E\sum_F(1+\|z_F\|)^k
 \left|\int_F H_{M_F}(g)\ph(g)\dd S(g)\right|
 \le C C_0\eta^{-3}\sigma g_\Sigma\Lambda^{q+k-1}d_\eta(\Lambda)^2,
\end{equation}
where the sum runs over faces of codimension $q$ and $C$ depends only on $a_0$.
\end{lemma}

\begin{proof}
Fix a face $F$ and suppress its subscript. Write $Q:=Q_F$, $P:=I-Q$ and $N:=QMQ$. On $F$ the normal component $Pg=z$ is constant. Substituting $g=z+Qg$ into $H_M(g)$ and using $\tr M=\tr(PM)+\tr N$ yields, upon integration, the first two terms on the right-hand side of \eqref{eq:tangent} below, together with the integral of $(g^\top Ng-\tr N)\ph(g)$ over $F$. To evaluate the latter integral, we apply \eqref{eq:gaussian-divergence} with $X(g)=Ng$, which takes values in $T_F$ since $QN=N$. This gives
\[
 \operatorname{div}_F(Ng\,\ph(g))
 = \bigl(\tr(QN)-(Ng)^\top g\bigr)\ph(g)
 = (\tr N-g^\top Ng)\ph(g).
\]
Applying the divergence theorem for convex bodies \cite[Theorem~2.A.1]{BFR26} in the affine hull of $F$ therefore gives
\begin{align}
 \int_F H_M(g)\ph(g)\dd S(g)
 ={}&(z^\top M z - \tr(PM))\rho(F)
     + 2\int_F g^\top Q M z\,\ph(g)\dd S(g) \notag\\
 &-\sum_{H \subset \partial F} \int_H g^\top N n_H\,\ph(g)\dd S(g),
 \label{eq:tangent}
\end{align}
where $H$ runs over the relative facets of $F$ and $n_H:=n_{F,H}$ is the outward unit normal to $H$ in the affine hull of $F$. The sum is empty when $F$ has dimension zero. On an unbounded face, Gaussian decay makes the flux through a spherical cutoff tend to zero.

Write $d_*:=d_\eta(\Lambda)$, so $\delta\le d_*$ and $b\Lambda\le\eta^5d_*$. Constants may depend only on $a_0$. We bound the terms on the right-hand side of \eqref{eq:tangent} separately after multiplying by $(1+\|z_F\|)^k$, summing over $F$ and taking expectations. In these sums we write $P_F,Q_F,N_F$ and $n_{F,H}$ for $P,Q,N$ and $n_H$, respectively. For each $F$, fix an ordering $J=J_F$ of its defining indices. For $g\in F$, $(1+\|z\|)^k=(1+m_J(g))^k$ since $\|z\|=m_J(g)$ on a facet and $k=0$ on a ridge.

For the normal term, let $v_1,\ldots,v_q$ be the Gram--Schmidt basis of the normal space of $F$. Since $q\le2$, \eqref{eq:gs-coefficients} bounds the sum of the absolute coefficients of each $v_a$ in the defining normals by $C/\eta$. Thus $\|z\|\le C m_J(g)/\eta$ on $F$. 
Combining the same coefficient bound with the second inequality in \eqref{eq:matrixbudget} and the identity $Qu_l=u_l-\sum_a(v_a^\top u_l)v_a$, we also obtain, for every $a=1,\ldots,q$ and $l=1,\ldots,m$,
\begin{equation}\label{eq:matrix-seminorms}
 \|M^{1/2}v_a\|+\|M^{1/2}Qu_l\|\le Cb/\eta.
\end{equation}
Since $z=\sum_{a=1}^q(v_a^\top z)v_a$ and $P=\sum_{a=1}^q v_av_a^\top$, the Cauchy--Schwarz inequality and the preceding bounds give
\[
\begin{aligned}
 |z^\top Mz-\tr(PM)|
 &\le (1+\|z\|^2)\sum_{a=1}^q\|M^{1/2}v_a\|^2
 \le C\eta^{-4}b^2(1+m_J(g))^2.
\end{aligned}
\]
Applying \eqref{eq:surface-assumption} with $\varpi=k+2\le3$ and using $q\le2$ and $b\Lambda\le\eta^5d_*$ gives
\begin{equation}\label{eq:surfaceM-normal}
\begin{aligned}
 &\E\sum_F(1+\|z_F\|)^k
   \bigl|z_F^\top M_F z_F-\tr(P_FM_F)\bigr|\rho(F)\\
 &\qquad\le C\eta^{-4}b^2\E\sum_F\int_F(1+m_{J_F}(g))^{k+2}\ph(g)\dd S(g)
 \le C C_0\eta^{-3}\sigma g_\Sigma\Lambda^{q+k-1}d_*^2.
\end{aligned}
\end{equation}

For the cross term, we first estimate $QMv_a$ for each $a=1,\ldots,q$. By \eqref{eq:matrixbudget} and \eqref{eq:matrix-seminorms}, we have $\|QMv_a\|\le C\delta b/\eta$ and $|u_l^\top QMv_a|\le\|M^{1/2}Qu_l\|\|M^{1/2}v_a\|\le Cb^2/\eta^2$. Hence
\[
 v^{(a)}:=\frac{\eta QMv_a}{Cbd_*}
 \quad\text{satisfies}\quad
 \|v^{(a)}\|\le1,\qquad
 \|\mathsf Uv^{(a)}\|_\infty\le D_\eta(\Lambda)
\]
for sufficiently large $C$, since $b/(\eta d_*)\le\eta^4/\Lambda$. Expanding $z=\sum_{a=1}^q(v_a^\top z)v_a$ and using $|v_a^\top z|\le\|z\|\le C m_J(g)/\eta$, we obtain for $g\in F$
\[
\begin{aligned}
 (1+\|z\|)^k|g^\top QMz|
 &\le (1+m_J(g))^k\sum_{a=1}^q |v_a^\top z|\,|g^\top QMv_a|\\
 &\le (1+m_J(g))^k\,\frac{C m_J(g)}{\eta}
       \sum_{a=1}^q |g^\top QMv_a|\\
 &\le \frac{Cbd_*}{\eta^2}(1+m_J(g))^{k+1}
       \sum_{a=1}^q |g^\top v^{(a)}|.
\end{aligned}
\]
In the last step we used $QMv_a=(Cbd_*/\eta)v^{(a)}$ and $m_J(g)\le1+m_J(g)$. Since $v^{(a)}$ is tangent to $F$, we have $u_j^\top v^{(a)}=0$ for every $j\in J$, and hence $m_J(g\pm v^{(a)})=m_J(g)$. Applying \eqref{eq:gaussian-translation} with exponent one and changing variables to $x=g\pm v^{(a)}$ therefore gives
\[
 \int_F (1+m_J(g))^{k+1}|g^\top v^{(a)}|\ph(g)\dd S(g)
 \le C\sup_{e\in\mathcal K_J}
 \int_{F_J(\beta+e)}(1+m_J(x))^{k+1}\ph(x)\dd S(x),
\]
since $\pm\mathsf Uv^{(a)}\in\mathcal K_J$. We now sum over $a$ and $F$ and take expectations. Since $q\le2$, applying \eqref{eq:surface-assumption} with $\varpi=k+1$ gives
\begin{equation}\label{eq:surfaceM-cross}
\begin{aligned}
 2\E\sum_F(1+\|z_F\|)^k\int_F|g^\top Q_F M_F z_F|\ph(g)\dd S(g)
 &\le C C_0\eta^{-2-q(q-1)}\sigma g_\Sigma b d_*\Lambda^{q+k}\\
 &\le C C_0\eta^{-3}\sigma g_\Sigma\Lambda^{q+k-1}d_*^2.
\end{aligned}
\end{equation}

For the boundary term, let $H$ be a relative facet of $F$ defined by an additional normal $u_l$. Write $\nu=\nu_{F,H}:=\|Qu_l\|$. By \eqref{eq:relative-normal}, $n_H=Qu_l/\nu$. If $\nu\ge\eta$, then \eqref{eq:matrixbudget} and \eqref{eq:matrix-seminorms} give $\|Nn_H\|\le C\delta b/\eta^2$ and $\|\mathsf U Nn_H\|_\infty\le Cb^2/\eta^3$. Thus $v:=\eta^2Nn_H/(Cbd_*)$ has length at most one and $\|\mathsf Uv\|_\infty\le D_\eta(\Lambda)$. Since $v$ is tangent to $F$, the displacements $\pm\mathsf Uv$ belong to $\mathcal K_{(J,l)}$ even when $q+1=3$, and $m_J(g)=m_J(g\pm v)\le m_{(J,l)}(g\pm v)$. The extended list $(J,l)$ is $\eta$-regular and determines the pair $(F,H)$. Applying \eqref{eq:gaussian-translation} and then \eqref{eq:surface-assumption} in codimension $q+1$ with $\varpi=k$ gives
\begin{equation}\label{eq:surfaceM-regular}
\begin{aligned}
 \E\sum_F(1+\|z_F\|)^k
   \sum_{\substack{H\subset\partial F\\ \nu_{F,H}\ge\eta}}
   \int_H |g^\top N_F n_{F,H}|\ph(g)\dd S(g)
 &\le C C_0\eta^{-2-q(q+1)}\sigma g_\Sigma b d_*\Lambda^{q+k}\\
 &\le C C_0\eta^{-3}\sigma g_\Sigma\Lambda^{q+k-1}d_*^2.
\end{aligned}
\end{equation}
This covers every relative facet when $q=1$, since then $\nu\ge16\eta$ by the correlation gap.

It remains to treat $q=2$ and $0<\nu<\eta$, when $k=0$. For each fixed ridge $F$, we have $\operatorname{dist}(u_l,\operatorname{Im}P)=\|Qu_l\|=\nu<\eta$. Since $\operatorname{Im}P$ has dimension two, Lemma~\ref{lem:normal-packing} with $\theta=\eta$ gives at most $C/\eta$ such labels. We bound the integral on each $H$ by Gaussian surface mass in the affine span of its parent ridge. Define $\alpha:=\sqrt{n_H^\top N n_H}$. If $\alpha=0$, positive semidefiniteness gives $Nn_H=0$. Otherwise set $w:=Nn_H/(\alpha d_*)$. By \eqref{eq:matrixbudget}, $N\preceq C\delta^2 I$, and \eqref{eq:matrix-seminorms} gives $u_j^\top N u_j=\|M^{1/2}Qu_j\|^2\le Cb^2/\eta^2$ for every $j$. Cauchy--Schwarz therefore gives
\[
 \|w\|\le C\delta/d_*,\qquad
 \|\mathsf Uw\|_\infty\le Cb/(\eta d_*)\le C\eta^4/\Lambda.
\]
In addition, $w$ is tangent to $F$ and $n_H^\top w=\alpha/d_*$.

Choose $s_0\in(0,1]$ depending only on $a_0$ so that $\|s_0w\|\le1$ and $\|\mathsf U(s_0w)\|_\infty\le D_\eta(\Lambda)$. Let $\widetilde F$ be the enlarged ridge in Lemma~\ref{lem:slab} with $D=D_\eta(\Lambda)$. Since $g^\top Nn_H=\alpha d_*\,g^\top w$, applying that lemma to $s_0w$ gives
\[
 \int_H |g^\top N n_H|\ph(g)\dd S(g)
 =\frac{d_*^2}{s_0^2}|n_H^\top(s_0w)|
   \int_H |g^\top(s_0w)|\ph(g)\dd S(g)
 \le C d_*^2\rho(\widetilde F).
\]
Each ridge $F$ has at most $C/\eta$ such relative facets, and the displacement defining $\widetilde F$ belongs to $\mathcal K_J$. Summing and applying \eqref{eq:surface-assumption} with $(q,\varpi)=(2,0)$ gives
\begin{equation}\label{eq:surfaceM-nearly-coplanar}
\begin{aligned}
 &\E\sum_F\sum_{\substack{H\subset\partial F\\ 0<\nu_{F,H}<\eta}}
   \int_H |g^\top N_F n_{F,H}|\ph(g)\dd S(g)\\
 &\qquad\le \frac{C d_*^2}{\eta}\E\sum_F\rho(\widetilde F)
 \le \frac{C d_*^2}{\eta}\,C_0\eta^{-2}\sigma g_\Sigma\Lambda
 = C C_0\eta^{-3}\sigma g_\Sigma\Lambda^{q+k-1}d_*^2,
\end{aligned}
\end{equation}
where the last equality uses $(q,k)=(2,0)$.

The triangle inequality in \eqref{eq:tangent} now gives \eqref{eq:surfaceM} by \eqref{eq:surfaceM-normal}, \eqref{eq:surfaceM-cross}, \eqref{eq:surfaceM-regular} and \eqref{eq:surfaceM-nearly-coplanar}.
\end{proof}

\subsection{Removing the summand-dependent shift}

In estimating $R_4(t)$ in Subsection~\ref{sec:shifted-derivative}, we will apply \eqref{eq:matrixbudget} to matrices obtained by summing over the index $i$ of the original summands $\xi_i$. To combine these contributions, we first remove the summand-dependent shift $v_i$ from the logistic weights. Fix $V$ and a score displacement $a' = (a'_j)$ with $\max_j |a'_j|/h \le C_1$. In $W_j$ or $W_{jk}$ evaluated at $V + \sigma g$, add $s a'_l / h$ to each logit $l$ ($0 \le s \le 1$) and denote the result by $W^{(s)}$. With $\mathcal H$ fixed, let $\E_G$ denote expectation over an independent standard Gaussian vector $G$. Set $w_s(g) := \psi(g) W^{(s)}(g)$ with $\psi = 1$ or $\psi = (\pm u_j^\top g)_+$, let $p_s := \E_G w_s(G)$ (again using $p_s, p_0$ locally for scalar weight expectations), and under $\dd\mu_s = w_s \ph\,\dd g / p_s$, write $m_s := \E_{\mu_s} G$ and $D_s := I - \Cov_{\mu_s}(G)$.

\begin{lemma}[Comparison of shifted logistic weights]\label{lem:shift}
Uniformly in $V, h, \sigma$, and the support dimension $r$, we have $p_s \asymp p_0$, $0 \preceq D_s \preceq C D_0$, and for every $v \in \R^r$,
\begin{equation}\label{eq:mean-shift}
 |v^\top(m_s - m_0)| \le C\sqrt{v^\top D_0 v},
\end{equation}
where all constants depend only on the shift bound $C_1$.
\end{lemma}

\begin{proof}
Begin with a smooth, strictly positive, log-concave $\psi$ (taking $\psi = 1$ when appropriate). Set $H_s := \nabla^2(-\log w_s)$ and $\mathcal{L}_s := -\Delta + \nabla(\|g\|^2/2 - \log w_s)\cdot\nabla$, whose potential has Hessian $I + H_s \succeq I$. To compare the directional covariance deficits, we minimize over weakly differentiable vector fields $F:\R^r\to\R^r$ of finite energy and use the identity
\begin{equation}\label{eq:variational}
 v^\top D_s v
 = \inf_F \int\!\left\{\|v - F\|^2 + \nr{\nabla F}_{\HS}^2 + F^\top H_s F\right\}\dd\mu_s.
\end{equation}
The spectral gap for potentials with Hessian at least $I$ gives a mean-zero solution to the Poisson equation $\mathcal{L}_s\phi=v^\top(g-m_s)$. By the diffusion commutation identity \cite[Eq.~(2.9)]{CCL}, its gradient $F_s:=\nabla\phi$ solves
\[
 (\mathcal{L}_s\otimes I+I+H_s)F_s=v.
\]
Integration by parts identifies this as the Euler equation for the strictly convex functional in \eqref{eq:variational}. Testing it with $F_s$ gives the minimum value $\|v\|^2-\int v^\top F_s\dd\mu_s$. Testing the scalar Poisson equation with $v^\top(g-m_s)$ gives $\int v^\top F_s\dd\mu_s=\Var_{\mu_s}(v^\top G)$. The minimum is therefore $v^\top D_s v$, and its nonnegative integrand gives $D_s\succeq0$.

Let $k \in \{1,2\}$ be the number of face factors, and let $\pi^{(s)}$ be the softmax law on all normals including the interior. Then $H_s = \nabla^2(-\log\psi) + (k+1)(\sigma/h)^2 \Cov_{\pi^{(s)}}(u)$. Each logit changes by at most $C_1$, so the ratios $\pi_l^{(s)}/\pi_l^{(0)}$, $w_s/w_0$, $p_s/p_0$, and $\dd\mu_s/\dd\mu_0$ are bounded above and below by positive constants depending only on $C_1$. For any direction $z$, the variance of $z^\top u$ under a categorical law $\pi$ equals $\inf_{a\in\R}\E_\pi(z^\top u-a)^2$. The probability ratio bound applies at each $a$, so the covariance forms are comparable and $H_s\preceq C H_0$. Comparing \eqref{eq:variational} on the same trial field yields $D_s \preceq C D_0$.

For the mean shift, define $\ell_s := \log w_s$ and $e_l := a'_l/h$ ($e_0 = 0$). Only the denominator of $W^{(s)}$ contributes a $g$-dependent term to $\partial_s\ell_s$, namely $-(k+1)\E_{\pi^{(s)}} e_l$. Differentiating this average in $g$ and using $|e_l|\le C_1$, we obtain by Cauchy--Schwarz
\[
 |F^\top \nabla \partial_s \ell_s|^2
 = (k+1)^2 (\sigma/h)^2 \bigl|\Cov_{\pi^{(s)}}(F^\top u, e_l)\bigr|^2
 \le C F^\top H_s F.
\]
Differentiating $\mu_s$ in $s$ and using the Poisson equation yields $\partial_s(v^\top m_s) = \Cov_{\mu_s}(v^\top G, \partial_s \ell_s) = \int F_s^\top \nabla \partial_s \ell_s\dd\mu_s$, which is bounded by $C\sqrt{v^\top D_s v}$ via \eqref{eq:variational} at its minimizer. Using $D_s\preceq C D_0$ and integrating in $s$ gives \eqref{eq:mean-shift}.

Finally, for $\psi(g) = (\pm u_j^\top g)_+$, approximate $x_+$ by $\psi_\eta(x) := \eta\log(1 + e^{x/\eta})$ ($\eta > 0$). This approximation is positive and log-concave (since $f(y) = \log(1+e^y)$ satisfies $f f''/(f')^2 = e^{-y}\log(1+e^y) \le 1$) with bounded curvature for each $\eta > 0$. Since the comparison constants do not depend on an upper bound for this curvature and $x_+ \le \psi_\eta(x) \le x_+ + \eta\log 2$, dominated convergence passes the bounds to the limit $\eta \downarrow 0$.
\end{proof}

With $\mathcal H$ and hence $V$ fixed, let $w=w_0$ be any of the unshifted weights introduced above. Write $p_0=\E_G w(G)$, $m_0$ and $D_0$ for the corresponding mass, mean and covariance deficit at $s=0$, suppressing their dependence on $w$. For a positive semidefinite matrix $M\in\R^{r\times r}$, define the energy
\[
 \mathcal E(w,M):=p_0\{m_0^\top M m_0+\tr(MD_0)\}.
\]
Conditional on $\mathcal H$ and the copies, the vector $A_i$, the signed coefficient $c_i$, and the $i$th shift are fixed. Let $w_{1,i}$ denote the weight obtained from $w$ by the $i$th shift, and assume that each shift satisfies the logit bound $C_1$. Let $\E_i$ average the copies with $\mathcal H$ fixed and define $M:=\sum_i\E_i[|c_i|A_iA_i^\top]$. For any $u\in\R^r$, Lemma~\ref{lem:shift} yields
\begin{align}
 \sum_i \E_i\!\left[|c_i|\,\bigl|\E_G\bigl[((G^\top A_i)^2 - \|A_i\|^2) w_{1,i}(G)\bigr]\bigr|\right]
 &\lesssim \mathcal{E}(w, M), \label{eq:restore2}\\
 \sum_i \E_i\!\left[|c_i|\,|A_i^\top u|\,\bigl|\E_G\bigl[(G^\top A_i) w_{1,i}(G)\bigr]\bigr|\right]
 &\lesssim \bigl\{p_0 (u^\top M u)\,\mathcal{E}(w, M)\bigr\}^{1/2}. \label{eq:restore1}
\end{align}
For each fixed shift, write $p_1,m_1,D_1$ for its mass, mean, and covariance deficit. By \eqref{eq:mean-shift} and $D_1\preceq C D_0$, both $(A_i^\top m_1)^2$ and $A_i^\top D_1 A_i$ are bounded by a constant times $Q_i:=(A_i^\top m_0)^2+A_i^\top D_0 A_i$. The inner expectation in \eqref{eq:restore2} is $p_1\{(A_i^\top m_1)^2-A_i^\top D_1 A_i\}$. Since $p_1\asymp p_0$ and $p_0\sum_i\E_i[|c_i|Q_i]=\mathcal E(w,M)$, this proves \eqref{eq:restore2}. The inner expectation in \eqref{eq:restore1} is $p_1 A_i^\top m_1$. Applying Cauchy--Schwarz to $|A_i^\top u|\sqrt{Q_i}$ with weights $|c_i|$ over the sum and the copy expectation gives \eqref{eq:restore1}, since $\sum_i\E_i[|c_i|(A_i^\top u)^2]=u^\top M u$.

\subsection{From hard faces to the logistic weights}\label{sec:logistic-weights}

We write $G$ for the independent standard Gaussian vector $G_1$ introduced in Subsection~\ref{sec:moment-interpolation} and define $U_*:=V+\sigma G$ and $\widetilde G_j:=u_j^\top G$. In Subsections~\ref{sec:logistic-weights} and~\ref{sec:shifted-derivative}, the first argument of $\mathcal E$ is understood as a function of $G$ with $\mathcal H$ fixed. For example, in $\mathcal E(W_j(U_*),M_j)$, the first argument denotes the function $g\mapsto W_j(V+\sigma g)$. We first express expectations against the logistic weights as Gaussian integrals over facets and ridges.

Take mutually independent unit-mean exponentials $\omega_0,\ldots,\omega_m$, independent of everything else. The exponential mixture identity gives $F(x) = \Prb_\omega(x \in P(a^*))$ with $a_j^* := a_j + h\log(\omega_j/\omega_0)$ (see \cite{CCKK26unr}). Put $\beta^* := (a^* - \mathsf{U} V)/\sigma$. For any continuous polynomially bounded test function $T$, Fubini's theorem gives $\E_G[T(G)F(U_*)]=\E_\omega I(\beta^*)$, where $I(\beta):=\int_{P(\beta)}T(g)\ph(g)\dd g$.

For $J=(j)$ or $J=(j,k)\in\cD$, let $\beta^*(s)$ denote $\beta^*$ with the entries in $J$ replaced by $s\in\R^{|J|}$. Applying the coarea formula \cite[Theorem~3.11]{EG15} to $g\mapsto \mathsf{U}_Jg=(u_\ell^\top g)_{\ell\in J}$ gives
\[
 I(\beta^*)=\frac{1}{\sqrt{\det(\mathsf{U}_J\mathsf{U}_J^\top)}}
 \int_{s\le\beta_J^*}\left(\int_{F_J(\beta^*(s))}T(g)\ph(g)\dd S(g)\right)\dd s.
\]
The Jacobian $\sqrt{\det(\mathsf{U}_J\mathsf{U}_J^\top)}$ is $1$ for $J=(j)$ and $\sqrt{1-(u_j^\top u_k)^2}$ for $J=(j,k)$. We now differentiate $\E_G[T(G)F(U_*)]=\E_\omega I(\beta^*)$ once with respect to each $a_\ell$ for $\ell\in J$. On the right, each differentiation evaluates the integrand at the corresponding upper limit and contributes a factor $\partial_{a_\ell}\beta_\ell^*=1/\sigma$. Using $W_j=h\,\partial_{a_j}F$ and $W_{jk}=(h^2/2)\partial_{a_j a_k}F$ for $j\ne k$ on the left, we obtain
\begin{equation}\label{eq:facet-coarea}
\begin{aligned}
 \E_G[T(G) W_j(U_*)]
 &= \frac{h}{\sigma}\,\E_\omega \int_{F_j(\beta^*)} T(g)\ph(g)\dd S(g),\\
 \E_G[T(G) W_{jk}(U_*)]
 &= \frac{h^2}{2\sigma^2\sqrt{1 - (u_j^\top u_k)^2}}\,\E_\omega \int_{F_{jk}(\beta^*)} T(g)\ph(g)\dd S(g),
\end{aligned}
\end{equation}
where the second identity holds for $(j,k)\in\cD$. To justify differentiation under $\E_\omega$, note that $\beta^*$ has a joint density conditional on $\mathcal H$ and $\omega_0$ and is therefore almost surely in general position. In the parametrization used in the proof of Lemma~\ref{lem:surface-measurability}, the indicators of the remaining constraints are then continuous at $s=\beta_J^*$ for almost every $v\in\ker \mathsf{U}_J$. Thus the inner surface integral is continuous there by dominated convergence. Up to the fixed factors above, the first and mixed difference quotients of $I(\beta^*)$ are averages of this integral over intervals and rectangles, respectively. Since the Gaussian slice integrals of $|T|$ are uniformly bounded over all slice levels, dominated convergence also applies under $\E_\omega$.

\begin{lemma}[Energy bounds for logistic weights]\label{lem:logistic-energy}
Suppose that $\beta^*$ satisfies \eqref{eq:surface-assumption}. For each label $j$ and each $(j,k)\in\cD$, choose $\mathcal H$-measurable matrices $M_j$ and $M_{jk}$ satisfying \eqref{eq:matrixbudget}. Then
\begin{align}
 \E\sum_j W_j(U_*)
 &\lesssim C_0 h g_\Sigma,\label{eq:facet-mass}\\
 \E\sum_{(j,k)\in\cD}\mathcal E(W_{jk}(U_*),M_{jk})
 &\lesssim C_0\eta^{-4}\frac{h^2}{\sigma}g_\Sigma\Lambda d_\eta(\Lambda)^2,\label{eq:energy2}\\
 \E\sum_j\mathcal E(W_j(U_*),M_j)
 &\lesssim C_0\eta^{-3}h g_\Sigma d_\eta(\Lambda)^2,\label{eq:energy1}\\
 \E\sum_{j,\pm}\mathcal E((\pm\widetilde G_j)_+ W_j(U_*),M_j)
 &\lesssim C_0\eta^{-3}h g_\Sigma\Lambda d_\eta(\Lambda)^2,\label{eq:energy1weight}
\end{align}
where the implicit constants depend only on $a_0$.
\end{lemma}

\begin{proof}
Taking $T=1$ in the first identity of \eqref{eq:facet-coarea} and applying \eqref{eq:surface-assumption} with $(q,\varpi)=(1,0)$ gives \eqref{eq:facet-mass}.

For the remaining three bounds, write $d_*:=d_\eta(\Lambda)$. For each weight $w$ and its associated matrix $M$, a direct calculation gives
\begin{equation}\label{eq:energy-decomposition}
 \mathcal E(w,M)=2p_0m_0^\top M m_0-\E_G[H_M(G)w(G)].
\end{equation}
We set $(q,\varpi)=(2,0)$ for the ridges in \eqref{eq:energy2}, $(1,0)$ for the unweighted facets in \eqref{eq:energy1}, and $(1,1)$ for the facets with the additional weight $(\pm\widetilde G_j)_+$ in \eqref{eq:energy1weight}.

For the second term on the right-hand side of \eqref{eq:energy-decomposition}, apply the coarea formula~\eqref{eq:facet-coarea} with $T=H_M$ or, for weighted facets, $T(g)=(\pm u_j^\top g)_+H_M(g)$. For a facet or ridge $F$ of $P(\beta^*)$, write $I_F(M):=\int_F H_M(g)\ph(g)\dd S(g)$. On a facet $F=F_j(\beta^*)$, we have $u_j^\top g=\beta_j^*$ and $|\beta_j^*|=\|z_F\|$. Hence, for the weighted facets,
\[
\begin{aligned}
 \sum_\pm\left|\int_F(\pm u_j^\top g)_+H_{M_j}(g)\ph(g)\dd S(g)\right|
 &=\sum_\pm(\pm\beta_j^*)_+\,|I_F(M_j)|\\
 &=\|z_F\|\,|I_F(M_j)|
 \le (1+\|z_F\|)|I_F(M_j)|.
\end{aligned}
\]
For both facet bounds, take $M_F=M_j$ on $F=F_j(\beta^*)$. For ridges $F=F_{jk}(\beta^*)$ with $j<k$, apply Lemma~\ref{lem:trace} twice, once with $M_F=M_{jk}$ and once with $M_F=M_{kj}$, since the two matrices may differ. In all three cases, before multiplying by the coarea factors in \eqref{eq:facet-coarea}, we apply \eqref{eq:surfaceM} with $k=\varpi$ to obtain
\begin{equation}\label{eq:energy-surface-bound}
 \E\sum_F(1+\|z_F\|)^\varpi |I_F(M_F)|
 \le C C_0\eta^{-3}\sigma g_\Sigma\Lambda^{q+\varpi-1}d_*^2,
\end{equation}
where the sum runs over the faces of $P(\beta^*)$ of codimension $q$.

For the first term on the right-hand side of \eqref{eq:energy-decomposition}, suppose that $m_0^\top M m_0>0$ and define the vector $v:=Mm_0/(C d_*\sqrt{m_0^\top M m_0})$. Since $M$ and $m_0$ are $\mathcal H$-measurable, $v$ is fixed when we integrate over $G$ and $\omega_0,\ldots,\omega_m$. By \eqref{eq:matrixbudget} and Cauchy--Schwarz, $\|v\|\le1$ and $\|\mathsf Uv\|_\infty\le D_\eta(\Lambda)$ for sufficiently large $C$, since $\delta\le d_*$ and $b/d_*\le\eta^4/\Lambda$. Jensen's inequality under the weighted law gives
\[
 p_0m_0^\top M m_0
 = C^2d_*^2p_0(v^\top m_0)^2
 \le C^2d_*^2\E_G[(v^\top G)^2w(G)].
\]
After applying \eqref{eq:facet-coarea}, use \eqref{eq:gaussian-translation} with exponent two and change variables to $x=g\pm v$. This maps $F_J(\beta^*)$ onto $F_J(\beta^*\pm\mathsf Uv)$, where $\pm\mathsf Uv\in\mathcal K_J$ since $q\le2$ and $\|\mathsf Uv\|_\infty\le D_\eta(\Lambda)$. For weighted facets, we also use $|u_j^\top g|\le 1+|u_j^\top x|=1+m_J(x)$ since $\|v\|\le1$. Thus \eqref{eq:surface-assumption} bounds the mean contribution before the coarea factors by $C C_0\eta^{-q(q-1)}\sigma g_\Sigma\Lambda^{q+\varpi-1}d_*^2$, which is bounded by the right-hand side of \eqref{eq:energy-surface-bound} since $\eta^{-q(q-1)}\le\eta^{-3}$ for $q\le2$.

For ridges the coarea factor is at most $Ch^2/(\eta\sigma^2)$, since $\sqrt{1-(u_j^\top u_k)^2}\ge16\eta$. This gives \eqref{eq:energy2}. For facets the factor $h/\sigma$ gives \eqref{eq:energy1} and \eqref{eq:energy1weight}.
\end{proof}

\subsection{Bounds for the fourth-order remainder and the cubic term}\label{sec:shifted-derivative}

For $z,w\in\R^r$, recall that $z_j=u_j^\top z$, $w_j=u_j^\top w$, and $\rho_{jk}=u_j^\top u_k$. With this notation, the Hessian decomposition \eqref{h3:eq:hessian} reads
\begin{equation}\label{eq:hessian}
 D^2 F[z, w] = -\frac{1}{h}\sum_j z_j w_j D_{u_j} W_j
 + \frac{2}{h^2}\sum_{(j,k)\in\cD} z_j (w_k - \rho_{jk} w_j) W_{jk}.
\end{equation}

\begin{lemma}[Fourth-order remainder under a surface integral bound]\label{lem:fourth-surface}
Suppose that $\sigma>0$, $h\ge\delta$ and the random thresholds $\beta^*$ satisfy \eqref{eq:surface-assumption} for some $\Lambda\ge1$. Then
\begin{equation}\label{eq:fourth-surface}
 |R_4(t)|\le\frac{C C_0 g_\Sigma\Lambda d_\eta(\Lambda)^2}{\eta^4\sigma^3},
\end{equation}
where $C$ depends only on $a_0$.
\end{lemma}

\begin{proof}
Fix the segment parameter $s\in[0,1]$ introduced in Subsection~\ref{sec:moment-interpolation} and write any of the three tuples in \eqref{eq:patterns} as $(A_i,A_i,z_i,w_i)$. Condition on $\mathcal H$ and the copies. Write
\begin{align}
 H_2(G;A_i) &:= A_i^\top(GG^\top-I_r)A_i = (G^\top A_i)^2-\|A_i\|^2,\notag\\
 H_3(G;u_j,A_i,A_i) &:= A_i^\top\mathcal H_{3,u_j}(G)A_i\label{eq:H3-expansion}
 = \widetilde G_j H_2(G;A_i)-2(u_j^\top A_i)(G^\top A_i),
\end{align}
where $\mathcal H_{3,u_j}$ is the cubic Hermite matrix defined in \eqref{h3:eq:H3}. As in the proof of Theorem~\ref{h3:thm:fourth}, we apply \eqref{h3:eq:gaussian-ibp} with $q=4$, $f=F$, $x=V+v_i$ and $(y_1,y_2)=(z_i,w_i)$. Evaluating both sides at $(A_i,A_i)$ gives
\[
 \E_G D^4F(U_*+v_i)[A_i,A_i,z_i,w_i]
 =\frac{1}{\sigma^2}\E_G\!\left[H_2(G;A_i)D^2F(U_*+v_i)[z_i,w_i]\right].
\]
We apply the Hessian decomposition \eqref{eq:hessian} to the right-hand side. For the first term in this decomposition, a third integration by parts in $G$ along the direction $u_j$ gives
\[
 \E_G\!\left[H_2(G;A_i)D_{u_j}W_j(U_*+v_i)\right]
 =\frac{1}{\sigma}\E_G\!\left[H_3(G;u_j,A_i,A_i)W_j(U_*+v_i)\right].
\]
Substituting the expression for $H_3$ from \eqref{eq:H3-expansion}, taking expectations and summing over $i$, we obtain
\begin{align}
 &\sum_i \E D^4F(U_*+v_i)[A_i,A_i,z_i,w_i]\notag\\
 &\quad = -\frac{1}{h\sigma^3}\sum_{j,i}\E\!\left[c_{ij}\,\E_G\bigl[\widetilde G_j H_2(G;A_i) W_j(U_*+v_i)\bigr]\right]\notag\\[-2pt]
 &\qquad + \frac{2}{h\sigma^3}\sum_{j,i}\E\!\left[c_{ij}(u_j^\top A_i)\,\E_G\bigl[(G^\top A_i) W_j(U_*+v_i)\bigr]\right]\label{eq:tensor}\\[-2pt]
 &\qquad + \frac{2}{h^2\sigma^2}\sum_{(j,k)\in\cD}\sum_i \E\!\left[c_{ijk}\,\E_G\bigl[H_2(G;A_i) W_{jk}(U_*+v_i)\bigr]\right]\notag\\[-2pt]
 &\quad \eqqcolon \mathrm{I}+\mathrm{II}+\mathrm{III},\notag
\end{align}
where $c_{ij} := z_{i,j} w_{i,j}$ and $c_{ijk} := z_{i,j}(w_{i,k} - \rho_{jk} w_{i,j})$, with $z_{i,j} := u_j^\top z_i$ and $w_{i,j} := u_j^\top w_i$.
For each pattern in \eqref{eq:patterns}, take $c_i=c_{ij}$ or $c_i=c_{ijk}$ and denote $M:=\sum_i\E_i[|c_i|A_iA_i^\top]$ by $M_j$ or $M_{jk}$, respectively. These matrices are $\mathcal H$-measurable. Since $|c_i|\le2\delta^2$ and $\sum_i\E_i A_iA_i^\top=I_r$, we have $\|M\|_{\op}\le2\delta^2$. For any $j,k,l\in[m]$, two applications of the Cauchy--Schwarz inequality give
$
\sum_i\E_i\![|z_{i,j}w_{i,k}|(u_l^\top A_i)^2]
 \le\gamma_4,
$
since $A_i,z_i,w_i$ are all copies of $\zeta_i^0$. Taking $k=j$ gives $u_l^\top M_j u_l\le\gamma_4$, and the triangle inequality gives $u_l^\top M_{jk}u_l\le(1+|\rho_{jk}|)\gamma_4\le2\gamma_4=2b^2$. Thus \eqref{eq:matrixbudget} holds.

Since $\|\mathsf Uv_i\|_\infty/h\le4\delta/h\le4$, the constants in \eqref{eq:restore2} and \eqref{eq:restore1} are absolute. We apply Lemma~\ref{lem:logistic-energy} with the matrices just constructed and write $d_*:=d_\eta(\Lambda)$.

To bound $\mathrm{I}$, split $\widetilde G_j=(\widetilde G_j)_+-(-\widetilde G_j)_+$. Applying \eqref{eq:restore2} with $w(G)=(\pm\widetilde G_j)_+ W_j(U_*)$ for each sign and then using \eqref{eq:energy1weight}, we obtain
\[
 |\mathrm{I}|\le\frac{C}{h\sigma^3}\cdot C_0\eta^{-3}h g_\Sigma\Lambda d_*^2
 =\frac{C C_0 g_\Sigma\Lambda d_*^2}{\eta^3\sigma^3}.
\]
To bound $\mathrm{II}$, apply \eqref{eq:restore1} for each $j$ with $u=u_j$, $c_i=c_{ij}$ and $w(G)=W_j(U_*)$. Since $p_0=\E_G[W_j(U_*)]$ and $u_j^\top M_j u_j\le\gamma_4=b^2$, we obtain
\begin{align*}
 |\mathrm{II}| &\le \frac{Cb}{h\sigma^3}\E\sum_j
 \Bigl\{\E_G[W_j(U_*)]\,\mathcal E(W_j(U_*),M_j)\Bigr\}^{1/2}\\
 &\le \frac{Cb}{h\sigma^3}
 \left(\E\sum_j W_j(U_*)\right)^{1/2}
 \left(\E\sum_j\mathcal E(W_j(U_*),M_j)\right)^{1/2}.
\end{align*}
In the second step we applied Cauchy--Schwarz first to the sum over $j$ and then to the outer expectation, using $\E\E_G[W_j(U_*)]=\E W_j(U_*)$. Applying \eqref{eq:facet-mass} and \eqref{eq:energy1} to the first and second square roots, respectively, gives
\[
 |\mathrm{II}|\le\frac{Cb}{h\sigma^3}
 \bigl(C_0 h g_\Sigma\cdot C_0\eta^{-3}h g_\Sigma d_*^2\bigr)^{1/2}
 =\frac{C C_0 g_\Sigma b d_*}{\eta^{3/2}\sigma^3}.
\]
For $\mathrm{III}$, applying \eqref{eq:restore2} with $w(G)=W_{jk}(U_*)$ and then using \eqref{eq:energy2} gives
\[
 |\mathrm{III}|\le\frac{C}{h^2\sigma^2}\cdot C_0\eta^{-4}\frac{h^2}{\sigma}g_\Sigma\Lambda d_*^2
 =\frac{C C_0 g_\Sigma\Lambda d_*^2}{\eta^4\sigma^3}.
\]
Combining the bounds for $\mathrm{I}$, $\mathrm{II}$ and $\mathrm{III}$ in \eqref{eq:tensor} and using $b\le d_*$, $\Lambda\ge1$ and $\eta\le1$, we obtain
\[
 \left|\sum_i \E D^4F(U_*+v_i)[A_i,A_i,z_i,w_i]\right|
 \le |\mathrm{I}|+|\mathrm{II}|+|\mathrm{III}|
 \le\frac{C C_0 g_\Sigma\Lambda d_*^2}{\eta^4\sigma^3}
\]
uniformly in $s\in[0,1]$ for each tuple in \eqref{eq:patterns}. Since $U_*=Y_t$ and $F$ here uses the rescaled thresholds and bandwidth of Subsection~\ref{sec:moment-interpolation}, the left-hand side is $|S_k(t,s)|$ for the $k$th tuple. Applying this bound in \eqref{eq:remainder-integral} and using the uniform $L^1([0,1])$ bounds on $a_t,b_t,c_t$ gives \eqref{eq:fourth-surface}.
\end{proof}

For the fixed-gap estimate, take $\Lambda=\sqrt L$ and put $\eta_0:=\sqrt{c_0}/16$. Every $\eta$-regular list is $\eta_0$-regular, and $D_\eta(\sqrt L)\le\tau_L$. Apply Lemma~\ref{lem:tubes} with $\eta_0$, $K=1$, $k=\varpi$ and the thresholds $a^*$, which are independent of $V$. Since $1+m_J(g)\le R(g)$ and $w_\Sigma L^{(q+\varpi)/2}=g_\Sigma(\sqrt L)^{q+\varpi-1}$, this gives \eqref{eq:surface-assumption} for $\beta^*$ with $C_0$ depending only on $c_0$. As $\eta\ge\eta_0$ and $d_\eta(\sqrt L)\le\eta^{-5}d$, Lemma~\ref{lem:fourth-surface} gives $|R_4(t)|\lesssim w_\Sigma Ld^2/\sigma^3$, the second bound in \eqref{eq:goal}.

We now turn to the cubic term in \eqref{eq:goal} and first derive a surface representation valid for every $\sigma>0$. As above, $U_*=Y_t$ and $F$ denotes the smoother with the rescaled thresholds and bandwidth of Subsection~\ref{sec:moment-interpolation}. Since the third derivative is evaluated at the same point $U_*$ for all summands, we can sum their signed coefficients before estimating the contraction. We extend the notation $\xi_{ij}:=u_j^\top\zeta_i^0$ to all $j\in[m]$ and define $\kappa_{jk}:=\sum_i\E[\xi_{ij}\xi_{ik}\zeta_i^0]$ for $j,k\in[m]$.

We differentiate \eqref{eq:hessian} once more and contract with $K_3$. For the $W_j$ term, we apply \eqref{h3:eq:gaussian-ibp} with $q=2$, $f=W_j$ and $x=V$, evaluating both sides at $(u_j,\kappa_{jj})$. For the $W_{jk}$ term, we integrate by parts once in $G$ along the direction $\kappa_{jk}-\rho_{jk}\kappa_{jj}$. This gives
\[
\begin{aligned}
 \E D^3F(U_*):K_3
 ={}&-\frac{1}{h\sigma^2}\E\sum_j
 \bigl\{\widetilde G_j(G^\top \kappa_{jj})-u_j^\top \kappa_{jj}\bigr\}W_j(U_*)\\
 &+\frac{2}{h^2\sigma}\E\sum_{(j,k)\in\cD}
 G^\top(\kappa_{jk}-\rho_{jk}\kappa_{jj})W_{jk}(U_*).
\end{aligned}
\]
For $(j,k)\in\cD$, recall the second Gram--Schmidt length $s_{jk}$ and vector $v_{k\mid j}$ from \eqref{eq:gs-coefficients}. By the definition of $K_3$,
\[
 g^\top \kappa_{jj}=K_3[u_j,u_j,g],\qquad
 g^\top(\kappa_{jk}-\rho_{jk}\kappa_{jj})=s_{jk}K_3[u_j,v_{k\mid j},g].
\]
The factor $s_{jk}$ cancels the inverse Jacobian in \eqref{eq:facet-coarea}. Applying that formula with all faces evaluated at $\beta^*$, we obtain
\begin{equation}\label{eq:cubic-surface}
\begin{aligned}
 \sigma^3\E D^3F(U_*):K_3
 ={}&-\E\sum_j\int_{F_j}
 \bigl\{(u_j^\top g)K_3[u_j,u_j,g]-K_3[u_j,u_j,u_j]\bigr\}\ph(g)\dd S(g)\\
 &+\E\sum_{(j,k)\in\cD}\int_{F_{jk}}K_3[u_j,v_{k\mid j},g]\ph(g)\dd S(g).
\end{aligned}
\end{equation}

To estimate the right-hand side of \eqref{eq:cubic-surface} by Gaussian translations, we first bound the lengths and face projections of the vectors $\kappa_{jk}$. Cauchy--Schwarz gives $\|\kappa_{jk}\|\le b$ because $\sum_i\E[\xi_{ij}^2\xi_{ik}^2]\le\gamma_4$ and every unit support direction has total variance one. Each component $u_\ell^\top \kappa_{jk}=K_3[u_j,u_k,u_\ell]$ of $\mathsf U \kappa_{jk}$ is a signed aggregate third moment, so $\nr{\mathsf U \kappa_{jk}}_\infty\le\gamma_3$.

For the fixed-gap bound, $s_{jk}^{-1}$ is uniformly bounded. By the preceding estimates, dividing $\kappa_{jk}-\rho_{jk}\kappa_{jj}$ and $\kappa_{jj}$ by $e_3:=b+\gamma_3\sqrt L$ gives translation vectors of bounded length with face projections bounded by $C/\sqrt L$. Apply \eqref{eq:gaussian-translation} with exponent one to the corresponding linear forms in \eqref{eq:cubic-surface} and translate the integration variable. Lemma~\ref{lem:tubes} gives $O(w_\Sigma\sigma L)$ for both the ridge masses and the facet integrals weighted by $|u_j^\top g|\le R(g)$, using $(q,k)=(2,0)$ and $(1,1)$, respectively. Since $|K_3[u_j,u_j,u_j]|\le\gamma_3$, the right-hand side of \eqref{eq:cubic-surface} is bounded in absolute value by $Cw_\Sigma\sigma L e_3$. Dividing by $\sigma^3$ gives the first bound in \eqref{eq:goal}.

\subsection{The direct estimates and initialization}\label{sec:direct-estimates}

We now restore the notation of Subsection~\ref{sec:moment-interpolation}, writing $h$ for the original bandwidth and $\widetilde h=\sqrt{1+\eps}\,h$ for the rescaled bandwidth. The direct estimates in this subsection hold for every $c\in[0,1]$, with absolute constants. We assume $h\ge\delta$. The condition $\delta L\le g_\Sigma$ is used only to ensure that $\E\|W\|_\infty\le Cg_\Sigma$ in the layer bounds, as in Subsection~\ref{sec:relative-proof}.

We estimate $R_4(t)$ by differentiating the logistic weights directly. In this calculation, $F$ and $\pi_j$ use the rescaled parameters $(\widetilde a,\widetilde h)$. Each fourth-derivative term contains $\widetilde h^{-4}$ times a positive weight $F\prod_{a=1}^k\pi_{j_a}$, $1\le k\le4$, and four face coordinates of the copies. The logit shifts are $O(\delta/\widetilde h)$, so each weight is bounded by a constant times its value at $U_*$. This common weight is independent of the copies. For fixed labels, H\"older's inequality bounds the sum of the expected absolute coordinate products by $\gamma_4=b^2$. Summing the weights over the labels gives $F(1-F)^k\le F(1-F)$. The layer bound \eqref{eq:ac} applies to $U_*$ by conditioning on $G$, so Lemma~A.1 of \cite{CCKK26unr} gives $\E[F(U_*)(1-F(U_*))]\le C\widetilde h g_\Sigma$ with an absolute constant. Thus, since $\widetilde h\ge h$,
\begin{equation}\label{eq:direct-fourth}
 |R_4(t)|\le\frac{Cb^2g_\Sigma}{\widetilde h^3}
 \le\frac{Cb^2g_\Sigma}{h^3}
\end{equation}
uniformly in $t$, with an absolute constant $C$. The entire argument above requires no lower bound on $\sigma$ and remains valid with $\eps=0$.

For initialization take the original width $h$ and write $Y_v^{\mathrm{init}}:=\sqrt{1-v}\,S_0+\sqrt v\,G$, where $S_0:=\sum_i\zeta_i^0$. The two independent components have face variances $1-v$ and $v$. Applying the layer bound of \cite[Lemma~1]{CCKK26unr} to the component of variance at least $1/2$, using $\E\|W\|_\infty\lesssim g_\Sigma$ from Section~\ref{sec:relative-proof}, gives the same bound $Chg_\Sigma$ for the expected logistic weight $F(1-F)$ along this path. In the Slepian identity of \cite[Proposition~1]{CCKK26unr}, all cubic terms share the point $Y_v^{\mathrm{init}}$, so each signed coordinate coefficient sums to at most $\gamma_3$ in absolute value. The cubic contraction is therefore bounded by $C\gamma_3 g_\Sigma/h^2$, and the fourth-order remainder by $Cb^2g_\Sigma/h^3$ as above. The cubic multiplier $-\sqrt{1-v}/4$ is bounded, and the initialization interval $0\le v\le\eps/(1+\eps)$ has length at most $Lh^2$. Its total cost is at most $Cg_\Sigma L(\gamma_3+b^2/h)$ at every admissible width.

For the application to Proposition~\ref{prop:small}, we also record that if $\delta\sqrt L\le1$, all the estimates in this subsection hold with $\sqrt L$ in place of $g_\Sigma$, without assuming $\delta L\le g_\Sigma$. Indeed, Bernstein's inequality and a union bound give $\E\|W\|_\infty\le C(\sqrt L+\delta L)\le C'\sqrt L$. Since $g_\Sigma\le C\sqrt L$, the layer bounds on both paths hold with $\sqrt L$ in place of $g_\Sigma$, and the remaining arguments are unchanged.

\subsection{Explicit dependence on the correlation gap}\label{sec:constants}

We now verify \eqref{eq:surface-assumption} for $\Lambda=\sqrt L$ with an absolute constant $C_0$. Recall from Subsection~\ref{sec:quadratic-score} that $\eta=\sqrt c/16$. We use the displacement radius $D_*:=D_\eta(\sqrt L)=a_0\eta^4\tau_L$, where $\tau_L=L^{-1/2}$.

\begin{lemma}[Short translations of faces]\label{lem:short-tubes}
Assume that $\sigma\ge\delta\sqrt L$. For each $\eta$-regular list $J=(j_1,\ldots,j_q)$ in \eqref{eq:tubes}, restrict the supremum to $\|e\|_\infty\le D_*$ and, for $q=3$, require $e_{j_1}=e_{j_2}=0$. For a sufficiently small absolute constant $a_0>0$, the right-hand side of \eqref{eq:tubes} can then be taken to be
\[
 C_k\,\eta^{-q(q-1)} w_\Sigma \sigma L^{(q+k)/2}.
\]
\end{lemma}

\begin{proof}
The admissible displacements form a nonempty compact set for each $J$, even with the two additional equalities for $q=3$. Thus Lemma~\ref{lem:surface-measurability} again applies with $w=R^k$. Use the normal tube from Lemma~\ref{lem:tubes} with $s_i\in[r_i,2r_i]$, where $r_i:=\tau_L(\alpha\eta)^{i-1}$ for a small absolute $\alpha>0$. Fix a tube point $y$ and a prefix of length $i-1$. Project $y$ and the starting point $x$ onto the original prefix equalities to obtain $y'$ and $x'$, and let $Q$ project onto the orthogonal complement of the prefix normals. For $q\le2$, a nonempty prefix consists of a single unit normal, so $\|x'-x\|\le D_*$. For $q=3$, the two parent equalities have their original thresholds, so $x'=x$ for every prefix.

For each candidate label $l$ with $\|Qu_l\|\ge\eta$, define $v_l:=Qu_l/\|Qu_l\|$ and use the score $(u_l^\top y'-\beta_l-2D_*)/\|Qu_l\|$. Choose a maximizing label at $y'$, breaking ties by label, and denote its direction by $v_*$. It depends only on $y$ and the prefix. At $x'$ every score is nonpositive, and the score of $j_i$ is at least $-4D_*/\nu_i$ since $\|Qu_{j_i}\|=\nu_i$ and its constraint is active at $x$. For $n_i:=v_{j_i}$ and $z:=\sum_{\ell>i}s_\ell n_\ell$, the affine projection gives $y'=x'+s_i n_i+z$. Comparing the two scores there and using $1-n_i^\top v_*=\|n_i-v_*\|^2/2$ gives
\[
 \frac{s_i}{2}\|n_i-v_*\|^2
 \le \frac{4D_*}{\nu_i}+\|z\|\,\|n_i-v_*\|.
\]
Solving the quadratic inequality gives
\[
 \nu_i\|n_i-v_*\|
 \le C\sqrt{\nu_i D_*/s_i}+C\nu_i\|z\|/s_i\le\eta.
\]
To check this, note that $\|z\|/s_i\le C\alpha\eta$ and $s_i\ge\tau_L(\alpha\eta)^2$, so we may choose $\alpha$ first and then $a_0$.

Thus $u_{j_i}$ lies within $\eta$ of the common $i$-dimensional span of the prefix normals and $v_*$. Lemma~\ref{lem:normal-packing} with $\theta=\eta$ gives at most $C\eta^{-(i-1)}$ choices for $j_i$ (at most two for $i=1$). Multiplying these bounds over $i=1,\ldots,q$ gives multiplicity at most $C\eta^{-q(q-1)/2}$. The parameter volume $\prod_i r_i\asymp\tau_L^q\eta^{q(q-1)/2}$ contributes the same inverse power of $\eta$ when we divide by it. Since $s_1>D_*$ and $\|y-x\|\le C\tau_L$, the boundary layer and the average over $V$ are bounded as in Lemma~\ref{lem:tubes}, proving the claim.
\end{proof}

Apply Lemma~\ref{lem:short-tubes} with $k=\varpi$ to the thresholds $a^*$ of Subsection~\ref{sec:logistic-weights}, which are independent of $V$. Since $1+m_J(g)\le R(g)$ and $w_\Sigma L^{(q+\varpi)/2}=g_\Sigma(\sqrt L)^{q+\varpi-1}$, we obtain \eqref{eq:surface-assumption} for $\beta^*$ with $\Lambda=\sqrt L$ and an absolute $C_0$. Lemma~\ref{lem:fourth-surface} and $d_\eta(\sqrt L)\le\eta^{-5}d$ now give
\[
 |R_4(t)|\le\frac{Cg_\Sigma\sqrt L\,d_\eta(\sqrt L)^2}{\eta^4\sigma^3}
 \le\frac{Cw_\Sigma Ld^2}{\eta^{14}\sigma^3}.
\]
Since $\eta=\sqrt c/16$ and $\sigma^2=(t+\eps)/2$, combining this with \eqref{eq:direct-fourth} yields
\begin{equation}\label{eq:quant-fourth}
 |R_4(t)| \le C \min\!\left\{
 \frac{b^2 g_\Sigma}{h^3},\;
 \frac{c^{-7} w_\Sigma L d^2}{(t + \eps)^{3/2}}\right\}.
\end{equation}

For the signed cubic term, we use \eqref{eq:cubic-surface} as in Subsection~\ref{sec:shifted-derivative}. The vectors $\kappa_{jj}$ and $\kappa_{jk}-\rho_{jk}\kappa_{jj}$ have lengths at most $2b$ and face components bounded in absolute value by $2\gamma_3$. Dividing these vectors by $C(b+\eta^{-4}\gamma_3\sqrt L)$ gives translation vectors of bounded length that shift each threshold by at most $D_*$. In the ridge term, $K_3[u_j,v_{k\mid j},g]=g^\top(\kappa_{jk}-\rho_{jk}\kappa_{jj})/s_{jk}$. The factor $s_{jk}^{-1}\le(16\eta)^{-1}$ and the factor $\eta^{-2}$ from Lemma~\ref{lem:short-tubes} with $q=2$ together give $C\eta^{-3}$, which also covers the facet term. Since $w_\Sigma L=g_\Sigma\sqrt L$ and $\int_0^1 t/\sigma_t^2\dd t\le2$, integrating the cubic term costs at most
\[
 C g_\Sigma \bigl(c^{-3/2} b\sqrt{L} + c^{-7/2}\gamma_3 L\bigr).
\]
Alternatively, the proof of Theorem~\ref{th:gap} bounds the same cubic term by $C g_\Sigma B_3 L$.

To integrate \eqref{eq:quant-fourth}, define $D_0:=b^2g_\Sigma/h^3$ and $A_1:=c^{-7}w_\Sigma Ld^2$. Replacing $t+\eps$ by $t$ and extending the interval to $(0,\infty)$ gives an upper bound. Splitting at $t=(A_1/D_0)^{2/3}$ gives $\int_0^\infty\min\{D_0,A_1t^{-3/2}\}\dd t=3D_0^{1/3}A_1^{2/3}$. Using $w_\Sigma=g_\Sigma/\sqrt L$, the fourth-order integral is therefore at most
\[
 \frac{C c^{-14/3} w_\Sigma}{h}\,b^{2/3} L^{5/6} d^{4/3}
 \le \frac{C c^{-14/3}}{h}\,d^2 g_\Sigma
 \qquad (b\sqrt{L} \le d).
\]
The last bound also covers the fourth-order initialization cost $Cg_\Sigma b^2L/h$.

Balancing $c^{-14/3}d^2/h$ against the endpoint factor $h/c$ gives $h^2=c^{-11/3}d^2$ up to an absolute factor. Choose $h:=Ac^{-11/6}d\ge A\delta$, so both costs are at most $Cc^{-17/6}d g_\Sigma$. If $Lh^2\ge1/4$, then $h\sqrt L\ge1/2$ and $g_\Sigma\ge C^{-1}\sqrt{cL}$, so $c^{-17/6}d g_\Sigma=h g_\Sigma/(Ac)$ is bounded below by an absolute positive constant and the trivial bound $1$ suffices. Otherwise the cubic initialization cost $Cg_\Sigma\gamma_3 L$ fits either cubic bound since $\gamma_3\le B_3$ and $c\le1$. Absorbing $c^{-3/2}b\sqrt L$ into $c^{-17/6}d$ and taking the smaller cubic bound proves Theorem~\ref{th:main}.

\subsection{A bound linear in the coordinate fourth moment}\label{sec:linear-fourth}

We prove Theorem~\ref{th:local} using a scale that varies along the interpolation path. Lemma~\ref{lem:local-tubes} gives the analogue of Lemma~\ref{lem:short-tubes} at this scale. We use the resulting surface estimate both in Lemma~\ref{lem:local-cubic} to bound the signed cubic term and in the proof of Theorem~\ref{th:local} to bound $R_4(t)$.

Suppose Assumption~\ref{ass:bounded} holds and $c>0$. We take $\eps=0$ in the interpolation of Subsection~\ref{sec:moment-interpolation}, so that $\sigma^2=t/2$, $f=F$ and the path starts at the original sum. For $0<t<1$, write $U_*=Y_t=V+\sigma G$ and use the random thresholds $\beta^*$ of Subsection~\ref{sec:logistic-weights}. As $t$ decreases to zero, $\sigma$ falls below $\delta\sqrt L$, so we replace the scale $\sqrt L$ of Subsection~\ref{sec:constants} by $R_t$. With $\eta=\sqrt c/16$ and $a_0>0$, set
\[
 R_t:=1+\sigma g_\Sigma,\qquad
 D_q:=\frac{a_0\eta^{q+1}}{R_t}\quad(q=1,2,3).
\]
For the next two lemmas we assume
\[
 \delta L\le g_\Sigma,\qquad \delta g_\Sigma\le\frac{1}{100\pi},\qquad
 h\ge A\delta/\eta\quad\text{with } A\ge\sqrt{128}.
\]
All constants in this subsection are absolute.

\begin{lemma}[Short translations of faces at scale $1/R_t$]\label{lem:local-tubes}
Let $0<a_0\le2^{-12}$, $1\le q\le\min\{3,r\}$ and $0\le k\le3$. Uniformly in $0<t<1$ and the thresholds $a\in\R^m$, we have
\begin{equation}\label{eq:local-tubes}
 \E\sum_J\sup_{\|e\|_\infty\le D_q}
 \int_{F_J(\beta^*+e)}(1+m_J(x))^k\ph(x)\dd S(x)
 \le C\eta^{-q(q-1)}\sigma g_\Sigma R_t^{q+k-1},
\end{equation}
where the sum runs over all $\eta$-regular lists $J$ of length $q$ and $m_J(x)=\max_{j\in J}|u_j^\top x|$ as in Subsection~\ref{sec:quadratic-score}.
\end{lemma}

\begin{proof}
The suprema in \eqref{eq:local-tubes} are measurable by Lemma~\ref{lem:surface-measurability} with $w(x)=(1+m_J(x))^k$.

\emph{Step 1: An exponential moment bound for $V$.}
Fix $K_0=100$. We first show that
\begin{equation}\label{eq:exp-moment-v}
 \E\exp(K_0\|V\|_U/g_\Sigma)\le C_{K_0}.
\end{equation}
Put $\tau=2\delta$, $\theta=K_0/g_\Sigma$, and $f_0(x)=(\sum_j e^{x_j/\tau})^{\theta\tau}$, where $x_j=u_j^\top x$. Define the normalized exponential weights and the corresponding mean by
\[
 \lambda_j=\lambda_j(x):=\frac{e^{x_j/\tau}}{\sum_{k=1}^m e^{x_k/\tau}}
 \quad (j=1,\ldots,m),\qquad
 \bar u_\lambda:=\sum_{j=1}^m\lambda_j u_j.
\]
The covariance matrix of the discrete distribution assigning mass $\lambda_j$ to $u_j$ is
\[
 \Cov_\lambda(u):=\sum_{j=1}^m\lambda_j u_ju_j^\top-\bar u_\lambda\bar u_\lambda^\top.
\]
Differentiating $f_0$ twice gives
\[
 D^2 f_0=(\theta/\tau) f_0
 \left\{(1-\theta\tau)\Cov_\lambda(u)+\theta\tau\sum_j\lambda_j u_ju_j^\top\right\}.
\]
The restriction on $\delta g_\Sigma$ and the lower bound $g_\Sigma^2\ge2/\pi$ give $\theta\tau\le1$, so $H:=D^2 f_0\succeq0$. The argument for \eqref{eq:hessian-stability} gives $H(x+z)\preceq C_1 H(x)$ for $\|z\|_U\le2\tau$, with an absolute constant $C_1\ge1$. Let $G'\sim N(0,I_r)$ be independent of everything else and set $V_s=\sqrt s\,V+C_0\sqrt{1-s}\,G'$. Recall from Subsection~\ref{sec:moment-interpolation} that $V=\sum_iD_{i,t}+\sigma G_0$, where we write $D_{i,t}:=\gamma(t)B_{i,t}\zeta_i^0$. Put $\Sigma_{i,t}:=\E[D_{i,t}D_{i,t}^\top]$.

We follow the proof of Lemma~\ref{lem:expected-curvature}\textup{(ii)}, using the upper Hessian bound in both comparisons. Here $V_{s,-i}:=V_s-\sqrt s\,D_{i,t}$ plays the role of $W_{-i}$. Since $D_{i,t}$ is centered and independent of $V_{s,-i}$,
\begin{align*}
 \E[D_{i,t}^\top\nabla f_0(V_s)]
 &=\E\bigl[D_{i,t}^\top\{\nabla f_0(V_s)-\nabla f_0(V_{s,-i})\}\bigr]\\
 &=\sqrt s\int_0^1\E\bigl[D_{i,t}^\top H(V_{s,-i}+a\sqrt s\,D_{i,t})D_{i,t}\bigr]\dd a\\
 &\le C_1\sqrt s\,\E\tr\bigl(\Sigma_{i,t} H(V_{s,-i})\bigr)\\
 &\le C_1^2\sqrt s\,\E\tr\bigl(\Sigma_{i,t} H(V_s)\bigr).
\end{align*}
The first inequality compares the Hessian along the segment with $H(V_{s,-i})$, which is independent of $D_{i,t}$ and thus allows us to replace $D_{i,t}D_{i,t}^\top$ by $\Sigma_{i,t}$ inside the expectation. The second compares $H(V_{s,-i})$ with $H(V_s)$. Both shifts have $U$-norm at most $\sqrt s\,\|D_{i,t}\|_U\le2\delta=\tau$.

Gaussian integration by parts gives $\E[(\sigma G_0)^\top\nabla f_0(V_s)]=\sqrt s\,\sigma^2\E\Delta f_0(V_s)$. Since $\sum_i\Sigma_{i,t}=(1-t)I_r$ and $\sigma^2=t/2$, summing the contributions gives
\[
 \E[V^\top\nabla f_0(V_s)]
 \le \sqrt s\,\{C_1^2(1-t)+\sigma^2\}\E\Delta f_0(V_s)
 \le C_1^2\sqrt s\,\E\Delta f_0(V_s).
\]
For $0<s<1$, we differentiate $\E f_0(V_s)$ with respect to $s$, integrate by parts in $G'$, and apply the preceding bound to obtain
\begin{align*}
 \frac{\mathrm d}{\mathrm ds}\E f_0(V_s)
 &= \frac{1}{2\sqrt s}\E[V^\top\nabla f_0(V_s)]
    -\frac{C_0}{2\sqrt{1-s}}\E[(G')^\top\nabla f_0(V_s)]\\
 &= \frac{1}{2\sqrt s}\E[V^\top\nabla f_0(V_s)]
    -\frac{C_0^2}{2}\E\Delta f_0(V_s)
 \le \frac{C_1^2-C_0^2}{2}\E\Delta f_0(V_s).
\end{align*}
Since $\Delta f_0=\tr H\ge0$, this derivative is nonpositive for $C_0^2\ge C_1^2$. Thus, by continuity at the endpoints, $s\mapsto\E f_0(V_s)$ is nonincreasing on $[0,1]$, and hence $\E f_0(V)\le\E f_0(C_0G')$. Since $\max_{1\le j\le 2p}x_j=\|x\|_U$, we have
\[
 e^{\theta\|x\|_U}\le f_0(x)\le (2p)^{\theta\tau}e^{\theta\|x\|_U}.
\]
Taking $C_0=C_1$, we obtain
\[
 \E e^{\theta\|V\|_U}
 \le \E f_0(C_0G')
 \le (2p)^{\theta\tau}\E e^{C_0\theta\|G'\|_U}.
\]
The claim follows from Gaussian concentration for the $1$-Lipschitz function $x\mapsto\|x\|_U$, since $\E\|G'\|_U=g_\Sigma$, $\tau\log(2p)\lesssim g_\Sigma$, and $g_\Sigma\gtrsim1$.

\emph{Step 2: A weighted facet estimate.}
As in Subsection~\ref{sec:logistic-weights}, write $\widetilde G_j=u_j^\top G\sim N(0,1)$ and evaluate the weights at $U_*=V+\sigma G$. We now show that, uniformly in the thresholds,
\begin{equation}\label{eq:weighted-facet}
 \frac{1}{h}\E\sum_j W_j(U_*)\exp(10|\widetilde G_j|/R_t)\le Cg_\Sigma.
\end{equation}
With $u_0=0$ and $\pi_0=F$, put $w_j=\cosh(10\widetilde G_j/R_t)$, $d_{jk}=1-u_j^\top u_k$ and
\[
 D:=\frac{1}{h}\E\sum_{j=1}^m w_j\pi_j(U_*)\sum_{k=0}^m d_{jk}\pi_k(U_*).
\]
Since $e^{|z|}\le2\cosh z$ and $W_j=\pi_j\pi_0$, retaining only the $k=0$ term in $D$ gives
\[
 \frac{1}{h}\E\sum_j W_j(U_*)\exp(10|\widetilde G_j|/R_t)
 \le\frac{2}{h}\E\sum_j w_j\pi_j(U_*)\pi_0(U_*)\le2D,
\]
where the last inequality uses $d_{j0}=1$ and $d_{jk}\ge0$. Thus, to prove \eqref{eq:weighted-facet}, it suffices to show that $D\lesssim g_\Sigma$.

To this end, we first show that
\[
 D\le4\E\sum_j w_j\pi_j(U_*) u_j^\top V.
\]
We adapt the argument of Step~1, keeping track of the error because the product of the two linear factors below can have either sign. Put $U_{-i}:=U_*-D_{i,t}$ and write
\[
 P_{jk}(x):=\pi_j(x)\pi_k(x),\qquad
 Q_{ijk}:=(u_j^\top D_{i,t})((u_j-u_k)^\top D_{i,t}).
\]
Since $D_{i,t}$ is centered and independent of $(w_j,U_{-i})$, the identity $\nabla\pi_j=h^{-1}\sum_{k=0}^m P_{jk}(u_j-u_k)$ gives
\begin{align*}
 \E[w_j\pi_j(U_*) u_j^\top D_{i,t}]
 &=\E\bigl[w_j\{\pi_j(U_*)-\pi_j(U_{-i})\}u_j^\top D_{i,t}\bigr]\\
 &=\frac1h\sum_{k=0}^m\int_0^1
 \E\bigl[w_j P_{jk}(U_{-i}+aD_{i,t})Q_{ijk}\bigr]\dd a.
\end{align*}
Let $D_{i,t}'$ be an independent copy of $D_{i,t}$ and set $U_*^{(i)}:=U_{-i}+D_{i,t}'$. In the integrand, we replace $P_{jk}(U_{-i}+aD_{i,t})$ by $P_{jk}(U_*^{(i)})$, leaving $Q_{ijk}$ unchanged. Denote the resulting error by
\[
 r_{ijk}(a):=\E\Bigl[w_j\bigl\{P_{jk}(U_{-i}+aD_{i,t})-P_{jk}(U_*^{(i)})\bigr\}Q_{ijk}\Bigr].
\]
The pair $(w_j,U_*^{(i)})$ has the same law as $(w_j,U_*)$ and is independent of $D_{i,t}$. Thus, for each $j,k$,
\begin{align*}
 \sum_i\E\bigl[w_j P_{jk}(U_*^{(i)})Q_{ijk}\bigr]
 &=\E[w_j P_{jk}(U_*)]\,u_j^\top\Bigl(\sum_i\Sigma_{i,t}\Bigr)(u_j-u_k)\\
 &=(1-t)d_{jk}\E[w_j P_{jk}(U_*)].
\end{align*}
The resulting sum over $j,k$, including the factor $1/h$, is $(1-t)D$. Since $w_j$ depends only on $G$, Gaussian integration by parts in $G_0$ gives
\[
 \E\sum_j w_j\pi_j(U_*) u_j^\top(\sigma G_0)
 =\sigma^2\E\sum_j w_j u_j^\top\nabla\pi_j(U_*)=\sigma^2 D.
\]
Hence, since $\sigma^2=t/2$,
\[
 \E\sum_j w_j\pi_j(U_*) u_j^\top V=(1-\sigma^2)D+\mathrm{Err},\qquad
 \mathrm{Err}:=\frac1h\sum_{i=1}^n\sum_{j=1}^m\sum_{k=0}^m\int_0^1 r_{ijk}(a)\dd a.
\]

To bound $\mathrm{Err}$, note that $\|aD_{i,t}-D_{i,t}'\|_U\le4\delta$. As in the proof of \eqref{eq:hessian-stability}, each normalized weight changes by at most a factor $e^{8\delta/h}$, so
\[
 \bigl|P_{jk}(U_{-i}+aD_{i,t})-P_{jk}(U_*^{(i)})\bigr|
 \le (e^{16\delta/h}-1)P_{jk}(U_*^{(i)}).
\]
Using the same independence as above, we obtain
\[
 |r_{ijk}(a)|\le(e^{16\delta/h}-1)\E[w_j P_{jk}(U_*)]\,\E|Q_{ijk}|.
\]
Integrating over $a\in[0,1]$ and summing gives
\[
 |\mathrm{Err}|\le\frac1h\sum_{j=1}^m\sum_{k=0}^m\E[w_j P_{jk}(U_*)]\,
 (e^{16\delta/h}-1)\sum_i\E|Q_{ijk}|.
\]
By Cauchy--Schwarz and $\sum_i\Sigma_{i,t}=(1-t)I_r$,
\[
 \sum_i\E|Q_{ijk}|\le(1-t)\|u_j\|\|u_j-u_k\|\le\sqrt{2d_{jk}}.
\]
For $j\ne k$ we have $d_{jk}\ge c$, including $d_{j0}=1$. Since $h\ge A\delta/\eta$, we have $x:=16\delta/h\le\sqrt c/A\le\sqrt{c/128}$. Thus $x\le1/2$ and $128x^2\le c$, so $(e^x-1)\sqrt{2d_{jk}}\le2x\sqrt{2d_{jk}}\le d_{jk}/4$. For $j=k$ the error vanishes. Thus $|\mathrm{Err}|\le D/4$, and $1-\sigma^2\ge1/2$ gives $\E\sum_j w_j\pi_j(U_*) u_j^\top V\ge D/4$, as claimed.

To complete the bound on $D$, set
\[
 M:=\E\sum_j w_j\pi_j(U_*),\qquad
 S:=\E\sum_j\pi_j(U_*)\widetilde G_j\sinh(10\widetilde G_j/R_t).
\]
Using $u_j^\top V\le\|V\|_U$, we apply $xy\le e^x+y\log y$ to the preceding bound on $D$ with $x=K_0\|V\|_U/g_\Sigma$ and $y=w_j$. Since $\sum_{j=1}^m\pi_j(U_*)\le1$, we obtain
\begin{align*}
 D &\le \frac{4g_\Sigma}{K_0}\left(\E e^x+\E\sum_j\pi_j(U_*)w_j\log w_j\right)
 \le \frac{4g_\Sigma}{K_0}\left(C_{K_0}+\frac{10S}{R_t}\right).
\end{align*}
The second inequality uses \eqref{eq:exp-moment-v} and $(\cosh z)\log(\cosh z)\le z\sinh z$. The latter follows by applying $\log a\le a-1$ to $a=\cosh z/e^{\pm z}$, multiplying by $e^{\pm z}$ and adding.

To bound $S$, we integrate by parts in $G$. Since $|\sinh z|\le\cosh z$ and $u_j^\top\nabla\pi_j\ge0$, this gives $S\le10M/R_t+\sigma D$. Substituting the bound on $D$ and using $R_t\ge1$ and $\sigma g_\Sigma\le R_t$, we obtain
\[
 \frac{S}{R_t}\le 10M+\frac{4}{K_0}\left(C_{K_0}+\frac{10S}{R_t}\right).
\]
Since $K_0=100$, it follows that $S/R_t\le C+20M$. Also $M\le C_\alpha+\alpha S/R_t$ for every $\alpha>0$, by $\cosh(10x)\le C_\alpha+\alpha x\sinh(10x)$. Choosing $\alpha=1/80$ yields $S/R_t\lesssim1$ and hence $D\lesssim g_\Sigma$, completing the proof of \eqref{eq:weighted-facet}.

\emph{Step 3: Construction of subsets of the enlarged facets.}
We first bound the weighted Gaussian surface area of the enlarged polyhedron $P(\beta^*+\mathbf1/R_t)$. Put $\bar a:=a+(\sigma/R_t)\mathbf1$ and let $\bar W_j$ and $\bar\beta^*$ denote the corresponding logistic weights and random thresholds, respectively. Using the same exponential variables as in Subsection~\ref{sec:logistic-weights}, we have
\[
 \bar\beta_j^*
 =\frac{\bar a_j+h\log(\omega_j/\omega_0)-u_j^\top V}{\sigma}
 =\beta_j^*+\frac{1}{R_t}.
\]
Applying the coarea formula~\eqref{eq:facet-coarea} with thresholds $\bar a$ and test function $T_j(y):=\exp(10|u_j^\top y|/R_t)$, then averaging over $V$ and summing over $j$, we obtain
\begin{equation}\label{eq:enlarged-facet}
 \E\sum_j\int_{F_j(\beta^*+\mathbf1/R_t)}
 T_j(y)\ph(y)\dd S(y)
 =\frac{\sigma}{h}\E\sum_j\bar W_j(U_*)
 \exp\left(\frac{10|\widetilde G_j|}{R_t}\right)
 \le C\sigma g_\Sigma,
\end{equation}
where the inequality follows from \eqref{eq:weighted-facet}, which holds uniformly in the thresholds. To justify the coarea formula for $T_j$, we first apply it to $T_j\wedge N$ and then let $N\to\infty$ by monotone convergence.

For the comparison and summation below, fix $\beta^*$ and choose a displacement $e=e(J)$ with $\|e\|_\infty\le D_q$ for each list $J$. We will compare the integral over each displaced face with an integral over part of an enlarged facet. The comparison will hold for every such choice of displacements before averaging.

For $x\in F_J(\beta^*+e)$, we have $u_j^\top x=\beta_j^*+e_j$ for $j\in J$. We may therefore order the indices as $j_1,\ldots,j_q$ independently of $x$ so that
\[
 |u_{j_1}^\top x|=m_J(x)=\max_{j\in J}|\beta_j^*+e_j|\qquad\text{for every }x\in F_J(\beta^*+e).
\]
For $q=3$, choose $j_2$ so that
$\|\operatorname{Proj}_{u_{j_1}^\perp}u_{j_2}\|\ge
\|\operatorname{Proj}_{u_{j_1}^\perp}u_{j_3}\|$.
Break ties by index. Let $\nu_i$ be the Gram--Schmidt lengths in this order and $n_i$ the corresponding orthonormal vectors, with $n_1=u_{j_1}$. For $q\ge2$, the correlation gap gives $\nu_2\ge\eta$. For triples, the product of the lengths is invariant under permutations, so the original $\eta$-regularity and $\nu_1=1$ give
\[
 \nu_2\nu_3=\sqrt{\det\bigl((u_{j_a}^\top u_{j_b})_{a,b=1}^3\bigr)}\ge\eta^2.
\]
Since $\nu_2\le1$, we have $\nu_3\ge\eta^2$, although $\nu_3$ may fall below $\eta$ after reordering. Our choice of $j_2$ also gives
\begin{equation}\label{eq:triple-projection}
 \max\{\nu_3,|u_{j_3}^\top n_2|\}
 \le\|\operatorname{Proj}_{u_{j_1}^\perp}u_{j_3}\|\le\nu_2.
\end{equation}

With $\alpha=1/8$ and $0<a_0\le2^{-12}$, the following three inequalities hold
\begin{align}
 \frac{a_0}{128}+\frac{\alpha}{2\sqrt2}&<1,\label{eq:translation-facet}\\*
 1+a_0+4\alpha+8\alpha^2&\le2,\label{eq:translation-density}\\*
 4\left(\frac{\sqrt{a_0}}{\alpha}+\alpha\right)&\le1.\label{eq:translation-multiplicity}
\end{align}
We use these conditions, respectively, to identify the active constraint, compare the Gaussian densities, and bound the overlap of the translated sets. Put
\[
 r_i:=\frac{(\alpha\eta)^{i-1}}{R_t}\quad(2\le i\le q),
 \qquad \mathcal S_q:=\prod_{i=2}^q[r_i,2r_i].
\]
As in the proof of Lemma~\ref{lem:surface-measurability}, write each $x\in F_J(\beta^*+e)$ uniquely as
\[
 x=z_J(\beta^*+e)+v,\qquad v\in\ker \mathsf{U}_J.
\]
Define the linear map
\[
 L_J:\ker \mathsf{U}_J\times\R^{q-1}\to\R^r,\qquad
 L_J(v,s):=v+\sum_{i=2}^q s_i n_i.
\]
For $s=(s_2,\ldots,s_q)\in\mathcal S_q$, put
\begin{align*}
 y&:=z_J(\beta^*+e)+(R_t^{-1}-e_{j_1})u_{j_1}+L_J(v,s)
  =x+(R_t^{-1}-e_{j_1})u_{j_1}+\sum_{i=2}^q s_i n_i.
\end{align*}
For $q=1$, there are no $s$ variables. Let $\mathcal Y_J$ be the set of all such points $y$ as $x$ and $s$ vary. The domain of $L_J$ has dimension $(r-q)+(q-1)=r-1$. Since $n_2,\ldots,n_q$ are orthonormal and perpendicular to $\ker \mathsf{U}_J$, $L_J$ preserves inner products and hence satisfies $L_J^*L_J=I$, where $L_J^*$ is the adjoint of $L_J$ and $I$ is the identity map. Thus $L_J$ is injective and its Jacobian is $\sqrt{\det(L_J^*L_J)}=1$.

By construction, $u_{j_1}^\top y=\beta_{j_1}^*+R_t^{-1}$. For $\ell\ne j_1$, put $\rho=u_\ell^\top u_{j_1}$. Since $u_{j_1}$ and $n_i$ are orthonormal for $2\le i\le q$, Bessel's inequality gives $\rho^2+|u_\ell^\top n_i|^2\le\|u_\ell\|^2=1$. Combining the resulting bound $|u_\ell^\top n_i|\le\sqrt{1-\rho^2}$ with $\sum_{i=2}^q s_i\le4\alpha\eta/R_t$, we obtain
\[
 u_\ell^\top y\le\beta_\ell^*+\frac{\rho}{R_t}
             +2D_q+\frac{4\alpha\eta}{R_t}\sqrt{1-\rho^2}.
\]
Here $1-\rho\ge c=256\eta^2$ and $1+\rho\le2$, so
\[
 2a_0\eta^{q+1}+4\alpha\eta\sqrt{1-\rho^2}
 \le\left(\frac{a_0}{128}+\frac{\alpha}{2\sqrt2}\right)(1-\rho)<1-\rho,
\]
where the strict inequality follows from \eqref{eq:translation-facet}. Thus only the constraint indexed by $j_1$ is active at $y$, and $\mathcal Y_J\subseteq F_{j_1}(\bar\beta^*)$.

\emph{Step 4: Comparison of weighted surface integrals.}
For $x\in F_J(\beta^*+e)$ and $s\in\mathcal S_q$, let $y$ be the point constructed in Step~3.
To compare $\ph(x)$ and $\ph(y)$, write $\mu=m_J(x)$. The Gram--Schmidt decomposition gives, whenever the indicated vectors are present,
\[
 |n_2^\top x|\le\frac{2\mu}{\nu_2},
 \qquad
 |n_3^\top x|\le\frac{2\mu+|u_{j_3}^\top n_2|\,|n_2^\top x|}{\nu_3}
 \le\frac{4\mu}{\nu_3},
\]
where the last inequality follows by combining $|u_{j_3}^\top n_2|\le\nu_2$ from \eqref{eq:triple-projection} with the bound on $|n_2^\top x|$ above.
Using $\nu_2\ge\eta$ and $\nu_3\ge\eta^2$, we obtain
\[
 |x^\top(y-x)|\le(R_t^{-1}+D_q)\mu+\sum_{i=2}^q s_i|n_i^\top x|
 \le (1+a_0+4\alpha+8\alpha^2)\frac{\mu}{R_t}.
\]
By \eqref{eq:translation-density}, the last expression is at most $2\mu/R_t$. Since $\|y-x\|\le C/R_t$ and $R_t\ge1$, it follows that
\[
 \frac{\ph(x)}{\ph(y)}
 =\exp\bigl(x^\top(y-x)+\|y-x\|^2/2\bigr)\le C e^{2\mu/R_t}.
\]
Combining this with $(1+\mu)^k\le C R_t^k e^{\mu/R_t}$ and
$\mu\le |u_{j_1}^\top y|+C/R_t$ yields
\[
 (1+m_J(x))^k\ph(x)\le C R_t^k T_{j_1}(y)\ph(y).
\]
Since the left-hand side is independent of $s$, integrating it over $\mathcal S_q$ introduces the factor
\[
 \int_{\mathcal S_q}1\dd s
 =\prod_{i=2}^q\int_{r_i}^{2r_i}1\dd s_i
 =\prod_{i=2}^q r_i,
\]
where the empty product is understood to be $1$ when $q=1$. Thus, integrating over both $s$ and $x$, we obtain
\begin{equation}\label{eq:integral-comparison}
\begin{aligned}
 &\left(\prod_{i=2}^q r_i\right)
 \int_{F_J(\beta^*+e)}(1+m_J(x))^k\ph(x)\dd S(x)\\
 &\qquad\le C R_t^k\int_{F_J(\beta^*+e)}\int_{\mathcal S_q}
 T_{j_1}(y)\ph(y)\dd s\dd S(x)
 = C R_t^k\int_{\mathcal Y_J}T_{j_1}(y)\ph(y)\dd S(y).
\end{aligned}
\end{equation}
The last equality follows from translation invariance of Hausdorff measure, which gives $\dd S(x)=\dd S(v)$, and the fact that $L_J$ is injective with unit Jacobian.

\emph{Step 5: A multiplicity bound and summation.}
To sum \eqref{eq:integral-comparison} over $J$, we bound the number of lists $J$ for which a fixed point $y$ belongs to $\mathcal Y_J$. The unique active constraint at $y$ determines $j_1$. For $2\le i\le q$, fix the first $i-1$ indices of the reordered list. We call $J_{<i}:=(j_1,\ldots,j_{i-1})$ the \emph{prefix} and bound the number of possible choices for $j_i$ among lists with this prefix satisfying $y\in\mathcal Y_J$.

Since the displacement $e$ may vary with $J$, we use the original thresholds $\beta^*$ to define the common affine subspace $H_{<i}:=\{w\in\R^r:u_{j_h}^\top w=\beta_{j_h}^*\text{ for }1\le h<i\}$. For each such list $J$, let $e=e(J)$ denote the displacement chosen in Step~3. Let $(x,s)\in F_J(\beta^*+e)\times\mathcal S_q$ be the unique pair giving rise to $y$, and put $x':=\operatorname{Proj}_{H_{<i}}x$ and $y':=\operatorname{Proj}_{H_{<i}}y$. In particular, $y'$ depends only on $y$ and the prefix. Let $Q$ denote the orthogonal projection onto $\operatorname{span}\{u_{j_1},\ldots,u_{j_{i-1}}\}^{\perp}=\operatorname{span}\{n_1,\ldots,n_{i-1}\}^{\perp}$. Since $Q$ is the linear part of the orthogonal projection onto $H_{<i}$, we have
\begin{equation}\label{eq:prefix-projection}
 y'-x'=Q(y-x)=\sum_{h=i}^q s_h n_h.
\end{equation}

Unlike in Lemma~\ref{lem:short-tubes}, both $e_{j_1}$ and $e_{j_2}$ may be nonzero when $q=3$. For $i=2$, we have $x'-x=-e_{j_1}n_1$. For $i=3$, the Gram--Schmidt decomposition and the equalities $u_{j_h}^\top(x'-x)=-e_{j_h}$ for $h=1,2$ give
\[
 x'-x=-e_{j_1}n_1-\frac{e_{j_2}-(u_{j_2}^\top n_1)e_{j_1}}{\nu_2}n_2.
\]
Since $\|e\|_\infty\le D_q$, the coefficients of $n_1$ and $n_2$ have magnitudes at most $D_q$ and $2D_q/\nu_2$, respectively. Using $\nu_2\le1$, we obtain $\|x'-x\|\le E_i$, where $E_2:=D_q$ and $E_3:=3D_q/\nu_2$.

For each label $\ell$ with $Qu_\ell\ne0$, define $v_\ell:=Qu_\ell/\|Qu_\ell\|$ and $A_\ell(w):=(u_\ell^\top w-\beta_\ell^*-D_q-E_i)/\|Qu_\ell\|$.
Choose $\ell_*$ maximizing $A_\ell(y')$, breaking ties by index, and set $v_*:=v_{\ell_*}$. For fixed $q$, this direction depends only on $y$ and the prefix. For every $\ell\in[m]$ with $Qu_\ell\ne0$, we have $A_\ell(x')\le0$. Indeed, since $x\in F_J(\beta^*+e)$, we have $u_\ell^\top x'\le u_\ell^\top x+\|x'-x\|\le\beta_\ell^*+e_\ell+E_i\le\beta_\ell^*+D_q+E_i$. For $\ell=j_i$, we also have $A_{j_i}(x')\ge-2(D_q+E_i)/\nu_i$ since $u_{j_i}^\top x=\beta_{j_i}^*+e_{j_i}$ and $\|Qu_{j_i}\|=\nu_i$.

Writing $z:=\sum_{h>i}s_h n_h$, we obtain $y'-x'=s_i n_i+z$ from \eqref{eq:prefix-projection}. Since $Q$ is an orthogonal projection and $Q(y'-x')=y'-x'$, we have $u_\ell^\top(y'-x')=(Qu_\ell)^\top(y'-x')$. Hence $A_\ell(y')-A_\ell(x')=v_\ell^\top(s_i n_i+z)$ whenever $Qu_\ell\ne0$. By the Gram--Schmidt construction, $v_{j_i}=n_i$. Since $\ell_*$ maximizes $A_\ell(y')$, we obtain
\begin{align*}
 0&\le A_{\ell_*}(y')-A_{j_i}(y')
  =A_{\ell_*}(x')-A_{j_i}(x')+(v_*-n_i)^\top(s_i n_i+z)\\
  &\le\frac{2(D_q+E_i)}{\nu_i}
    -\frac{s_i}{2}\|n_i-v_*\|^2+\|z\|\,\|n_i-v_*\|.
\end{align*}
The last inequality uses the bounds at $x'$, the identity $1-v_*^\top n_i=\|n_i-v_*\|^2/2$ for unit vectors, and the Cauchy--Schwarz inequality.
Solving this quadratic inequality for $\|n_i-v_*\|$ and using $s_i\ge r_i$ yields
\[
 \nu_i\|n_i-v_*\|
 \le 2\sqrt{\frac{\nu_i(D_q+E_i)}{r_i}}+\frac{2\nu_i\|z\|}{r_i}
 \le
 \begin{cases}
 (2\sqrt{2a_0/\alpha}+4\alpha)\eta,&i=2,\\
 4\sqrt{a_0}\,\eta/\alpha,&i=3.
 \end{cases}
\]
For $i=2$ we used $\|z\|\le2\alpha\eta r_2$. For $i=3$ we have $z=0$ and $\nu_3(D_q+E_3)\le4D_q$ since $\nu_3\le\nu_2$. Since $\alpha<1$, both bounds are at most $4(\sqrt{a_0}/\alpha+\alpha)\eta$, which is at most $\eta$ by \eqref{eq:translation-multiplicity}.

Thus $u_{j_i}$ lies within $\eta$ of the common $i$-dimensional subspace $V_i^*:=\operatorname{span}\{u_{j_1},\ldots,u_{j_{i-1}},v_*\}$. Lemma~\ref{lem:normal-packing} with $\theta=\eta$ therefore gives at most $C\eta^{-(i-1)}$ possible choices for $j_i$.

Since $j_1$ is uniquely determined by $y$, multiplying these bounds over $i=2,\ldots,q$ gives at most $\prod_{i=2}^q C\eta^{-(i-1)}\lesssim\eta^{-q(q-1)/2}$ distinct reordered lists. Each reordered list corresponds to at most $q!$ original ordered lists. Since $q\le3$, we conclude that
\[
 \#\{J:y\in\mathcal Y_J\}\le C\eta^{-q(q-1)/2}.
\]

Recall that $\mathcal Y_J\subseteq F_{j_1}(\bar\beta^*)$ for each $J$. Grouping the lists $J$ by $j_1$ and applying the preceding multiplicity bound on each facet, we obtain for every choice of the displacements
\[
 \sum_J\int_{\mathcal Y_J}T_{j_1}(y)\ph(y)\dd S(y)
 \le C\eta^{-q(q-1)/2}\sum_j\int_{F_j(\bar\beta^*)}T_j(y)\ph(y)\dd S(y).
\]
We now sum \eqref{eq:integral-comparison} over $J$ and apply the preceding inequality. Since the resulting upper bound is independent of the displacements, we may take the supremum over $\|e\|_\infty\le D_q$ separately for each $J$ and then take expectations. Since $\prod_{i=2}^q r_i=(\alpha\eta)^{q(q-1)/2}R_t^{1-q}$, the enlarged facet estimate~\eqref{eq:enlarged-facet} bounds the left-hand side of \eqref{eq:local-tubes} by
\[
 \frac{C R_t^k\eta^{-q(q-1)/2}}{\prod_{i=2}^q r_i}\,\sigma g_\Sigma
 \le C\eta^{-q(q-1)}\sigma g_\Sigma R_t^{q+k-1},
\]
as claimed.
\end{proof}

For the rest of this subsection, fix $a_0=2^{-12}$ in $D_q$ and $D_\eta(\Lambda)$.

\begin{lemma}[The signed cubic term]\label{lem:local-cubic}
In the setting of Lemma~\ref{lem:local-tubes}, we have
\begin{equation}\label{eq:local-cubic}
 \bigl|\E D^3F(U_*):K_3\bigr|
 \le Cg_\Sigma\min\left\{\frac{B_3L}{\sigma^3},\,
 \frac{1}{\sigma^2}\left(\frac{\gamma_3R_t^2}{\eta^8}+\delta\right)\right\}
\end{equation}
uniformly in $0<t<1$ and $a\in\R^m$.
\end{lemma}

\begin{proof}
We first prove the bound involving $\gamma_3$ using Lemma~\ref{lem:local-tubes}. To avoid the term proportional to $b\sqrt L$ arising from the translations in Subsection~\ref{sec:shifted-derivative}, we pair the boundary contributions on each face of codimension three.

\emph{Step 1: Decomposition of the cubic term.}
We start from \eqref{eq:cubic-surface}, which holds with $\eps=0$ for $0<t<1$. Recall from Subsection~\ref{sec:logistic-weights} that $\beta^*$ is almost surely in general position.

On each facet or ridge $F$ in \eqref{eq:cubic-surface}, write $Q:=Q_F$ and $g=z_F+Qg$. For any $v\in T_F$, applying \eqref{eq:gaussian-divergence} to the constant field $X(g)=v$ gives
\[
 \operatorname{div}_F(v\ph(g))=-v^\top g\,\ph(g)=-v^\top Qg\,\ph(g).
\]
Applying the divergence theorem as in the proof of Lemma~\ref{lem:trace} and using that $v$ is arbitrary in $T_F$, we obtain
\[
 \int_F Qg\,\ph(g)\dd S(g)=-\sum_{H\subset\partial F}n_H\rho(H),
\]
where $H$ runs over the relative facets of $F$ and $n_H:=n_{F,H}$.

On $F_j$ we have $u_j^\top g=\beta_j^*$, so $g=\beta_j^*u_j+Qg$. Since $Q_{F_j}=I-u_ju_j^\top$, \eqref{eq:relative-normal} gives $n_{F_j,F_{jk}}=(u_k-\rho_{jk}u_j)/s_{jk}=v_{k\mid j}$ at the ridge $F_{jk}$. Applying the preceding integral identity to the two integrals in \eqref{eq:cubic-surface} therefore gives
\begin{equation}\label{eq:cubic-decomposition}
 \sigma^3\E D^3F(U_*):K_3
 =\mathrm{I}+\mathrm{II}+\mathrm{III}-\mathrm{IV},
\end{equation}
where
\[
\begin{aligned}
 \mathrm{I}
 &:=\E\sum_j \bigl(1-(\beta_j^*)^2\bigr)K_3[u_j,u_j,u_j]\rho(F_j),\\
 \mathrm{II}
 &:=\E\sum_{(j,k)\in\cD}\beta_j^* K_3[u_j,u_j,v_{k\mid j}]\rho(F_{jk}),\\
 \mathrm{III}
 &:=\E\sum_{(j,k)\in\cD}K_3[u_j,v_{k\mid j},z_{F_{jk}}]\rho(F_{jk}),\\
 \mathrm{IV}
 &:=\E\sum_{(j,k)\in\cD}\sum_{H\subset\partial F_{jk}}
 K_3[u_j,v_{k\mid j},n_{F_{jk},H}]\rho(H).
\end{aligned}
\]
All faces are evaluated at $\beta^*$, and empty faces are omitted. Here, as in the proof of Lemma~\ref{lem:trace}, we write $n_{F,H}$ for $n_H$ to indicate the parent face. The facet integral in \eqref{eq:cubic-surface} gives $\mathrm{I}+\mathrm{II}$, with the two minus signs cancelling in the boundary term $\mathrm{II}$. The ridge integral gives $\mathrm{III}-\mathrm{IV}$.

\emph{Step 2: Bounds for $\mathrm{I}$, $\mathrm{II}$ and $\mathrm{III}$.}
Recall that $u_\ell^\top g=\beta_\ell^*$ for every $g\in F_J(\beta^*)$ and $\ell\in J$, so $m_J(g)=\|\beta_J^*\|_\infty$ is constant on the face. In $\mathrm{I}$, the absolute value of the coefficient of $\rho(F_j)$ is at most $\gamma_3(1+|\beta_j^*|)^2=\gamma_3(1+m_{(j)}(g))^2$ for $g\in F_j$.

For $\mathrm{II}$ and $\mathrm{III}$, fix a ridge $F=F_{jk}$ and write $J=(j,k)$. For every $g\in F$,
\[
 v_{k\mid j}^\top g
 =\frac{u_k^\top g-\rho_{jk}u_j^\top g}{s_{jk}}
 =\frac{\beta_k^*-\rho_{jk}\beta_j^*}{s_{jk}}.
\]
By \eqref{eq:gs-coefficients}, the sum of the absolute coefficients of $v_{k\mid j}$ in $u_j,u_k$ is at most $C/\eta$. Thus $|v_{k\mid j}^\top g|\le C m_J(g)/\eta$ on $F$, and the corresponding sum for $z_F=\beta_j^*u_j+(v_{k\mid j}^\top g)v_{k\mid j}$ is at most $C m_J(g)/\eta^2$. It follows that
\[
 |\beta_j^* K_3[u_j,u_j,v_{k\mid j}]|\le C\gamma_3 m_J(g)/\eta,\qquad
 |K_3[u_j,v_{k\mid j},z_F]|\le C\gamma_3 m_J(g)/\eta^3.
\]
Using $\rho(F)=\int_F\ph(g)\dd S(g)$ and $m_J(g)\le 1+m_J(g)$ on the ridges, we obtain
\[
\begin{aligned}
 |\mathrm{I}|
 &\le \gamma_3\E\sum_j\int_{F_j}(1+m_{(j)}(g))^2\ph(g)\dd S(g)
 \le C\sigma g_\Sigma R_t^2\gamma_3,\\
 |\mathrm{II}|
 &\le \frac{C\gamma_3}{\eta}\E\sum_{J\in\cD}\int_{F_J}(1+m_J(g))\ph(g)\dd S(g)
 \le C\sigma g_\Sigma R_t^2\gamma_3/\eta^3,\\
 |\mathrm{III}|
 &\le \frac{C\gamma_3}{\eta^3}\E\sum_{J\in\cD}\int_{F_J}(1+m_J(g))\ph(g)\dd S(g)
 \le C\sigma g_\Sigma R_t^2\gamma_3/\eta^5.
\end{aligned}
\]
Here, in the second inequality for each term, we applied \eqref{eq:local-tubes} at $e=0$ with $(q,k)=(1,2)$ for $\mathrm{I}$ and $(q,k)=(2,1)$ for $\mathrm{II}$ and $\mathrm{III}$. Summing these bounds gives
\[
 |\mathrm{I}|+|\mathrm{II}|+|\mathrm{III}|
 \le C\sigma g_\Sigma R_t^2\gamma_3/\eta^5.
\]

\emph{Step 3: Pairing the boundary contributions and bounding $\mathrm{IV}_{\ge\eta}$.}
By general position, exactly three constraints are active in the relative interior of each face of codimension three. Each of the six orderings of their indices contributes once to $\mathrm{IV}$. For each choice of the first index, we pair the two orderings that start with it.

We use the notation for the second Gram--Schmidt lengths and vectors from \eqref{eq:gs-coefficients}. Let $\mathcal J=\mathcal J(\beta^*)$ consist of the ordered triples $J=(j,k,\ell)\in[m]^3$ of distinct indices defining a nonempty face $F_J$ of codimension three and satisfying
\[
 s_{jk}>s_{j\ell}\qquad\text{or}\qquad
 s_{jk}=s_{j\ell}\ \text{ and }\ k<\ell.
\]
Each pair has exactly one representative in $\mathcal J$. For $J=(j,k,\ell)\in\mathcal J$, let $H:=F_J$ and set
\[
\begin{aligned}
 B_J&:=K_3[u_j,v_{k\mid j},n_{F_{jk},H}]
       +K_3[u_j,v_{\ell\mid j},n_{F_{j\ell},H}],\\
 \nu_J&:=\operatorname{dist}(u_\ell,\operatorname{span}\{u_j,u_k\}).
\end{aligned}
\]
Grouping the pairs by the third Gram--Schmidt length $\nu_J$ of their representatives gives
\[
\begin{aligned}
 \mathrm{IV}
 &=\E\sum_{J\in\mathcal J}B_J\rho(F_J)\\
 &=\E\sum_{\substack{J\in\mathcal J\\ \nu_J\ge\eta}}B_J\rho(F_J)
   +\E\sum_{\substack{J\in\mathcal J\\ \nu_J<\eta}}B_J\rho(F_J)\\
 &=:\mathrm{IV}_{\ge\eta}+\mathrm{IV}_{<\eta}.
\end{aligned}
\]

Fix $J=(j,k,\ell)\in\mathcal J$ and write $\nu:=\nu_J$. Put $F:=F_{jk}$ and $a:=v_{k\mid j}^\top v_{\ell\mid j}$. Since $u_j$ and $v_{k\mid j}$ form an orthonormal basis of the normal space of $F$, we have $Q_F=I-u_ju_j^\top-v_{k\mid j}v_{k\mid j}^\top$. Using $u_\ell=\rho_{j\ell}u_j+s_{j\ell}v_{\ell\mid j}$, we obtain
\[
 Q_Fu_\ell=s_{j\ell}Q_Fv_{\ell\mid j}
 =s_{j\ell}(v_{\ell\mid j}-a v_{k\mid j}).
\]
Thus $\nu=\|Q_Fu_\ell\|=s_{j\ell}\tau$, where $\tau:=\sqrt{1-a^2}>0$ by general position. Interchanging $k$ and $\ell$ leaves $a$ and $\tau$ unchanged. Let $\mathbf n$ denote the third Gram--Schmidt unit vector for $(u_j,u_k,u_\ell)$. Applying \eqref{eq:relative-normal} to the two orderings gives
\[
 \mathbf n=n_{F_{jk},H}=\frac{v_{\ell\mid j}-a v_{k\mid j}}{\tau},\qquad
 n_{F_{j\ell},H}=\frac{v_{k\mid j}-a v_{\ell\mid j}}{\tau}.
\]
Hence $v_{\ell\mid j}=a v_{k\mid j}+\tau \mathbf n$ and $n_{F_{j\ell},H}=\tau v_{k\mid j}-a \mathbf n$. By \eqref{eq:gs-coefficients}, the sums of the absolute coefficients of $v_{k\mid j}$ and $v_{\ell\mid j}$ in $u_j,u_k,u_\ell$ are at most $2/s_{jk}$ and $2/s_{j\ell}$, respectively. Thus the corresponding sum for $\nu \mathbf n=s_{j\ell}(v_{\ell\mid j}-a v_{k\mid j})$ is at most $2+2|a|s_{j\ell}/s_{jk}\le4$.

We first bound $\mathrm{IV}_{\ge\eta}$. In this sum, $\eta\le\nu\le s_{j\ell}\le s_{jk}$ and the third Gram--Schmidt length for $(j,\ell,k)$ is $s_{jk}\tau\ge\nu$, so both orderings are $\eta$-regular. The sum of the absolute coefficients of $\mathbf n$ in $u_j,u_k,u_\ell$ is at most $4/\nu\le4/\eta$, and the identity $n_{F_{j\ell},H}=\tau v_{k\mid j}-a \mathbf n$ gives the bound $C/\eta$ for the other normal as well. Trilinearity of $K_3$ and the definition of $\gamma_3$ therefore give the separate bounds
\[
 |K_3[u_j,v_{k\mid j},\mathbf n]|\le C\gamma_3/\eta^2,\qquad
 |K_3[u_j,v_{\ell\mid j},n_{F_{j\ell},H}]|\le C\gamma_3/\eta^2.
\]
Extending the sum of these bounds to all $\eta$-regular lists $J'$ of length three and applying \eqref{eq:local-tubes} at $e=0$ with $(q,k)=(3,0)$, we obtain
\[
 |\mathrm{IV}_{\ge\eta}|
 \le \frac{C\gamma_3}{\eta^2}\E\sum_{J'}\rho(F_{J'}(\beta^*))
 \le \frac{C\sigma g_\Sigma R_t^2\gamma_3}{\eta^8}.
\]

\emph{Step 4: Bound for $\mathrm{IV}_{<\eta}$.}
For $\nu<\eta$, the same argument gives only $|K_3[u_j,v_{k\mid j},\mathbf n]|\le C\gamma_3/(s_{jk}\nu)$, which deteriorates as $\nu$ decreases. To exploit cancellation, we combine the two terms in $B_J$ before taking absolute values. Substituting the expressions for $v_{\ell\mid j}$ and $n_{F_{j\ell},H}$ above and using the symmetry of $K_3$ and $1-a^2=\tau^2$, we obtain
\[
 B_J=a\tau\bigl\{K_3[u_j,v_{k\mid j},v_{k\mid j}]-K_3[u_j,\mathbf n,\mathbf n]\bigr\}
     +2\tau^2K_3[u_j,v_{k\mid j},\mathbf n].
\]
For the first and third terms on the right, we use the coefficient bounds above, $|a|\le1$, $\tau=\nu/s_{j\ell}\le1$ and $s_{jk}\ge s_{j\ell}\ge16\eta$ to obtain
\[
\begin{aligned}
 |a|\tau|K_3[u_j,v_{k\mid j},v_{k\mid j}]|
 &\le \frac{4\gamma_3}{s_{jk}^2}
 \le \frac{C\gamma_3}{\eta^2},\\
 2\tau^2|K_3[u_j,v_{k\mid j},\mathbf n]|
 &\le C\gamma_3\left(\frac{\nu}{s_{j\ell}}\right)^2\frac{1}{s_{jk}\nu}
 \le \frac{C\gamma_3}{s_{jk}s_{j\ell}}
 \le \frac{C\gamma_3}{\eta^2}.
\end{aligned}
\]
Write $\rho_F^*:=\sup_{\|e\|_\infty\le D_2}\rho(F_{jk}(\beta^*+e))$. Applying Lemma~\ref{lem:slab} with $D=D_2$ to $D_2\mathbf n$ gives $D_2\rho(H)\le C\rho_F^*$. Combining this with the bounds for the first and third terms gives
\begin{equation}\label{eq:cubic-pair-first-third}
\begin{aligned}
 &\left|a\tau K_3[u_j,v_{k\mid j},v_{k\mid j}]
 +2\tau^2K_3[u_j,v_{k\mid j},\mathbf n]\right|\rho(H)
 \le \frac{C\gamma_3}{\eta^2}\rho(H)
 \le \frac{C\gamma_3}{\eta^2D_2}\rho_F^*.
\end{aligned}
\end{equation}

For the second term, the same coefficient bounds give only $|a|\tau|K_3[u_j,\mathbf n,\mathbf n]|\le C\gamma_3/(s_{j\ell}\nu)$, which still grows as $\nu$ decreases. To bound this term after multiplication by $\rho(H)$, put $\lambda:=\eta D_2/8$ and define
\[
 N(v_0):=\inf_{v_0=r'+\mathsf U^\top\mathbf c}(\|r'\|+\lambda\|\mathbf c\|_1)
 =\max_{\|w\|\le1,\,\|\mathsf Uw\|_\infty\le\lambda}v_0^\top w,
\]
where $r'\in\R^r$ and $\mathbf c\in\R^m$. To verify the second equality, let $B_2^r$ denote the closed Euclidean unit ball in $\R^r$. Since $\mathsf U^\top\mathbf c=\sum_{i=1}^m c_i u_i$, we have
\[
 B:=\{r'+\mathsf U^\top\mathbf c:\|r'\|+\lambda\|\mathbf c\|_1\le1\}
 =\operatorname{conv}\bigl(B_2^r\cup\{\pm u_i/\lambda:1\le i\le m\}\bigr).
\]
Its polar is
\[
 B^\circ:=\{w:x^\top w\le1\text{ for all }x\in B\}
 =\{w:\|w\|\le1,\ \|\mathsf Uw\|_\infty\le\lambda\}.
\]
Rescaling the decomposition of $v_0$ shows that $N$ is the gauge function of $B$. Since $B$ is a closed convex set containing the origin, $N$ is also the support function of $B^\circ$ by \cite[Theorem~14.5, p.~125]{Rockafellar70}. Hence
\[
 N(v_0)=\inf\{s>0:v_0\in sB\}
 =\sup_{w\in B^\circ}v_0^\top w
 =\max_{w\in B^\circ}v_0^\top w,
\]
where the last equality holds because $B^\circ$ is compact.

We claim that
\[
 \nu|K_3[u_j,\mathbf n,\mathbf n]|\le C(\gamma_3/\lambda+\delta\lambda)N(\mathbf n).
\]
To see this, fix a decomposition $\mathbf n=r'+v_{\mathbf c}$ with $v_{\mathbf c}:=\mathsf U^\top\mathbf c$. If $\|\mathbf c\|_1\ge1/\nu$ or $\|r'\|\ge\lambda/\nu$, then $\|r'\|+\lambda\|\mathbf c\|_1\ge\lambda/\nu$. Since the sum of the absolute coefficients of $\nu \mathbf n$ is at most four, we have $\nu|K_3[u_j,\mathbf n,\mathbf n]|\le C\gamma_3/\nu$, which gives the desired bound for this decomposition. Otherwise, expand
\[
 K_3[u_j,\mathbf n,\mathbf n]=2K_3[u_j,v_{\mathbf c},\mathbf n]-K_3[u_j,v_{\mathbf c},v_{\mathbf c}]+K_3[u_j,r',r'].
\]
After multiplication by $\nu$, the first two terms contribute at most $C\gamma_3(\|\mathbf c\|_1+\nu\|\mathbf c\|_1^2)\le C\gamma_3\|\mathbf c\|_1$ by the coefficient bound for $\nu \mathbf n$ and $\nu\|\mathbf c\|_1<1$. For the last term, we use $|u_j^\top\zeta_i^0|\le\delta$ and $\sum_i\E[\zeta_i^0(\zeta_i^0)^\top]=I_r$ to obtain
\[
 |K_3[u_j,r',r']|
 =\left|\sum_i\E\bigl[(u_j^\top\zeta_i^0)((\zeta_i^0)^\top r')^2\bigr]\right|
 \le\delta\sum_i\E\bigl[((\zeta_i^0)^\top r')^2\bigr]
 =\delta\|r'\|^2.
\]
Since $\nu\|r'\|<\lambda$, it follows that $\nu|K_3[u_j,r',r']|\le\nu\delta\|r'\|^2\le\delta\lambda\|r'\|$. Taking the infimum over all decompositions proves the claim.

Let $w_*$ attain the maximum defining $N(\mathbf n)$ and let $w:=Q_Fw_*$ be its orthogonal projection onto $T_F=\operatorname{span}\{u_j,u_k\}^\perp$. Since $\|\mathsf Uw_*\|_\infty\le\lambda$, both $|u_j^\top w_*|$ and $|u_k^\top w_*|$ are at most $\lambda$. By \eqref{eq:gs-coefficients}, $|v_{k\mid j}^\top w_*|\le(1+|\rho_{jk}|)\lambda/s_{jk}\le2\lambda/s_{jk}$. Thus
\[
 \|w_*-w\|\le |u_j^\top w_*|+|v_{k\mid j}^\top w_*|
 \le\lambda+\frac{2\lambda}{s_{jk}}\le\frac{4\lambda}{s_{jk}}.
\]
Since $\mathbf n\in T_F$, we have $\mathbf n^\top(w_*-w)=0$ and hence $\mathbf n^\top w=\mathbf n^\top w_*=N(\mathbf n)$.
Moreover, $\|w\|\le\|w_*\|\le1$ and $\|\mathsf Uw\|_\infty\le\|\mathsf Uw_*\|_\infty+\|w_*-w\|\le\lambda+4\lambda/s_{jk}\le D_2$ since $s_{jk}\ge16\eta$. Applying Lemma~\ref{lem:slab} with $D=D_2$ to $w$ gives
\[
 N(\mathbf n)\rho(H)\le C\rho_F^*.
\]
Combining this inequality with $|a|\tau\le\nu/s_{j\ell}$ and our bound for $\nu|K_3[u_j,\mathbf n,\mathbf n]|$ gives
\begin{equation}\label{eq:cubic-pair-second}
 |a|\tau|K_3[u_j,\mathbf n,\mathbf n]|\rho(H)
 \le \frac{C(\gamma_3/\lambda+\delta\lambda)}{s_{j\ell}}N(\mathbf n)\rho(H)
 \le \frac{C(\gamma_3/\lambda+\delta\lambda)}{\eta}\rho_F^*.
\end{equation}

For each fixed parent ridge $F_{jk}$, Lemma~\ref{lem:normal-packing} with $\theta=\eta$ gives at most $C/\eta$ choices of $\ell$ for which $J=(j,k,\ell)\in\mathcal J$ and $\nu_J<\eta$. Adding the bounds in \eqref{eq:cubic-pair-first-third} and \eqref{eq:cubic-pair-second} gives an upper bound for $|B_J|\rho(F_J)$. Summing this bound over these choices of $\ell$ and applying \eqref{eq:local-tubes} to the parent ridges with $(q,k)=(2,0)$, we obtain
\[
\begin{aligned}
 |\mathrm{IV}_{<\eta}|
 &\le C\frac{\sigma g_\Sigma R_t}{\eta^3}
 \left\{\frac{\gamma_3/\lambda+\delta\lambda}{\eta}
             +\frac{\gamma_3}{\eta^2 D_2}\right\}
 \le C\sigma g_\Sigma\left(\frac{\gamma_3 R_t^2}{\eta^8}+\delta\right).
\end{aligned}
\]
Substituting the bounds for $\mathrm{I}$, $\mathrm{II}$, $\mathrm{III}$, $\mathrm{IV}_{\ge\eta}$ and $\mathrm{IV}_{<\eta}$ into \eqref{eq:cubic-decomposition} gives
\[
 \sigma^3\bigl|\E D^3F(U_*):K_3\bigr|
 \le C\sigma g_\Sigma\left(\frac{\gamma_3 R_t^2}{\eta^8}+\delta\right).
\]
Dividing by $\sigma^3$ gives the second bound in \eqref{eq:local-cubic}.

\emph{Step 5: The alternative bound involving $B_3$.}
Recall that $V=D_t+\sigma G_0$, where $D_t$ is the retained sum in Subsection~\ref{sec:relative-proof}. By \cite[Lemma~1, (15)]{CCKK26unr} applied to $G_0$ with the independent shift $D_t/\sigma$,
\[
 \Prb\{V/\sigma\in P(a+s\mathbf1)\setminus P(a-s\mathbf1)\}
 \le 2s g_\Sigma,\qquad a\in\R^m,\quad s>0.
\]
Hence $V/\sigma$ satisfies \cite[(B.3)]{CCKK26unr} with coefficient $1+g_\Sigma\lesssim g_\Sigma$ and any $\delta'>0$ in place of $\delta$. Taking $\delta':=\min\{h/\sigma,1/\sqrt L\}$ ensures that $\delta'\sqrt L\le1$ and $\delta'\le h/\sigma$. We can therefore apply \cite[Lemma~B.4, (B.32)]{CCKK26unr} with $k=1$, base $V/\sigma$, Gaussian scale $1$, thresholds $a/\sigma$ and bandwidth $h/\sigma$. These choices leave the face weights $W_j(U_*)$ unchanged since
\[
 \frac{u_j^\top(V/\sigma+G)-a_j/\sigma}{h/\sigma}
 =\frac{u_j^\top U_*-a_j}{h}.
\]
Conditioning on $V$, we apply \eqref{h3:eq:gaussian-ibp} with $q=3$, $f=F$ and $x=V$. Substituting $\nabla F=-h^{-1}\sum_j u_j W_j$, contracting with the symmetric tensor $K_3$ and averaging over $V$ gives
\[
 \E D^3F(U_*):K_3
 =-\frac{1}{h\sigma^2}\E_V\sum_j
 \tr\!\left(K_3[u_j,\cdot,\cdot]\,\E_G\bigl[(GG^\top-I_r)W_j(U_*)\bigr]\right).
\]
As in Subsection~\ref{sec:relative-proof}, $\|K_3[u_j,\cdot,\cdot]\|_{\op}\le B_3$. Applying duality between the operator and nuclear norms and then the matrix estimate in \cite[(B.32)]{CCKK26unr}, we obtain
\[
 \bigl|\E D^3F(U_*):K_3\bigr|
 \le \frac{B_3}{h\sigma^2}\E_V\sum_j
 \left\|\E_G\bigl[(GG^\top-I_r)W_j(U_*)\bigr]\right\|_*
 \le \frac{CB_3 g_\Sigma L}{\sigma^3},
\]
where the sum of nuclear norms averaged over $V$ is at most $C(h/\sigma)g_\Sigma L$. This proves the first bound in \eqref{eq:local-cubic}.
\end{proof}

\begin{proof}[Proof of Theorem~\ref{th:local}]
We first justify the two restrictions on $\delta$ used in Lemmas~\ref{lem:local-tubes} and~\ref{lem:local-cubic}. If $\delta L>g_\Sigma$, then $\delta g_\Sigma/c^{17/6}\ge \delta g_\Sigma/c\ge g_\Sigma^2/(cL)\gtrsim1$ by \eqref{eq:width-gap-product}. If $\delta g_\Sigma>1/(100\pi)$, the same envelope term is again bounded below by a positive absolute constant. In either case the trivial bound $1$ suffices. We may therefore assume $\delta L\le g_\Sigma$ and $\delta g_\Sigma\le1/(100\pi)$.

Fix $A=\sqrt{128}$ and take $h=16A c^{-11/6}\delta$. Since $0<c\le1$, we have $h\ge16A\delta/\sqrt c=A\delta/\eta$. As in Subsection~\ref{sec:relative-proof}, $\delta L\le g_\Sigma$ gives $\E\|W\|_\infty\lesssim g_\Sigma$. Since $h\ge\delta$ and $c_+\ge c$, Step~2 of Subsection~\ref{sec:one-sided-proof} bounds the endpoint smoothing error by $Chg_\Sigma/c$.

For the fourth-order remainder, we claim that
\begin{equation}\label{eq:local-fourth}
 |R_4(t)|\le Cg_\Sigma\min\left\{\frac{b^2}{h^3},\,
                   \frac{R_t d_\eta(R_t)^2}{\eta^4\sigma^3}\right\}.
\end{equation}
The first bound follows directly from \eqref{eq:direct-fourth} with $\eps=0$. For the second, take $\Lambda=R_t$. Since $D_\eta(R_t)=a_0\eta^4/R_t\le D_q$ for $q\le3$, Lemma~\ref{lem:local-tubes} with $k=\varpi$ gives \eqref{eq:surface-assumption} for $\beta^*$ with an absolute $C_0$. Lemma~\ref{lem:fourth-surface} now gives the second bound in \eqref{eq:local-fourth}.

Put $\alpha_0=\delta g_\Sigma\le1$. By \eqref{eq:local-fourth} and $b\le\delta$,
\[
 |R_4(t)|\le Cg_\Sigma\min\left\{
 \frac{b^2}{h^3},\,
 \frac{\delta^2}{c^7t^{3/2}}+
 \frac{\delta^2g_\Sigma}{c^2t}+
 \frac{b^2g_\Sigma^3}{c^7}\right\}.
\]
Here we used $R_t^3\lesssim1+\sigma^3g_\Sigma^3$ and $b^2\le\delta^2$. We can apply the direct bound separately to each summand of the second entry since $\min(x,\sum_i y_i)\le\sum_i\min(x,y_i)$ for $x,y_i\ge0$. For the $t^{-3/2}$ term, integrating the smaller of this term and $\delta^2/h^3$ as in Subsection~\ref{sec:constants} costs at most $Cc^{-14/3}\delta^2g_\Sigma/h$, since extending the integral to $(0,\infty)$ and splitting at $t_*=h^2c^{-14/3}$ gives $t_*/h^3+2c^{-7}/\sqrt{t_*}=3c^{-14/3}/h$.

For the $t^{-1}$ term, use the direct bound up to $t=\alpha_0^3$ and integrate $t^{-1}$ thereafter. The first interval contributes at most $Cg_\Sigma b^2\alpha_0^3/h^3\le Cb^2g_\Sigma^4$ and the second at most $C\alpha_0^2c^{-2}\log(1/\alpha_0)$. Including the last term and using $b^2=\gamma_4$, we obtain
\[
 \int_0^1 |R_4(t)|\dd t
 \le C\left\{\frac{\delta g_\Sigma}{c^{17/6}}+
 \frac{\alpha_0^2}{c^2}\log(1/\alpha_0)+
 \frac{\gamma_4 g_\Sigma^4}{c^7}\right\}.
\]
Since $\alpha_0^2\log(1/\alpha_0)\le\alpha_0$ and $c\le1$, the first term absorbs the middle one. Our choice of $h$ balances $c^{-14/3}\delta^2/h$ with the endpoint factor $h/c$, both of order $\delta c^{-17/6}$.

If $\gamma_3=0$, then $K_3=0$ by Subsection~\ref{sec:moment-interpolation}, so the cubic term vanishes. For $\gamma_3>0$, we integrate the two bounds in Lemma~\ref{lem:local-cubic} separately and take the smaller result. Using $t/\sigma^3=2^{3/2}t^{-1/2}$, $t/\sigma^2=2$, $R_t\lesssim g_\Sigma$ and $\eta=\sqrt c/16$, we obtain in either case
\[
 \frac13\int_0^1 t\bigl|\E D^3F(U_*):K_3\bigr|\dd t
 \le Cg_\Sigma\min\left\{B_3L,\,\frac{\gamma_3g_\Sigma^2}{c^4}+\delta\right\}.
\]
Both terms in \eqref{eq:der} are thus integrable. Integrating first on compact subintervals of $(0,1)$ and using continuity of the endpoint expectations gives
\[
 \bigl|\E F(Y_1)-\E F(Y_0)\bigr|
 \le \frac13\int_0^1 t\bigl|\E D^3F(U_*):K_3\bigr|\dd t
     +\int_0^1|R_4(t)|\dd t.
\]
Since $UY_0=W$ and $UY_1$ has the law of $G_\Sigma$, we combine these bounds with the endpoint smoothing error. Using $\min\{x,y+\delta\}\le\min\{x,y\}+\delta$ and absorbing $g_\Sigma\delta$ into $g_\Sigma\delta/c^{17/6}$ gives \eqref{eq:width-linear}.
\end{proof}

\subsection{Matching both terms with independent signs}\label{sec:sharp-signs}

\begin{proof}[Proof of Corollary~\ref{cor:sharp-local}]
For the upper bound take $\delta=B/\sqrt n$ in \eqref{eq:fixed-local}.
The variance normalization gives $\gamma_4\le\delta^2$ and the cubic term
vanishes. We prove the converse by comparing each lattice mass above a
threshold with the Gaussian probability of the interval immediately to
its left. At a lattice threshold the two sources of error have the same sign.

\emph{The scalar comparison.}
Let $S_m=m^{-1/2}\sum_{i=1}^m\epsilon_i$ for independent fair signs,
write $d=2/\sqrt m$ for the lattice spacing, and let $\phi$ and
$\bar\Phi$ denote the standard normal density and upper tail. We claim
that there are absolute constants $a_1>0$ and $m_0$ such that, for
$m\ge m_0$ and every lattice point $x\ge1$,
\begin{equation}\label{eq:sign-tail}
 \Prb(S_m>x)\le
 \bar\Phi(x)\exp\{-a_1(x/\sqrt m+x^4/m)\}.
\end{equation}
The strict inequality in the event excludes the mass at $x$. We may take $m_0=384^2$ and $a_1=1/24$.

For a lattice point $1\le y<\sqrt m$, put $v=y/\sqrt m$. Applying
Stirling's inequalities \cite{Robbins55} to the binomial mass at
$m(1+v)/2$ gives
\begin{align*}
 \log\frac{\Prb(S_m=y)}{d\phi(y)}
 &\le \frac{1}{12m}-\frac12\log(1-v^2)
        -m\{I(v)-v^2/2\},\\
 I(v)&:=\tfrac12\{(1+v)\log(1+v)+(1-v)\log(1-v)\}.
\end{align*}
The derivative of $\log((1+v)/(1-v))-2v-2v^3/3$ is $2v^4/(1-v^2)\ge0$. Integrating the resulting bound for $I'(v)$ gives $I(v)\ge v^2/2+v^4/12$. For $v\le1/2$,
\[
 -\tfrac12\log(1-v^2)\le v^2\le6/m+mv^4/24,
\]
where the second inequality follows by squaring $mv^2-12$. For $1/2<v<1$ the lattice gives $1-v^2\ge1/m$, so the prefactor in the logarithm is at most $\tfrac12\log m\le\sqrt m\le m/384\le mv^4/24$. At $y=\sqrt m$ the mass is $2^{-m}$, and the log ratio is
\[
 -m\log2+m/2+\tfrac12\log(\pi m/2)\le -m/24
\]
since $\log2\ge7/12$ and $\tfrac12\log(\pi m/2)\le\sqrt{2m}\le m/24$. Thus for every lattice site $y\ge1$,
\[
 \Prb(S_m=y)\le d\phi(y)\exp\{7/m-y^4/(24m)\}.
\]
The Gaussian mass of the preceding interval satisfies, by Jensen's inequality,
\[
 \frac{\int_{y-d}^{y}\phi(z)\dd z}{d\phi(y)}
   =\frac1d\int_0^d \exp(ys-s^2/2)\dd s
   \ge \exp(yd/2-d^2/6).
\]
For $y\ge1$, the term $yd/2=y/\sqrt m$ absorbs $7/m+d^2/6$ with at
least $y/(2\sqrt m)$ to spare once $m$ is large enough. Sum over
$y=x+d,x+2d,\ldots,\sqrt m$. The intervals partition $(x,\sqrt m]$,
which proves \eqref{eq:sign-tail}.

\emph{Passing to the maximum.}
First suppose $m\ge m_0$ and $L\le\sqrt m$. Choose $z$ so that
$p\bar\Phi(z)=1/8$, and let $x$ be the least lattice point at or above $z$.
Since $\bar\Phi(1)>1/8$, we have $z>1$. Mills' inequalities give $z\asymp\sqrt L$, and $z\le\sqrt{2\log(8p)}\le2m^{1/4}$ in this range. Hence $0\le x-z<d$ and $x<\sqrt m$. Mills' inequalities give
$\phi(u)/\bar\Phi(u)\le u+1/u$ for $u>0$. Integrating this inequality
from $z$ to $x$ shows that $p\bar\Phi(x)\asymp1$, since $d\sqrt L$
is bounded. Put $q=\bar\Phi(x)$ and $q_m=\Prb(S_m>x)$. At the rectangle
$(-\infty,x]^p$, independence and \eqref{eq:sign-tail} give
\begin{align*}
 (1-q_m)^p-(1-q)^p
 &\ge p(1-q)^{p-1}(q-q_m)\\
 &\ge p(1-q)^{p-1}q
    \left[1-\exp\{-a_1(x/\sqrt m+x^4/m)\}\right]\\
 &\gtrsim \min\{1,\sqrt{L/m}+L^2/m\}.
\end{align*}
Here $(1-q)^{p-1}\ge1-pq\ge7/8$ and $1-e^{-a}\ge\tfrac12\min\{1,a\}$ for $a\ge0$. If $L>\sqrt m$, apply the preceding
argument to the first $\lfloor\exp(\sqrt m/2)\rfloor$ coordinates,
leaving the others unrestricted. The new logarithmic dimension lies between $\sqrt m/2$ and $\sqrt m$, giving an absolute positive lower bound. For $m<m_0$ use the rectangle that fixes the first coordinate at $\sqrt m$ and leaves the others unrestricted. Its probability is $2^{-m}\ge2^{-m_0}$ for the sign sum and zero for the Gaussian. Shrinking intervals give the same bound by a limit.

\emph{Allowing a varying envelope.}
Take $m=\lceil n/B^2\rceil$ and use $m$ independent vectors of independent
fair signs multiplied by $\sqrt{n/m}$, followed by $n-m$ zero vectors.
These observations are centered and centrally symmetric and their
coordinates are bounded by $B$. The normalized sum has independent
coordinates distributed as $S_m$. If $B^2\le n$, then
$n/B^2\le m\le2n/B^2$, giving the lower bound in \eqref{eq:sharp-local}.
If $B^2>n$, use $m=1$. This construction uses the allowance for
nonidentically distributed observations when $B$ grows.
\end{proof}

\subsection{The contribution of skewness under partial cancellation}\label{sec:partial-lower}

\begin{proof}[Proof of Corollary~\ref{cor:partial}]
\emph{Upper bound and proof plan.}
The upper bound follows directly from \eqref{eq:fixed-local}, because
$\delta=B/\sqrt n$, $\gamma_3=\Delta_3/\sqrt n\le M/\sqrt n$, and
$\gamma_4\le\delta^2=B^2/n$. For the lower bound, separate the
exact-cancellation baseline from the capped cubic contribution by writing
\[
 \delta:=\frac{B}{\sqrt n},\qquad
 A:=\delta\sqrt L+\delta^2 L^2,\qquad
 t:=\min\left\{1,\,\frac{M L^{3/2}}{\sqrt n}\right\}.
\]
Fix a sufficiently small absolute constant $\eps\in(0,1/2)$. The argument
splits into two regimes. When $A\ge\eps t$, the lattice and fourth-order
terms from Corollary~\ref{cor:sharp-local} already control the cubic term,
since $\min\{1,A+t\}\le(1+\eps^{-1})\min\{1,A\}$ and
$\mathcal C_{\rm sym}\subset\mathcal C_{\le M}$, so independent fair signs
suffice in this case.

Suppose henceforth that $A<\eps t$. Our plan in this skewness-dominated
regime is to construct an array with independent coordinates ($\Sigma=I_p$)
whose active observations follow a tuned two-point law with negative
skewness. We choose the skewness so that the single-coordinate upper tail
shrinks by a relative factor of order $e^{-bt}$ near the Gaussian maximum
threshold $x$ solving $p\bar\Phi(x)=1$. Negative skewness pushes the upper
tail strictly below $\bar\Phi(x)$, so on the rectangle $(-\infty,x]^p$ the
independent-coordinate survival probability $(1-q)^p$ exceeds the Gaussian
probability $(1-1/p)^p\approx e^{-1}$ by order $1-e^{-bt}\asymp t$.
Capping $t$ at one inside the skewness choice keeps the construction in the
small-deviation regime even when $M L^{3/2}/\sqrt n$ exceeds one.

Before constructing the array, note three consequences of $A<\eps t$. First,
$t>0$ since $A>0$. Second, $\delta\le\delta\sqrt L<A<\eps t\le\eps$. Third,
using $M\le B$ we have $\delta\sqrt L<\eps t\le\eps(M L^{3/2}/\sqrt n)
\le\eps\delta L^{3/2}$, so $L>1/\eps$. In particular, for small $\eps$ we
have $p\ge3$.

\emph{The tuned two-point array.}
Set
\[
 m:=\lceil 4n/B^2\rceil,\qquad s:=-\frac{t\sqrt m}{4 L^{3/2}}.
\]
Because $B\ge2$, we have $4n/B^2\le n$ and hence $m\le n$. Since
$4/\delta^2\le m<4/\delta^2+1$ and $\delta<\eps<1$, we obtain
$2\le\delta\sqrt m\le\sqrt5$. Using $t\le M L^{3/2}/\sqrt n\le\delta L^{3/2}$
then gives
\[
 |s|=\frac{t\sqrt m}{4 L^{3/2}}\le\frac{\delta\sqrt m}{4}\le\frac{\sqrt5}{4}<1.
\]
Let $Z$ be a centered, standardized Bernoulli random variable with success
probability $\theta:=(1-s/\sqrt{4+s^2})/2$. Direct calculation gives
$\E Z=0$, $\Var(Z)=1$, $\E Z^3=(1-2\theta)/\sqrt{\theta(1-\theta)}=s$, and
the uniform support bound $|Z|\le(\sqrt{4+s^2}+|s|)/2<2$. Take independent
copies $Z_{ij}$ ($1\le i\le m$, $1\le j\le p$) and define
$X_{ij}:=\sqrt{n/m}\,Z_{ij}$ for $i\le m$ and $X_{ij}:=0$ for $i>m$.
Because $m\ge4n/B^2$, we have $\sqrt{n/m}\le B/2$ and therefore
$|X_{ij}|<B$. Also, $\Sigma=I_p$ and each coordinate of the normalized
sum $W=n^{-1/2}\sum_{i=1}^n X_i$ has the law of
$S_m:=m^{-1/2}\sum_{i=1}^m Z_{i1}$. All mixed third moments vanish by
independence across coordinates, so
\[
 \Delta_3=\sqrt{\frac{n}{m}}\,|s|=\frac{t\sqrt n}{4 L^{3/2}}
 \le\frac{M}{4}\le M .
\]
Hence the array belongs to $\mathcal C_{\le M}(n,p,B,c_0)$.

\emph{Uniform scalar moderate-deviation estimate.}
Because the allowed skewness $M$ can be arbitrarily small, the parameter $s$
can approach zero, so we need a Cram\'er tail expansion whose error
constants are uniform over all $|s|<1$. For $x\ge1$ and $v:=x/\sqrt m$
sufficiently small, we claim that
\begin{equation}\label{eq:partial-cramer}
 \log\frac{\Prb(S_m>x)}{\bar\Phi(x)}
 =\frac{s x^3}{6\sqrt m}
     +O\!\left(\frac{x}{\sqrt m}+\frac{x^4}{m}\right),
 \qquad \bar\Phi:=1-\Phi,
\end{equation}
with an absolute implied constant.

To verify \eqref{eq:partial-cramer}, write $K(\lambda):=\log\E e^{\lambda Z}$.
The uniform support bound $|Z|<2$ implies uniform bounds on the first four
derivatives of $K$ in a fixed neighborhood of zero, independently of $s$.
Since $K(0)=K'(0)=0$, $K''(0)=1$, and $K'''(0)=s$, the equation
$K'(\lambda)=v$ has a unique small positive solution when $v$ is small.
Taylor expansion around zero yields $\lambda=v-sv^2/2+O(v^3)$ and
\[
 I(v):=\lambda v-K(\lambda)=\frac{v^2}{2}-\frac{sv^3}{6}+O(v^4),\qquad
 a:=\lambda\sqrt{mK''(\lambda)}=x+O\!\left(\frac{x^2}{\sqrt m}\right).
\]
Tilt each observation $Z_{i1}$ by the exponential density
$e^{\lambda z-K(\lambda)}$ and write $\E_\lambda$ for expectation under the
resulting product law. Setting $U:=(S_m-x)/\sqrt{K''(\lambda)}$, so that
$\lambda\sqrt m\,S_m-mK(\lambda)=mI(v)+aU$, the change of measure gives
\[
 \Prb(S_m>x)=e^{-m I(v)}\E_\lambda\bigl[e^{-aU}\ind\{U>0\}\bigr].
\]
Under the tilted law, the summands $Z_{i1}-v$ are i.i.d., centered, and
uniformly bounded, while $K''(\lambda)$ stays bounded away from zero. The
Berry--Esseen inequality therefore bounds the Kolmogorov distance between
the distribution function $H_U(u):=\Prb_\lambda(U\le u)$ and $\Phi(u)$ by
$C/\sqrt m$ for an absolute constant $C$. Writing
$e^{-au}\ind\{u>0\}=\int_0^\infty a e^{-ay}\ind\{0<u\le y\}\dd y$ and
integrating against $H_U-\Phi$ shows that the function
$u\mapsto e^{-au}\ind\{u>0\}$ has total variation two and that its jump at
$u=0$ evaluates through $1-H_U(0)=\Prb_\lambda(U>0)$. Hence
\[
 \E_\lambda\bigl[e^{-aU}\ind\{U>0\}\bigr]=F(a)+O(m^{-1/2}),
 \qquad F(z):=\int_0^\infty e^{-zy}\phi(y)\dd y=e^{z^2/2}\bar\Phi(z),
\]
where $\phi$ is the standard normal density. This error bound holds with no
adjustment even when $x$ is a lattice point of $S_m$, because the strict
inequality $\{U>0\}$ is encoded directly in $1-H_U(0)$.

For $z\ge0$, integrating over $0\le y\le(1+z)^{-1}$ gives the lower bound
$F(z)\gtrsim(1+z)^{-1}$, while splitting into $z\le1$ and $z>1$ gives the
upper bounds $F(z)\lesssim(1+z)^{-1}$ and $|F'(z)|\lesssim(1+z)^{-2}$. Thus
$F(z)\asymp(1+z)^{-1}$ and $|(\log F)'(z)|\lesssim(1+z)^{-1}$. Since
$a=x+O(x^2/\sqrt m)$ and $x/\sqrt m$ is small, we have $a\asymp x\ge1$. The
relative error in replacing $\E_\lambda[e^{-aU}\ind\{U>0\}]$ by $F(a)$ is
therefore $O(m^{-1/2}/F(a))=O(x/\sqrt m)$, and the mean value theorem gives
$|\log F(a)-\log F(x)|\lesssim x^{-1}|a-x|\lesssim x/\sqrt m$. Writing
$\bar\Phi(x)=e^{-x^2/2}F(x)$, taking logarithms, and substituting the
expansion of $mI(v)=x^2/2-sx^3/(6\sqrt m)+O(x^4/m)$ proves
\eqref{eq:partial-cramer}.

\emph{Passing to the rectangle discrepancy.}
Finally, choose $x>0$ by $p\bar\Phi(x)=1$. Because $L>1/\eps$ is large,
Mills' inequalities give $x\ge1$ and $x\asymp\sqrt L$. To see why the
remainder in \eqref{eq:partial-cramer} is negligible compared with the cubic
term, recall that $\delta\sqrt m\ge2$, so $m^{-1/2}\le\delta/2$. Hence
\[
 \frac{x}{\sqrt m}+\frac{x^4}{m}
 \lesssim \delta\sqrt L+\delta^2 L^2
 = A < \eps t,
\]
and in particular $x/\sqrt m$ is small whenever $\eps$ is small, validating
\eqref{eq:partial-cramer}. Substituting $s=-t\sqrt m/(4 L^{3/2})$
cancels $\sqrt m$ in the cubic term of \eqref{eq:partial-cramer} and yields
\[
 \frac{s x^3}{6\sqrt m}=-\frac{t}{24}\left(\frac{x}{\sqrt L}\right)^3,
\]
which is negative and of order $-t$ since $x/\sqrt L$ is bounded below by a
positive absolute constant. Choosing $\eps$ sufficiently small ensures that
the $O(x/\sqrt m+x^4/m)$ remainder is smaller than half the magnitude of
this negative cubic term, so that $\log(\Prb(S_m>x)/\bar\Phi(x))\le -bt$ for
an absolute constant $b>0$. Setting $q:=\Prb(S_m>x)$, we obtain
$pq=p\bar\Phi(x)\cdot(q/\bar\Phi(x))\le e^{-bt}<1$.

Evaluating the rectangle $(-\infty,x]^p$, independence across coordinates
and the convexity of $u\mapsto(1-u)^p$ on $[0,1]$ give
\[
 \Prb\bigl(W\in(-\infty,x]^p\bigr)-\Prb\bigl(G_\Sigma\in(-\infty,x]^p\bigr)
 =(1-q)^p-(1-1/p)^p
 \ge (1-1/p)^{p-1}(1-pq).
\]
Since $p\ge3$ gives $(1-1/p)^{p-1}\ge e^{-1}$ and $0<t\le1$ gives
$1-pq\ge 1-e^{-bt}\gtrsim t$, we conclude that $\rh(W,G_\Sigma)\gtrsim t$.
Because $A<\eps t$ implies $\min\{1,A+t\}\le(1+\eps)t$, this establishes the
lower bound in the remaining regime and completes the proof.
\end{proof}

\section{Proof of the intermediate-gap lower bound}\label{ap:lower}

We prove Proposition~\ref{p:hard} in three steps: we first define a bounded symmetric row-and-column model and verify its moment scales, then compute the deterministic Gumbel shift of its maximum caused by the fourth-order Rademacher tail correction, and finally add a tiny independent perturbation to make the covariance positive definite.

\emph{Step 1: Model and moment scales.}
Let $\ell := \log m$, $c := \ell^{-a}$ for $0 < a < 2/3$, and $Z \sim N(0, \Sigma)$. Index the $p = m^2$ coordinates by pairs $(j,k)$ with $1 \le j, k \le m$, and set $s := \sqrt{1 - c}$. Independently across $i = 1,\ldots,n$, draw independent Rademacher signs $\eta_{ij}, \epsilon_{ik}$ and an independent Bernoulli variable $I_i$ of mean $c^2$. Define
\begin{equation}\label{e:model}
 X_{i,jk} := s\eta_{ij} + c^{-1/2} I_i \epsilon_{ik},\qquad
 n := \bigl\lfloor \theta^{-1} \ell^2 c^{-3/2}\bigr\rfloor,\qquad
 N := n c^2,
\end{equation}
so that $N \sim \theta^{-1}\sqrt{c}\,\ell^2$ is the expected number of active indices. The covariance between coordinates $(j,k)$ and $(j',k')$ is $(1-c)\one_{\{j=j'\}} + c\one_{\{k=k'\}}$, which has unit diagonal and maximum off-diagonal correlation $1 - c$ for large $m$. Joint sign reversal gives central symmetry ($\gamma_3 = 0$), and independence of the signs gives $\E[X_{i,jk}^4] = (1-c)^2 + 6(1-c)c + 1 = 2 + 4c - 5c^2$ as well as $\E\|X_i\|_\infty^4 \le 8(s^4 + c^{-2}\E I_i) \le 16$. Hence
\[
 \gamma_3 = 0,\qquad
 \gamma_4 = \frac{2 + 4c - 5c^2}{n},\qquad
 \delta = \frac{s + c^{-1/2}}{\sqrt{n}}.
\]
With constants depending on $\theta$, we have $\sqrt{\gamma_4}\,L \asymp c^{3/4}$ and $\delta \asymp c^{1/4}/\ell$. The two nonzero terms in the candidate bound \eqref{e:target} therefore have orders $c^{1/4}\sqrt{J}$ and $\ell^{-1/2} c^{-3/4}$, both of which vanish for $0 < a < 2/3$. For the contrast $T_i := (X_{i,j1} - X_{i,j2})/\sqrt{2c}$, we have $\Var(T_i) = 1$ and $\E[X_{i,j1}^2 T_i^2] = 1 - c + c^{-1}$. Since $\xi_i=X_i/\sqrt n$, testing \eqref{eq:relative-moments} in this direction gives $B_4\ge n^{-2}\sum_{i=1}^n\E[X_{i,j1}^2 T_i^2]=(1-c+c^{-1})/n$. Dividing by $\gamma_4$ shows that $B_4/\gamma_4$ is at least $(1-c+c^{-1})/(2+4c-5c^2)\sim 1/(2c)$.

\emph{Step 2: Gumbel shift of the maximum.}
Put $A_j := n^{-1/2}\sum_{i=1}^n \eta_{ij}$ and $B_k := N^{-1/2}\sum_{i=1}^n I_i \epsilon_{ik}$, and denote the maximum of a vector by a star. With independent standard normals $G_j, H_k$, the two maxima admit the representations
\begin{equation}\label{e:max}
 W_* = s A_* + \sqrt{c}\,B_*,\qquad
 Z_* \stackrel{d}{=} s G_* + \sqrt{c}\,H_*.
\end{equation}
Write $\bar\Phi := 1 - \Phi$ for the standard normal upper tail, and let $u = u_m$ solve $m\bar\Phi(u) = 1$, so $u \sim \sqrt{2\ell}$ and $u(G_* - u) \Longrightarrow \mathcal{G}$ (a standard Gumbel variable with distribution function $\Lambda(x) = e^{-e^{-x}}$). The same limit holds for $u(A_* - u)$ because Theorem~\ref{th:one-sided}\textup{(ii)} applied to the $m$ independent Rademacher coordinates (with $c=1$, $\gamma_3=0$, and $\delta = n^{-1/2}$) bounds the uniform error in approximating the distribution of $A_*$ by $\Phi^m$ by $O(\ell/\sqrt{n}) = o(1)$ (since $\ell^2/n \asymp c^{3/2} = \ell^{-3a/2} \to 0$).

The Gaussian column term $\sqrt{c}\,H_*$ fluctuates on the scale $\sqrt{c}/u$, whereas the column term $\sqrt{c}\,B_*$ produces a deterministic shift on the $1/u$ scale of the full maximum. Given the active indices, the columns $B_k$ are independent, and each has the law of $N^{-1/2}$ times a sum of $K := \sum_{i=1}^n I_i$ independent Rademacher signs. This product law depends only on $K$, so it also holds conditional on $K$ alone. The binomial count satisfies $K = N + O_{\PP}(\sqrt{N})$. Fix $d \in \R$ and set $x_d := u - d/(\sqrt{c}\,u)$. We claim that
\begin{equation}\label{e:tail}
 \sqrt{c}\,\log\bigl(m\,\PP(B_1 > x_d \mid K)\bigr) \longrightarrow d - \frac{\theta}{3}
 \qquad\text{in probability}.
\end{equation}
For a standardized sum $T_k$ of $k$ Rademachers, let $z := y/\sqrt{k}$. Chernoff's bound gives $\log\PP(T_k>y)\le -kI(z)$, where $I(z) = \tfrac{1}{2}\{(1+z)\log(1+z) + (1-z)\log(1-z)\} = z^2/2 + z^4/12 + O(z^6)$. For the lower bound, the first lattice point of $T_k/\sqrt{k}$ above $z$ is within $2/k$. For $0\le z\le 1/2$ and large $k$, rounding to this point changes $kI(z)$ by $O(1)$ because $I'$ is bounded on $[0,3/4]$. Stirling's formula for the mass at this point thus gives, together with the upper bound, uniformly for $0 \le y \le \sqrt{k}/2$,
\[
 \log\PP(T_k > y) = -\frac{y^2}{2} - \frac{y^4}{12k} + O\!\left(\log(ek) + \frac{y^6}{k^2}\right).
\]
Apply this with $k = K$ and $y = x_d\sqrt{N/K}$ on the high-probability event $K/N \in [1/2, 2]$, where $y/\sqrt{K}=O(\sqrt{\ell/N})=o(1)$. Since $N \asymp \ell^{2 - a/2}$ and $c = \ell^{-a}$, we have $\sqrt{c}\log N = O(\ell^{-a/2}\log\ell) \to 0$, and the random-count fluctuation in the quadratic term is $O_{\PP}(\sqrt{c}\,\ell/\sqrt{N}) = O_{\PP}(c^{1/4}) = o_{\PP}(1)$. Mills' ratio gives $\ell - u^2/2 = O(\log\ell)$, so $\sqrt{c}(\ell - x_d^2/2) \to d$. Also, $x_d/u \to 1$, $\sqrt{c}\,y^4/(12K) \to \theta/3$, and $\sqrt{c}\,y^6/K^2 = O_{\PP}(1/(\sqrt{c}\,\ell)) = o_{\PP}(1)$, which proves \eqref{e:tail}.

Write $q := \PP(B_1 > x_d \mid K)$. For $d < \theta/3$, \eqref{e:tail} gives $mq\to 0$ in probability, so the union bound gives $\PP(B_*>x_d\mid K)\le mq\to 0$ in probability. For $d > \theta/3$, we have $mq\to\infty$ in probability, and conditional independence gives $\PP(B_*\le x_d\mid K)=(1-q)^m\le e^{-mq}\to 0$ in probability. Both conditional probabilities are bounded by $1$, so their expectations tend to $0$ in the respective cases. By the definition of $x_d$, these bounds yield $\sqrt{c}\,u(u - B_*) \to \theta/3$ in probability, whereas $\sqrt{c}\,u(u - H_*) \to 0$ because $u(H_* - u)$ is tight. Centering \eqref{e:max} at $b_m := (s + \sqrt{c})u$ gives
\[
 u(W_* - b_m) \Longrightarrow \mathcal{G} - \frac{\theta}{3},\qquad
 u(Z_* - b_m) \Longrightarrow \mathcal{G},
\]
and testing on the rectangle $(-\infty, b_m]^p$ proves Proposition~\ref{p:hard} (for $\theta = 1$, the limiting difference is about $0.121$).

\emph{Step 3: Positive definite perturbation.}
The nominal covariance has rank $2m - 1$. To make it positive definite, add $\tau r_{i,jk}$ to each $X_{i,jk}$, where $\tau := \ell^{-2}$ and the $r_{i,jk}$ are independent Rademacher signs independent of all other variables, and divide every coordinate by $\sqrt{1 + \tau^2}$. The gap becomes $(c + \tau^2)/(1 + \tau^2) \sim c$, while the orders of $\delta$ and $\gamma_4$ are unchanged. By Hoeffding's inequality and a union bound, the largest absolute noise coordinate in both the sum and the matching Gaussian is $O_{\PP}(\tau\sqrt{L})$. Since $u\tau\sqrt{L} = o(1)$ (as $L = \log(em^2) \asymp \ell$, $u \sim \sqrt{2\ell}$, and $\tau = \ell^{-2}$), both maxima retain their limiting distributions when $b_m$ is rescaled by $1/\sqrt{1 + \tau^2}$.

\section{Proofs for polynomial envelopes}\label{ap:poly-envelope}

To prove both parts of Theorem~\ref{th:polynomial}, we condition on the large summands. This leaves a bounded sum to which we can apply the preceding theorems. Fix a threshold $h>0$ and define $Z_i:=\|\xi_i\|_\infty$. Retain summand $i$ when $Z_i\le h$, except that we always discard it if $\Prb(Z_i>h)>1/2$. Write $I_i$ for its retention indicator and $r_i:=\Prb(I_i=1)$. Thus each positive $r_i$ is at least $1/2$. For $1\le s\le q$, the discarded summands satisfy
\[
 T_s:=\sum_i\E[Z_i^s(1-I_i)]\le 3M_q^q h^{s-q}.
\]
To verify this, note that $Z_i^s\le h^{s-q}Z_i^q$ on $\{Z_i>h\}$. For an always-discarded summand the contribution from $Z_i\le h$ is at most $h^s\le2h^{s-q}\E Z_i^q$.

Condition on the indicators and the values of the discarded summands. For $r_i>0$, let $\mu_i$ and $C_i$ denote the conditional mean and covariance of $\xi_i$ given $I_i=1$, and set both to zero when $r_i=0$. The shift $D:=\sum_i D_i$, where $D_i:=(1-I_i)\xi_i+I_i\mu_i$, is fixed under this conditioning. Since each observation is conditioned on separately, $W-D=\sum_i I_i(\xi_i-\mu_i)$ is a sum of conditionally independent centered vectors with conditional covariance $Q:=\sum_i I_i C_i$. Centering of $\xi_i$ gives $r_i\mu_i=-\E[(1-I_i)\xi_i]$, so $\E\|D\|_\infty\le2T_1$.

To compare the conditional and original Gaussian laws even when some correlations equal $-1$, define $K:=\sum_i I_i r_i C_i$. We have $Q-K=\sum_i I_i(1-r_i)C_i\succeq0$. Writing $\Sigma_i:=\Cov(\xi_i)$, we also have $\Sigma-K=\sum_i(\Sigma_i-r_iC_i)+\sum_i(1-I_i)r_iC_i\succeq0$, since
\[
 \Sigma_i-r_i C_i
 =\E[(1-I_i)\xi_i\xi_i^\top]+r_i\mu_i\mu_i^\top.
\]
Define $d:=\max_j\max\{(\Sigma-K)_{jj},(Q-K)_{jj}\}$. We claim that $\E d\le C T_2$. For each $r_i>0$, Cauchy--Schwarz gives $r_i\|\mu_i\|_\infty^2\le [(1-r_i)/r_i]\E[(1-I_i)Z_i^2]\le\E[(1-I_i)Z_i^2]$. The terms involving $(1-I_i)r_i C_i$ in $\Sigma-K$ and $I_i(1-r_i)C_i$ in $Q-K$ each contribute at most $\sum_i r_i(1-r_i)\max_j(C_i)_{jj}$ to the expected maximum diagonal. This sum is at most $T_2$ because $(C_i)_{jj}\le h^2$ and $Z_i>h$ on $\{I_i=0\}$ whenever $r_i>0$.

We will also use two consequences of these estimates. Each entry of a positive semidefinite matrix is bounded in absolute value by its largest diagonal entry. Applying this to $Q-K$ and $\Sigma-K$ gives $\|Q-\Sigma\|_{\max}\le2d$. The vectors $D_i$ are independent and centered, and the bound on $r_i\|\mu_i\|_\infty^2$ gives
\begin{equation}\label{eq:polynomial-common}
 \E\|Q-\Sigma\|_{\max}\le C T_2,
 \qquad \sum_i\E\|D_i\|_\infty^2\le 2T_2 .
\end{equation}

\begin{proof}[Proof of Theorem~\ref{th:polynomial}(i)]
Take $h:=M_q L^{-1/q}$, so that $T_s\le3h^s L$. On $d\le c_0/16$, we have $Q_{jj}\ge K_{jj}\ge 1-d$ and $Q_{jk}\le1-c_0+2d$ for $j\ne k$. After dividing coordinate $j$ by $\sqrt{Q_{jj}}$, every positive off-diagonal correlation is therefore at most $(1-c_0+2d)/(1-d)\le1-c_0/2$. The standardized retained summands have envelope at most $2h/\sqrt{1-d}\le3h$, and the Gaussian matching their sum has width at most $C\sqrt L$. Since positive coordinatewise scaling preserves rectangles, Theorem~\ref{th:one-sided}(i) compares the conditional probabilities of $W-D$ and $G_Q$ on any rectangle $A-D$ with error at most $C_{c_0}hL^{3/2}$.

Still conditioning on the indicators and discarded values, represent each of $G_Q$ and $G_\Sigma$ as $G_K$ plus an independent centered Gaussian increment. Each increment has coordinate variances at most $d$, so its expected maximum absolute coordinate is at most $C\sqrt{dL}$. Given either increment, Nazarov's rectangle anti-concentration inequality for $G_K$ bounds the change in rectangle probability by $C\sqrt L$ times its maximum norm, since $K_{jj}\ge1-d$. Averaging over each increment and comparing both laws to $G_K$ gives $\rh(G_Q,G_\Sigma)\le C L\sqrt d$. Applying the same inequality to $G_\Sigma$ compares its probabilities on $A-D$ and $A$ at cost $C\sqrt L\,\|D\|_\infty$.

Now average over the indicators and discarded values. Using $\E\sqrt d\le\sqrt{\E d}$ and bounding $\Prb(d>c_0/16)$ by Markov's inequality, we obtain an error of at most
\[
 C_{c_0}\bigl(hL^{3/2}+L\sqrt{T_2}+\sqrt L\,T_1+T_2\bigr).
\]
When $hL^{3/2}\le1$, the bounds on $T_1,T_2$ reduce this expression to $C_{c_0}hL^{3/2}$. For larger $hL^{3/2}$ the probability bound $1$ suffices. Finally, the width estimate \eqref{eq:one-sided-width-floor} gives $g_\Sigma\ge C_{c_0}^{-1}\sqrt L$, and $hL=M_q L^{1-1/q}$.
\end{proof}

\begin{proof}[Proof of Theorem~\ref{th:polynomial}(ii)]
Under a two-sided gap we can first compare the retained summands with a Gaussian vector of fixed covariance and then restore the discarded summands one at a time. The advantage is that each centered shift costs its second moment. We establish the two Gaussian estimates needed for this argument.

First we extend \eqref{eq:gg} to a positive semidefinite comparison matrix $S$ with arbitrary diagonal. We claim that
\begin{equation}\label{eq:poly-gaussian-cov}
 \rh(G_S,G_\Sigma)\le C_{c_0} L\|S-\Sigma\|_{\max}.
\end{equation}
Define $\eta:=\|S-\Sigma\|_{\max}$ and assume $\eta<1/2$, since otherwise the probability bound $1$ suffices. For $d_j:=\sqrt{S_{jj}}$ we have $|d_j^{-1}-1|\le C\eta$. Hence, with $D_S:=\operatorname{diag}(d_1,\ldots,d_p)$, the correlation matrix $R:=D_S^{-1}SD_S^{-1}$ satisfies $\|R-\Sigma\|_{\max}\le C\eta$. For any rectangle $A$, we have $\Prb(G_S\in A)=\Prb(G_R\in D_S^{-1}A)$. By \eqref{eq:gg}, replacing $G_R$ by $G_\Sigma$ in the last probability costs at most $C_{c_0}\eta L$. It remains to compare the probabilities of $D_S^{-1}A$ and $A$ under $G_\Sigma$.

First consider the rectangle defined by the endpoints $t$ of $A$ with $|t|\le4\sqrt L$. Each such endpoint in coordinate $j$ moves to $t/d_j$, a displacement of at most $C\eta\sqrt L$. The rectangles before and after these displacements lie between the inward and outward shifts of their original faces by this amount. By Nazarov's inequality, the Gaussian probability between the two shifts is at most $C\eta L$. For each remaining finite endpoint, the probability that the corresponding marginal lies between $t$ and $t/d_j$ is at most $C\eta|t|\exp(-t^2/4)$, by the standard normal density bound on this interval. Since $|t|>4\sqrt L$ and there are at most $2p$ endpoints, their total contribution is at most $C\eta$. This proves \eqref{eq:poly-gaussian-cov}, also for singular $\Sigma$.

Second, if $V_1,\ldots,V_n$ are independent centered vectors independent of $G_\Sigma$, then
\begin{equation}\label{eq:poly-gaussian-shifts}
 \rh\left(G_\Sigma+\sum_i V_i,G_\Sigma\right)
 \le C_{c_0}L\sum_i\E\|V_i\|_\infty^2 .
\end{equation}
For positive definite $\Sigma$, fix a rectangle $A$ and write $F(x):=\Prb(G_\Sigma+x\in A)$. For $v\in\R^p$ and a standard normal $Z$ independent of $G_\Sigma$, the function $t\mapsto\E F(x+\sqrt t\,Zv)$ is the Gaussian convolution of $F$ along $v$. The one-dimensional heat equation and the covariance of $G_\Sigma+\sqrt t\,Zv$ give
\[
 \tfrac12\partial_v^2 F(x)
 =\left.\frac{d}{dt}\Prb(G_{\Sigma+t vv^\top}+x\in A)\right|_{t=0+}.
\]
By \eqref{eq:poly-gaussian-cov} applied to $A-x$, the absolute derivative is at most $C_{c_0}L\|v\|_\infty^2$, uniformly in $x$. Add the shifts in order. Conditional on the preceding shifts, the linear term in Taylor's formula has mean zero, and the expected remainder is at most $C_{c_0}L\E\|V_i\|_\infty^2$. Summing gives \eqref{eq:poly-gaussian-shifts}. For singular $\Sigma$, apply the bound to $(\Sigma+\varepsilon I)/(1+\varepsilon)$ and let $\varepsilon\downarrow0$. The two-sided gap stays at least $c_0$, and each translated rectangle is a continuity set because the limiting Gaussian has continuous marginals. Conditioning on the shifts and applying bounded convergence completes the argument.

We now apply the coordinate-moment bound to the retained summands at a threshold $h>0$. For $r_i>0$, let $H_i$ denote the third-moment tensor of $\xi_i-\mu_i$ conditional on $I_i=1$, and let $F_{ij}:=\E[(\xi_{ij}-\mu_{ij})^4\mid I_i=1]$. Set these quantities to zero for $r_i=0$. Conditional on the indicators and discarded values, the aggregate third tensor and the largest aggregate coordinate fourth moment of the retained sum are
\[
 H:=\sum_i I_i H_i,\qquad F:=\max_j\sum_i I_i F_{ij}.
\]
Both are finite because the retained summands are bounded. We use $\|H\|_{\max}$ for the largest absolute entry of $H$.

On $\|Q-\Sigma\|_{\max}\le c_0/8$, the diagonal entries of $Q$ lie between $1-c_0/8$ and $1+c_0/8$, and its absolute off-diagonal correlations are at most $(1-7c_0/8)/(1-c_0/8)\le1-c_0/2$. Dividing coordinate $j$ by $\sqrt{Q_{jj}}$ preserves rectangles and changes the moment bounds by at most absolute factors. Its standardized summands have envelope $Ch$, and its Gaussian width is at most $C\sqrt L\le C_{c_0}g_\Sigma$ by \eqref{eq:one-sided-width-floor}. Theorem~\ref{th:main} therefore bounds the conditional rectangle distance between $W-D$ and $G_Q$ by $C_{c_0}g_\Sigma(h+L\|H\|_{\max}+\sqrt{LF})$. The complementary covariance event has probability at most $C_{c_0}T_2$ by \eqref{eq:polynomial-common}.

Conditional on the indicators and discarded values, the shift $D=\sum_iD_i$ is fixed. Applying \eqref{eq:poly-gaussian-cov} to $A-D$ replaces the conditional Gaussian $G_Q$ by a single $G_\Sigma$ independent of all summands, at expected cost at most $C_{c_0}LT_2$. Averaging gives $\Prb(G_\Sigma+D\in A)$. Since the $D_i$ are independent and centered under their original law, \eqref{eq:poly-gaussian-shifts} and \eqref{eq:polynomial-common} bound the cost of removing $D$ by another $C_{c_0}LT_2$. Hence
\begin{equation}\label{eq:poly-conditional-all-q}
 \rh(W,G_\Sigma)\le C_{c_0}\left[
 L M_q^q h^{2-q}
 +g_\Sigma\bigl(h+L\E\|H\|_{\max}+\sqrt L\,\E\sqrt F\bigr)
 \right].
\end{equation}

For $k\in\{3,4\}$ with $k\ge q$, the envelope controls the conditional $k$th moment directly. On a summand with $r_i>0$, Jensen's inequality, $r_i\ge1/2$, and $Z_i\le h$ upon retention give
\[
 \E[\|\xi_i-\mu_i\|_\infty^k\mid I_i=1]
 \le 2^k r_i^{-1}\E[Z_i^k I_i]
 \le 2^{k+1}h^{k-q}\E Z_i^q .
\]
Thus $F\le32 M_q^q h^{4-q}$ for $2<q\le4$, and $\|H\|_{\max}\le16M_q^q h^{3-q}$ for $2<q\le3$. A separate coordinate estimate, valid whenever $q\ge4$, gives $F_{ij}\le16\E[\xi_{ij}^4\mid I_i=1]\le32\E\xi_{ij}^4$ for $r_i>0$. Hence $F\le32\gamma_4$ in that range.

For $q>3$, we can preserve cancellation across summands by comparing $H$ with the signed sum $\sum_i\E[\xi_i^{\otimes 3}]$, whose maximum norm is $\gamma_3$. We obtain
\[
 \E\|H\|_{\max}\le \gamma_3+C M_q^q h^{3-q}.
\]
To see this, note that the discarded part of the raw third tensor has maximum norm at most $\sum_i\E[(1-I_i)Z_i^3]=T_3$. Expanding the centered triple product and using $\|\xi_i\|_\infty,\|\mu_i\|_\infty\le h$ upon retention shows that centering changes each conditional third tensor by at most $C h^2\|\mu_i\|_\infty$ in maximum norm. After weighting by $r_i$ and summing, this costs at most $C h^2 T_1$, since $r_i\mu_i=-\E[(1-I_i)\xi_i]$. Finally, $\E|I_i-r_i|=2r_i(1-r_i)$ and $\|H_i\|_{\max}\le(2h)^3$. For $r_i>0$ we have $(1-r_i)h^3\le\E[(1-I_i)Z_i^3]$, so replacing the weights $r_i$ by $I_i$ costs at most $CT_3$ in expected maximum norm. The bounds on $T_1$ and $T_3$ give the claim.

To balance the retained envelope cost $g_\Sigma h$ with the truncation cost $LM_q^q h^{2-q}$, choose $h:=(LM_q^q/g_\Sigma)^{1/(q-1)}$. Both costs then equal $u_q$. The cubic contribution from truncation is at most $C g_\Sigma L M_q^q h^{3-q}=C u_q^2$. For $2<q\le4$ the conditional fourth-moment term is at most $C g_\Sigma\sqrt{L M_q^q h^{4-q}}=C u_q^{3/2}$. Both powers are bounded by $C u_q$ if $u_q\le1$, and the probability bound $1$ applies if $u_q>1$. Substitution in \eqref{eq:poly-conditional-all-q} gives the three cases of the asserted bound. Using $F\le32\gamma_4$ also gives the bound with the coordinate term $g_\Sigma\sqrt{L\gamma_4}$ for every $q\ge4$, including the endpoint.
\end{proof}

\paragraph*{Necessity in Corollary~\ref{cor:poly-ranges}.}
We treat the four regimes in turn: scalar observations with an atom at zero for $0 < q \le 2$, rare large radii for $2 < q < 4$, skewed independent Bernoulli entries for $q > 3$, and independent fair signs for $q \ge 4$. All the examples below have $\Sigma=I_p$ and independent, identically distributed observations within each $n$. The observation law may vary with $n$, as allowed in a uniform bound. First, for $0<q\le2$, take $p=1$ and let $X_i$ take the values $\pm\sqrt n$ with probability $1/(2n)$ each and zero otherwise. Then $\Var(X_i)=1$ and $\E|X_i|^q=n^{q/2-1}\le1$. With probability at least $(1-1/n)^n\to e^{-1}$, the normalized sum is zero. Its atom at zero prevents convergence in rectangle distance to a standard Gaussian.

For $q>2$ we compare upper tails near the maximum of $p$ Gaussian coordinates. Write $\bar\Phi=1-\Phi$ and let $S_n$ be a normalized sum of independent copies of a fixed centered, standardized two-point variable of third moment $\mu_3$. We need only an upper estimate. For $x\to\infty$ and $x=O(n^{1/4})$, it is
\[
 \frac{\Prb(S_n>x)}{\bar\Phi(x)}
 \le (1+o(1))\exp\{x^2/2-nI(x/\sqrt n)\},
\]
where $I$ is the Legendre transform of the log moment generating function. If the upper value has probability $\theta$, the lattice spacing is $\Delta_n=[n\theta(1-\theta)]^{-1/2}$. At the first lattice point $z>x$, Stirling's formula gives a probability mass of $(1+o(1))\Delta_n(2\pi)^{-1/2}\exp\{-nI(z/\sqrt n)\}$. The ratio of successive masses at counts $k+1$ and $k$ is $(n-k)\theta/[(k+1)(1-\theta)]$. It decreases in $k$ and equals $1-(1+o(1))z\Delta_n$ at $z$. A geometric sum bounds the upper tail by the mass at $z$ times $(1+o(1))/(z\Delta_n)$. Since $z-x\le \Delta_n$ and $I$ increases on the positive axis of its domain, Mills' ratio gives the estimate. For small $v$, expansion at zero gives $I(v)=v^2/2-\mu_3v^3/6+O(v^4)$, and for fair signs $I(v)=v^2/2+v^4/12+O(v^6)$.

Suppose $2<q<4$ and fix $a>0$. At $p=\lfloor\exp(a n^{1-2/q})\rfloor$, rare observations can affect the Gaussian comparison even under central symmetry. Let $R_i$ equal $\kappa n^{1/q}$ with probability $1/n$ and $1$ otherwise, independently across observations. Put $X_{ij}=R_i\epsilon_{ij}/s_n$, where $s_n^2=\E R_i^2$ and all $\epsilon_{ij}$ are independent fair signs independent of the radii. The coordinates have unit variance and zero pairwise covariance. Each observation is centrally symmetric, and since $B>1$, we have $\E\|X_i\|_\infty^q\to1+\kappa^q<B^q$ if $\kappa>0$ is small enough.

For a fixed $s>0$, choose $t$ so that $p\bar\Phi(t)=s$. Let $H_n$ be the event that none of the $n$ rare draws occurs. Conditional on $H_n$, the coordinates of $W$ are independent with the law of $S_n/s_n$, where $S_n$ is the normalized fair-sign sum. Since $t^2\sim2a n^{1-2/q}$, we have $t=o(n^{1/4})$ and $(s_n^2-1)t^2/2\to a\kappa^2$. For the conditional exceedance probability $b_n:=\Prb(S_n>s_nt)$, the fair-sign estimate and Mills' ratio give $\limsup_n p b_n\le s e^{-a\kappa^2}$. Conditional independence now gives
\[
 \Prb\{H_n,\ \max_j W_j\le t\}=(1-1/n)^n(1-b_n)^p.
\]
Since $(1-1/n)^n\to e^{-1}$ and $p\log(1-b_n)=-pb_n+o(1)$, this yields
\[
 \liminf_{n\to\infty}\Prb\{\max_j W_j\le t\}
 \ge \exp\{-1-s e^{-a\kappa^2}\}.
\]
The Gaussian probability tends to $e^{-s}$. Taking $s>(1-e^{-a\kappa^2})^{-1}$ makes the lower bound strictly larger than the Gaussian limit.

For the remaining thresholds, take all entries independent and choose $t$ by $p\bar\Phi(t)=1$. For unrestricted skewness at $q>3$, use standardized Bernoulli entries with success probability $\theta>1/2$ close enough to $1/2$ that their absolute values are at most $B$. Their third moment $\mu_3=(1-2\theta)/\sqrt{\theta(1-\theta)}$ is negative. At $p=\lfloor e^{a n^{1/3}}\rfloor$, the cubic term gives $\limsup_n p\Prb(W_1>t)\le\exp\{\mu_3(2a)^{3/2}/6\}<1$. For symmetric observations and $q\ge4$, independent fair signs at $p=\lfloor e^{a\sqrt n}\rfloor$ give $\limsup_n p\Prb(W_1>t)\le e^{-a^2/3}<1$ by the quartic term. In both examples the probability of $(-\infty,t]^p$ has limit inferior strictly larger than its Gaussian limit $e^{-1}$. If the dimension condition fails along a subsequence, use one of these constructions on the corresponding critical number of coordinates. The same observation laws extend to any larger dimension, where the remaining coordinates can be left unrestricted in the test rectangle.

\end{document}